\pdfoutput=1
\documentclass[fleqn]{article}
\usepackage[utf8]{inputenc}
\usepackage{graphicx}
\usepackage{float}
\usepackage{caption}
\usepackage{placeins}
\usepackage{amsfonts,amssymb,amsmath,mathrsfs,booktabs}
\usepackage{xcolor}
\usepackage{hyperref}
\hypersetup{
  colorlinks=true,
  linkcolor=blue,
  citecolor=blue,
  urlcolor=blue
}
 \newtheorem{theorem}{Theorem}[section]
 \newtheorem{lemma}[theorem]{Lemma}
 \newtheorem{corollary}[theorem]{Corollary}
 \newtheorem{proposition}[theorem]{Proposition}
 
 \newtheorem{Definition}[theorem]{Definition}
 \newtheorem{remark}[theorem]{Remark}

 \newtheorem{hypothesis}[theorem]{Hypothesis}

\newcommand{\dd}{\mathrm{d}}
\renewcommand{\eqref}[1]{{\rm(\ref{#1})}}
\newenvironment{proof}{\noindent{\it Proof.~}}{}

\newcommand{\thmref}[1]{%
  \hyperref[#1]{Theorem~\ref*{#1}}%
}

\newcommand{\propref}[1]{%
  \hyperref[#1]{Proposition~\ref*{#1}}%
}

\newcommand{\lemref}[1]{%
  \hyperref[#1]{Lemma~\ref*{#1}}%
}

\newcommand{\corref}[1]{%
  \hyperref[#1]{Corollary~\ref*{#1}}%
}

\newcommand{\defref}[1]{%
  \hyperref[#1]{Definition~\ref*{#1}}%
}

\newcommand{\remref}[1]{%
  \hyperref[#1]{Remark~\ref*{#1}}%
}
\newcommand{\hypref}[1]{%
  \hyperref[#1]{Hypothesis~\ref*{#1}}%
}

\makeatletter
\@addtoreset{equation}{section}
\makeatother

\begin{document}

 \centerline{\Large\bf Mean-field limits and fluctuations for nonlinear}
\smallskip
\centerline{\Large\bf Hawkes systems
with intensity-dependent class switching}

   \smallskip\smallskip

 \centerline{Linyu Bai\qquad     Yujie Ma
 \qquad Qingshan Yang\footnote{Corresponding author.}}

    \smallskip\smallskip

 \centerline{School of Mathematics and Statistics, Northeast Normal University}
\centerline{ Changchun 130024, People's Republic of China}

\smallskip

 \centerline{Emails: lybai890@nenu.edu.cn, Mayj453@nenu.edu.cn, yangqs431@nenu.edu.cn}

\bigskip
\begin{abstract}
We study mean-field interacting nonlinear Hawkes processes in which each particle carries a latent
class taking values in a finite set. Class-transition rates depend on the particle's event intensity, while
the current class modulates the baseline input and the classes of both interacting particles at past
event times determine the interaction weights. Under suitable regularity assumptions, we establish a unique self-consistent mean-field limit, quantitative
propagation of chaos and convergence of the joint empirical path measure. Our main result is a functional central limit theorem for class-specific empirical mean
counts. The limiting Gaussian process solves a linear stochastic Volterra equation. Using a backward value functional, we identify the additional kernel term
arising from the response of class switching to intensity perturbations and derive an explicit resolvent representation. Numerical experiments and an application to MathOverflow illustrate the theoretical approximations and the predictive value of dynamic class membership.

\medskip


\end{abstract}

\section{Introduction}
\label{sec:introduction}

\subsection{Background and motivation}

Hawkes processes are point processes whose intensities depend on
past events. Introduced by Hawkes \cite{hawkes1971}, the classical
linear models capture self- and mutual excitation, describing
history dependence and interactions between components. These
features have led to applications in seismology, neuroscience,
finance and social networks. Hawkes and Oakes \cite{hawkes1974}
established a Poisson cluster representation for stationary linear
self-exciting processes. Nonlinear Hawkes models allow the intensity
to depend nonlinearly on the input generated by past events.
Br\'emaud and Massouli\'e \cite{bremaud1996} established stability
results for these models. Further developments and applications
are discussed in \cite{zhu2013thesis}.

Asymptotic results include limit theorems over increasing time
horizons \cite{bacry2013,zhu2013clt,horst2026} and for Markovian
Hawkes processes with large initial intensities
\cite{gao2018initial}. For large interacting systems, mean-field
limits and propagation of chaos describe collective behaviour as
the population size increases \cite{mckean1967,sznitman1991}.
Delattre, Fournier and Hoffmann \cite{delattre2016} established such
convergence for homogeneous Hawkes systems through a coupling using
Poisson random measures. The limiting particles are independent
inhomogeneous Poisson processes with a common deterministic,
self-consistent intensity. Population growth can also be combined
with nearly unstable scaling \cite{szymanski2026}.

Population heterogeneity has been incorporated through fixed
class membership \cite{ditlevsen2017,duval2022}, spatial interactions
\cite{chevallier2019spatial}, and inhomogeneous random graphs
\cite{agathenerine2022}. For random-graph Hawkes systems, long-time
stability has also been studied under subcriticality and
exponential-memory assumptions \cite{agathenerine2023stability}.
Related mean-field theories for interacting diffusions on random
graphs and graphons provide a broader treatment of heterogeneous
connectivity \cite{bhamidi2019,lucon2020,bayraktar2023}.
A complementary question is how interactions evolve when individual
states change with activity.

Evolving states enter Hawkes models through age dependence
\cite{chevallier2017,raad2020}, variable-length memory
\cite{hodara2017}, and combined age and leaky-memory dependence
\cite{schmutz2022}. Finite-state formulations include autonomous
Markov modulation \cite{wu2022} and state transitions triggered by
events \cite{morariu2022}. Reciprocal feedback between event arrivals
and a shot-noise state is studied in \cite{lipang2025}. At the
network level, kinetic limits have been established for systems
with jointly evolving node states and connections
\cite{maclaurin2026}.

Beyond mean-field limits, fluctuation results cover multi-type
particle systems \cite{budhiraja2016}, empirical age distributions
\cite{chevallier2017fluctuations}, and Hawkes systems with fixed
excitatory and inhibitory types \cite{pfaffelhuber2022}. Related work
provides diffusion approximations for multi-class systems with
Erlang memory kernels \cite{chevallier2021diffusion} and quantitative
normal approximations for point-process functionals \cite{coutin2026}.
Fluctuations and deviation principles for time-evolving empirical
count distributions are obtained in
\cite{gao2023fluctuations,gaozhu2023largedeviations}.
Related questions are studied around high-density hydrodynamic
limits of critical and nearly critical space-time Hawkes processes
\cite{gaowangzhu2026}. For mean counting activity, Heesen and Stannat
\cite{heesen2021} characterised the Gaussian fluctuation limit
through a stochastic Volterra equation and its resolvent.

We consider Hawkes systems with finite-state latent classes whose
transition rates depend on the event intensities. Current classes
modulate the baseline input, while the classes of both interacting
particles at past event times determine the interaction weights.
The limiting intensity functional and the class-path law must
therefore be determined jointly. At the fluctuation scale, linearising the event
intensity along a fixed class trajectory captures
only the direct effect of an input perturbation.
The resulting change in transition rates also
affects the distribution of subsequent class
trajectories. Using a backward value functional,
we identify this indirect response and derive
its contribution to the limiting Volterra kernel.

Under suitable regularity assumptions, we establish quantitative
propagation of chaos on every fixed finite time interval.
Under a common Poisson coupling, the expected uniform counting
errors and the probabilities of discrepancies between the class
trajectories, averaged over particles, are bounded by
$C_T/\sqrt{N}$.
We also prove convergence of the joint empirical path measure
to the law of the self-consistent limiting process.
For the class-specific empirical mean counts, with each event
assigned to the particle's class immediately before its occurrence,
we establish a functional central limit theorem.
The centred $\sqrt{N}$-scaled fluctuations converge to a continuous
Gaussian process characterised by a linear stochastic Volterra
equation and represented through its resolvent
(Theorem~\ref{thm:fluctuation_limit}).

\subsection{Our model}\label{Our model}

We study the large-population behaviour of a system of interacting
particles with intensity-dependent latent classes. Let $N$ denote the
population size and $Q$ a fixed number of latent classes. For each
$i=1,\ldots,N$, let $Z_i^{(N)}(t)$ count the number of events of particle
$i$ during $[0,t]$ and $Y_i(t)\in\{1,\ldots,Q\}$ denote the latent class of
particle $i$ at time $t$. Its intensity at time $t$ conditioned on the past $[0,t)$ is given by
\begin{equation}\label{eq:intensity}
\lambda_i^{(N)}(t)
=
f\!\left(
u_0\bigl(t,Y_i(t-)\bigr)
+
\frac{1}{N}\sum_{j=1}^{N}
\int_0^{t-}
w\bigl(Y_i(s-),Y_j(s-)\bigr)
h(t-s)\,\mathrm{d}Z_j^{(N)}(s)
\right).
\end{equation}
Here, $f:\mathbb{R}\to\mathbb{R}$ is an activation function,
$u_0:\mathbb{R}_+\times\{1,\ldots,Q\}\to\mathbb{R}$ describes the
baseline activity, $h:\mathbb{R}_+\to\mathbb{R}$ is a memory kernel,
and $w(q,l)$ specifies the influence of a particle in class $l$ on a
particle in class $q$ at the time of an event. The initial labels
$(Y_i(0))_{1\leq i\leq N}$ are independent and identically
distributed with common distribution
$\alpha=(\alpha_1,\ldots,\alpha_Q)$.
When $Y_i(t-)=q$, particle $i$ switches to class $l\neq q$
at rate $\gamma_{ql}\bigl(\lambda_i^{(N)}(t)\bigr)$,
where $\gamma_{ql}:[0,\infty)\to[0,\infty)$.
Thus, class membership affects the event intensity, which in turn
controls class switching. Precise definitions and assumptions are
given in Section~\ref{sec:2}.

\subsection{Organisation of the paper}
\label{sec:Organization of the paper}

After introducing notation, Section~\ref{sec:2} defines the coupled
counting and class processes through \eqref{eq:hawkes_thinning} and
\eqref{eq:Y_SDE}. Their well-posedness is established in
\propref{prop:uniqueness}. In Section~\ref{sec:Large population limit process}, we characterise
the mean-field limit through the intensity process
$\lambda(t,\bar Y_i)$, where the deterministic intensity functional
$\lambda$ satisfies
\begin{equation}\label{eq:limit_equation}
\lambda(t,y)
=
f\!\left(
u_0(t,y(t-))
+
\int_0^t h(t-s)
\int_{\mathcal Y}
w(y(s-),y'(s-))\lambda(s,y')
\,\nu(\dd y')\,\dd s
\right).
\end{equation}
Here, $\mathcal Y=D([0,\infty),\{1,\ldots,Q\})$ is the class path
space, and $\nu=\mathcal L(\bar Y_i)$ is determined jointly with
$\lambda$ through the transition rates
$\gamma_{ql}(\lambda(t,\bar Y_i))$.
\thmref{the:uniqueness} and~\thmref{the:selfconsistent_limit}
establish, respectively, existence and uniqueness of the solution
to \eqref{eq:limit_equation} for a prescribed law $\nu$, and of the
self-consistent pair $(\lambda,\nu)$.
Section~\ref{sec:Convergence of the model in large population}
establishes quantitative propagation of chaos and convergence
of the joint empirical path measure
(\thmref{thm:large_population}
and~\thmref{thm:empirical_convergence}).
Section~\ref{sec:4} proves a functional central limit theorem for
the fluctuations of the class-specific empirical counting processes
(\thmref{thm:fluctuation_limit}). The limiting Gaussian process
is characterised by a linear stochastic Volterra integral equation
and represented explicitly using the associated resolvent kernel.
\corref{cor:weighted_input_clt} gives the corresponding limit
for the class-weighted input fluctuations.
Section~\ref{sec:numerical-illustration} assesses the accuracy
of the mean-field and Gaussian approximations for three-class
systems and presents an empirical application of the model
to MathOverflow data.
Further proofs and auxiliary results are collected in
Sections~\ref{sec:6} and~\ref{sec:7}.

\section{A system of $N$ interacting particles and its limit}\label{sec:2}
\subsection{Notation}\label{sec:Notation}
For $n\in\mathbb N$, we write $\|\cdot\|$ for the usual
Euclidean norm on $\mathbb R^n$.
Let $(E,\mathcal A,\mu)$ be a measure space. For $T>0$, $1\le p<\infty$, and
$h\in L^p([0,T],\mathbb R^d)$, we write
$
\|h\|_{[0,T],p}
:=
\left(
\int_0^T \|h(t)\|^p\,\dd t
\right)^{1/p}
$
.
When the interval $[0,T]$ is omitted, the integration is understood
over $\mathbb R_+$.
For a bounded real-valued function $g$ on $E$, we write
$
\|g\|_{E}
:=
\sup_{x\in E}|g(x)|.
$
Suppose now that $E$ is a metric space with metric $d$. For a
real-valued Lipschitz function $f$ on $E$, we define
$
\|f\|_L
:=
\sup_{x\neq y}
\frac{|f(x)-f(y)|}{d(x,y)},
$
and its bounded Lipschitz norm by
$
\|f\|_{BL}
:=
\|f\|_L+\|f\|_E.
$
For two finite Borel measures $\mu$ and $\nu$ on $E$, the bounded
Lipschitz distance is defined by
\begin{equation}\label{2.1}
d_{BL}(\mu,\nu)
:=
\sup_{\|g\|_{BL}\leq1}
\left|
\int_E g\,\dd(\mu-\nu)
\right|.
\end{equation}
We denote by $D([0,T],\mathbb{R}^Q)$ the space of
c\`adl\`ag functions on $[0,T]$. For $x\in D([0,T],E)$ and
$t\in(0,T]$, write
$
x(t-):=\lim_{s\uparrow t}x(s),
$
and, when $E$ is a vector space,
$
\Delta x(t):=x(t)-x(t-).
$
For  real-valued local martingale $M$ and $M'$, we denote
quadratic variation by
$
([M]_t)_{t\geq0},
$
and
their quadratic covariation by
$
([M,M']_t)_{t\geq0}.
$
If $M$ is locally square-integrable we denote its predictable
quadratic variation by
$
(\langle M\rangle_t)_{t\geq0}.
$
For $T>0$, let $\Gamma_T$ denote the set of all strictly increasing
continuous bijections
$
\gamma:[0,T]\longrightarrow[0,T].
$
For $x,y\in D([0,T],\mathbb R^Q)$, define the Skorokhod metric
\begin{equation}\label{eq:skorokhod_metric}
d_S^T(x,y)
:=
\inf_{\gamma\in\Gamma_T}
\max\left\{
\|\gamma-\mathrm{id}\|_{[0,T]},
\|x-y\circ\gamma\|_{[0,T]}
\right\},
\end{equation}
where $\|\cdot\|_{[0,T]}$ denotes the supremum norm.
On $D(\mathbb R_+,\mathbb R^Q)$, we use the Skorokhod
topology and denote by $d_S$ a compatible complete metric.
The resulting metric space is separable;
see \cite[Section~3.5]{ethier1986markov}.
 For a probability distribution $\nu$, the notation
$X\sim\nu$ means that the random variable $X$ has distribution
$\nu$.
Throughout the paper, $C_T$ denotes a finite nonnegative
constant depending only on $T$ and the fixed model parameters,
unless otherwise specified. Its value may change from line
to line.

\subsection{The model}\label{sec:The model}

\begin{Definition}\label{Definition1}

We work on a filtered probability space
$(\Omega,\mathcal F,(\mathcal F_t)_{t\ge0},\mathbf P)$,
where $(\mathcal F_t)$ is the usual augmentation of
the natural filtration generated by the initial labels
and the driving Poisson random measures.
Let $(\pi_i)_{1\leq i\leq N}$ and
$(\widetilde\pi_i)_{1\leq i\leq N}$ be mutually independent
Poisson random measures with respective intensity measures
$\dd s\,\dd z$ and $\dd s\,\dd\theta$,
independent of the i.i.d. initial labels
$(Y_i(0))_{1\leq i\leq N}$ with law $\alpha$.
For $q\neq l$, let
$\gamma_{ql}:[0,\infty)\to[0,\infty)$ be measurable transition
rate functions satisfying
$
\sup_{x\geq 0}\max_{1\leq q\leq Q}
\sum_{l\neq q}\gamma_{ql}(x)\leq\Gamma_0
$
for some constant $\Gamma_0>0$. Define
$
\gamma_{qq}(x):=-\sum_{l\neq q}\gamma_{ql}(x).$
Thus, $-\gamma_{qq}(x)$ is the total exit rate from class $q$
at intensity $x$.
For each $N\geq 1$, the latent class processes
$(Y_i)_{1\leq i\leq N}$ are specified jointly with the
counting processes $(Z_i^{(N)})_{1\leq i\leq N}$ as adapted
c\`adl\`ag solutions of
\begin{equation}
Y_i(t) = Y_i(0) + \int_0^t \int_0^\infty \sum_{q=1}^Q \sum_{l \neq q} (l - q) \, \mathbf{1}_{\left\{Y_i(s-) = q\right\}} \, \mathbf{1}_{\left\{\theta \in I_{ql}\left(\lambda_i^{(N)}(s)\right)\right\}} \,\tilde{\pi}_i(\dd s, \dd \theta).
\label{eq:Y_SDE}
\end{equation}
For each $q\in\{1,\ldots,Q\}$ and $l\neq q$, define
\[
b_{ql}
:=
\begin{cases}
(l-1)\Gamma_0, & l<q,\\
(l-2)\Gamma_0, & l>q.
\end{cases}
\]
For $x,x'\geq0$, define
$
I_{ql}(x)
:=
[b_{ql},b_{ql}+\gamma_{ql}(x)).
$
Then $|I_{ql}(x)|=\gamma_{ql}(x)$, and $
|I_{ql}(x)\triangle I_{ql}(x')|
=
|\gamma_{ql}(x)-\gamma_{ql}(x')|.
$
The intensity process $\lambda^{(N)}_i(t)$ is simultaneously defined by \eqref{eq:intensity}.
Under the continuity assumptions on the coefficients imposed
below, for each fixed deterministic time $t>0$, on the event
$\{Y_i(t)=q\}$, we have, as $\delta\downarrow 0$,
\[
\mathbf P\!\left(
Y_i(t+\delta)=l
\mid Y_i(t)=q,\lambda_i^{(N)}(t)=x
\right)
=
\begin{cases}
\delta\gamma_{ql}(x)+o(\delta),&l\ne q,\\
1+\delta\gamma_{qq}(x)+o(\delta),&l=q.
\end{cases}
\]
 We denote the joint class
trajectory by
$
Y^{(N)}=(Y_1,\ldots,Y_N)\in\mathcal{Y}^N.
$
We denote expectation under $\mathbf{P}$ by $\mathbf{E}$.
\end{Definition}


\begin{Definition}\label{Definition2}
In the setting of \defref{Definition1}, an
$(\mathcal F_t)$-adapted joint process
$(Z_i^{(N)},Y_i)_{1\le i\le N}$
is called a multivariate self-adaptive Hawkes process
with parameters
$(N,Q,f,w,u_0,h,(\gamma_{ql})_{q\ne l},\alpha)$
if, almost surely, the class processes satisfy
\eqref{eq:Y_SDE} and, for all $t\ge0$ and $1\le i\le N$,
\begin{equation}\label{eq:hawkes_thinning}
Z_i^{(N)}(t)
=
\int_0^t\int_0^\infty
\mathbf1_{\{z\le\lambda_i^{(N)}(s)\}}
\,\pi_i(\dd s,\dd z),
\end{equation}
where $\lambda_i^{(N)}$ is defined by
\eqref{eq:intensity}.
\end{Definition}

\begin{remark}\label{remark2}
By the structure of independent Poisson random measures, the joint process defined by \eqref{eq:hawkes_thinning} and \eqref{eq:Y_SDE} is such that, $\mathbf{P}$-almost surely, $Z_i^{(N)}$ and $Z_j^{(N)}$ do not jump simultaneously for all $i \neq j$. Furthermore, $Z_i^{(N)}$ and $Y_i$ do not jump simultaneously, preventing ambiguity in the intensity coupling. For all $i \in \{1,\ldots,N\}$, the compensator of the counting process $Z_i^{(N)}(t)$ is simply
$
\int_0^t \lambda_i^{(N)}(s)\, \dd s
$
(see \textup{\cite{41}} for compensators of increasing processes).
\end{remark}

\begin{hypothesis}\label{hypothesis:1}
We suppose that the activation function $f$ and its derivative $f'$ are Lipschitz continuous with Lipschitz constants $L_f \ge 0$ and $L_f' \ge 0$. Moreover, $f$ is nonnegative or that $f(x) = x$ with $u_0\geq 0, w\geq0$ and $h\geq0$ (linear case).
We also suppose that $h\in C^1(\mathbb{R}_+,\mathbb{R})$ with $h(0)=0$.
In particular, $h$ and $h'$ are bounded on every compact time interval.
The baseline function $u_0$ is such that: for each $q\in\{1,\ldots,Q\}$, the map $t\mapsto u_0(t,q)$ is continuous, and $u_0$ is uniformly bounded, that is,
$
\|u_0\|_{[0,\infty)}= \sup_{t\ge0,\ q\in\{1,\ldots,Q\}} |u_0(t,q)| < \infty.
$
\end{hypothesis}

\begin{hypothesis}\label{hypothesis:weights}
The interaction matrix $w = (w(q,l))_{1 \le q, l \le Q}$ has finite entries. We denote its maximum absolute value by
$ W_0 := \max_{1 \le q, l \le Q} |w(q,l)| < \infty. $
Consequently, for any time $s \ge 0$ and any individuals $i, j \in \{1, \ldots, N\}$, the interaction strength is globally bounded almost surely:
\[|w(Y_i(s-), Y_j(s-))| \le W_0. \]
\end{hypothesis}

\begin{hypothesis}\label{hypothesis:smooth_switching}
For every $q\neq l$, the intensity-dependent transition
rate function $\gamma_{ql}:\mathbb R_+\to\mathbb R_+$
is continuously differentiable. Moreover, there exist
constants $L_\gamma,L_{\gamma'}\geq0$ such that,
for all $q\neq l$ and $x,x'\in\mathbb R_+$,
\begin{align*}
|\gamma_{ql}(x)-\gamma_{ql}(x')|
&\leq L_\gamma|x-x'|,\\
|\gamma_{ql}'(x)-\gamma_{ql}'(x')|
&\leq L_{\gamma'}|x-x'|.
\end{align*}
\end{hypothesis}

\begin{proposition}\label{prop:uniqueness}
Under \textup{\hypref{hypothesis:1}},
\textup{\hypref{hypothesis:weights}} and \textup{\hypref{hypothesis:smooth_switching}} for given initial conditions and
independent Poisson random measure families
$(\pi_i)_{1\le i\le N}$ and $(\tilde{\pi}_i)_{1\le i\le N}$,
there exists a unique adapted joint multivariate self-adaptive Hawkes
process
$
\bigl(Z_i^{(N)}(t),Y_i(t)\bigr)_
{1\le i\le N,\ t\ge0}
$
satisfying equations~\eqref{eq:hawkes_thinning} and
\eqref{eq:Y_SDE} in the pathwise sense. Moreover, for every finite
time horizon $T<\infty$,
\[
\sup_{t\in[0,T]}\sup_{1\le i\le N}
\mathbf E\!\left[Z_i^{(N)}(t)\right]
<\infty.
\]
\end{proposition}
The proof of  \propref{prop:uniqueness} will be given in Section \ref{sec:6.1}.



\subsection{Large population limit process}\label{sec:Large population limit process}

In this section, we characterise the large-population limit of the
particle system \eqref{eq:hawkes_thinning} as $N\to\infty$.
Recall that the transition rates of the latent classes
$(Y_i)_{1\leq i\leq N}$ depend on the corresponding intensities
$\lambda_i^{(N)}$. Hence, the latent classes are generally dependent
for finite $N$. Let
$
\nu^{(N)}
:=
\frac1N\sum_{i=1}^N\delta_{Y_i}
$
denote their empirical distribution on the Skorokhod path space
$
\mathcal Y
:=
D([0,\infty),\{1,\ldots,Q\}).
$
The interaction term in \eqref{eq:intensity} averages
the event contributions of the population, with weights
determined by the class labels at the event times.
Heuristically, as $N\to\infty$, the counting increments
contribute through their limiting intensities, while
the average over particles becomes an integral over
class trajectories with law $\nu$.
For a prescribed receiving class trajectory $y$,
this leads to the intensity equation
\eqref{eq:limit_equation}.
The law $\nu$ must also be consistent with the class
dynamics: it is the law of a limiting class process
whose transition rates depend on the resulting intensity.
We therefore study the intensity equation for a given
$\nu$ before determining the self-consistent pair
$(\lambda,\nu)$.

\begin{theorem}\label{the:uniqueness}
Let $T>0$ and let $\nu$ be a probability measure on
$
\mathcal{Y}.
$
Under \textup{ \hypref{hypothesis:1}} and \textup{\hypref{hypothesis:weights}},
there exists a unique bounded measurable solution
$
\lambda:[0,T]\times\mathcal{Y}\rightarrow\mathbb{R}
$
to \eqref{eq:limit_equation}. Moreover, this solution is nonnegative.
\end{theorem}
 \thmref{the:uniqueness} will be proved in Section \ref{proof2.8}.



\begin{theorem}\label{the:selfconsistent_limit}
In the setting of \textup{\defref{Definition1}}, assume
\textup{\hypref{hypothesis:1}},
\textup{\hypref{hypothesis:weights}}, and
\textup{\hypref{hypothesis:smooth_switching}}.
 Set $\bar Y_i(0)=Y_i(0)$.
There exists a unique pair $(\lambda,\nu)$ such that
\eqref{eq:limit_equation} holds and
$\nu=\mathcal L(\bar Y_i)$.
Here $\bar Y_i$ is an $(\mathcal F_t)$-adapted
c\`adl\`ag process taking values in $\{1,\ldots,Q\}$
and satisfying, almost surely for all $t\ge0$,
\begin{equation}\label{eq:selfconsistent_class}
\bar Y_i(t)
=
\bar Y_i(0)
+
\int_0^t\int_0^\infty
\sum_{q=1}^Q\sum_{l\ne q}
(l-q)\,
\mathbf1_{\{\bar Y_i(s-)=q\}}
\mathbf1_{\{\theta\in I_{ql}(\lambda(s,\bar Y_i))\}}
\,\tilde\pi_i(\dd s,\dd\theta).
\end{equation}
\end{theorem}
The proof of  \thmref{the:selfconsistent_limit} will be given in Section \ref{proof2.9}.



\section{Convergence of the model in large population}\label{sec:Convergence of the model in large population}

\begin{Definition}\label{Def:uniqueness}
Let $(\lambda,\nu)$ be the unique self-consistent pair
given by \textup{\thmref{the:selfconsistent_limit}}.
Use the initial labels and driving Poisson random measures
from \textup{\defref{Definition1}}.
For each $i\ge1$, let $\bar Y_i$ solve
\eqref{eq:selfconsistent_class}, driven by
$\widetilde\pi_i$ and with $\bar Y_i(0)=Y_i(0)$.
Define the corresponding limiting counting process by
\begin{equation}\label{eq:limit_counting_corrected}
\bar Z_i(t)
=
\int_0^t\int_0^\infty
\mathbf{1}_{\{z\le\lambda(s,\bar Y_i)\}}
\,\pi_i(\dd s,\dd z),
\qquad t\ge0.
\end{equation}
\end{Definition}

The resulting pairs $(\bar Y_i,\bar Z_i)_{i\ge1}$ are
independent and identically distributed, with
$\mathcal L(\bar Y_i)=\nu$ for every $i$.

\begin{theorem}\label{thm:large_population}
Let $T>0$. Suppose that
\textup{\hypref{hypothesis:1}},
\textup{\hypref{hypothesis:weights}} and
\textup{\hypref{hypothesis:smooth_switching}}
hold.
Under the coupling specified in
\textup{\defref{Def:uniqueness}},
there exists a constant $C_T<\infty$,
independent of $N$, such that
\begin{align*}
\frac{1}{N}\sum_{i=1}^N
\mathbf E\left[
\sup_{t\in[0,T]}
\left|Z_i^{(N)}(t)-\bar Z_i(t)\right|
\right]
\leq\frac{C_T}{\sqrt N}
\xrightarrow[N\to\infty]{}0,
\end{align*}
and
\begin{align*}
\frac{1}{N}\sum_{i=1}^N
\mathbf P\left(
\sup_{t\in[0,T]}
\mathbf1_{\{Y_i(t)\neq\bar Y_i(t)\}}
=1
\right)
\leq\frac{C_T}{\sqrt N}
\xrightarrow[N\to\infty]{}0.
\end{align*}
\end{theorem}

The proof of \thmref{thm:large_population} will be given in Section \ref{proof3.2}.
We now study the empirical distribution of the joint
counting and class trajectories on the path space
\[
\mathcal S
:=
D([0,T],\mathbb N)
\times D([0,T],\{1,\ldots,Q\}).
\]
In what follows, all trajectories are restricted to
$[0,T]$, and we write
$\nu=\mathcal L(\bar Y_i|_{[0,T]})$
for the law of the restricted limiting class trajectory.
\begin{Definition}\label{def:empirical_measure}
Define the following probability measures on $\mathcal S$:
\begin{align*}
\mu_N(\dd\eta,\dd y)
&:=
\frac1N\sum_{i=1}^N
\delta_{(Z_i^{(N)},Y_i)}(\dd\eta,\dd y),\\
\mu_\infty(\dd\eta,\dd y)
&:=
P_{[0,T]}(\dd\eta\mid y)\,\nu(\dd y),
\end{align*}
where, for a fixed class trajectory $y$,
$P_{[0,T]}(\cdot\mid y)$ denotes the law of an
inhomogeneous Poisson counting process on $[0,T]$,
starting from zero and with intensity
$(\lambda(t,y))_{0\le t\le T}$.
Thus $\mu_\infty=\mathcal L(\bar Z_1,\bar Y_1)$
is deterministic, whereas $\mu_N$ is random.
\end{Definition}

\begin{theorem}\label{thm:empirical_convergence}
Under the assumptions of  \thmref{thm:large_population}, we have
\begin{align*}
\mathbf{E}\left[
d_{BL}(\mu_N,\mu_\infty)
\right]
\xrightarrow[N\to\infty]{}0,
\end{align*}
where $d_{BL}$ is the bounded Lipschitz distance introduced in
\eqref{2.1}.
\end{theorem}

The proof of \thmref{thm:empirical_convergence} will be given in Section \ref{proof3.4}.

\section{Fluctuation Limits}\label{sec:4}
We now study the $\sqrt N$-scaled fluctuations of the
class-specific empirical mean counts around their
deterministic mean-field limits.
Throughout this section, $(\lambda,\nu)$ denotes
the self-consistent pair from
\thmref{the:selfconsistent_limit}.

\subsection{Fluctuation process and Volterra representation}

To identify the fluctuation structure, we first group the interactions
in \eqref{eq:intensity} according to the latent classes. Since
$
w(Y_i(s-),Y_j(s-))
=
\sum_{l=1}^Q w(Y_i(s-),l)\mathbf1_{\{Y_j(s-)=l\}},
$
we obtain
\begin{align}
\lambda_i^{(N)}(t)
&=
f\left(
u_0(t,Y_i(t-))
+\frac1N\sum_{l=1}^Q\sum_{j=1}^N
\int_0^{t-}
w(Y_i(s-),l)\mathbf1_{\{Y_j(s-)=l\}}
h(t-s)\,\dd Z_j^{(N)}(s)
\right)\nonumber\\
&=
f\left(
u_0(t,Y_i(t-))
+\sum_{l=1}^Q\int_0^{t-}
w(Y_i(s-),l)h(t-s)\,
\dd\left(\frac1N\sum_{j=1}^N Z_{j,l}^{(N)}(s)\right)
\right),
\label{eq:hawkes4}
\end{align}
where
$
Z_{i,q}^{(N)}(t)
:=
\int_0^t\mathbf1_{\{Y_i(s-)=q\}}\,\dd Z_i^{(N)}(s)
$
counts the events emitted by particle $i$ while it is in class $q$.
For the limiting particle, define
$
\bar Z_{i,q}(t)
:=
\int_0^t\mathbf1_{\{\bar Y_i(s-)=q\}}\,\dd\bar Z_i(s),
$ where $\bar Z_i$ satisfies
\eqref{eq:limit_counting_corrected}.
Applying the coupling estimates in the proof of
\thmref{thm:large_population} to the class-specific
counts yields
\begin{align*}
\frac1N\sum_{i=1}^N
\mathbf E\left[
\sup_{t\in[0,T]}
|Z_{i,q}^{(N)}(t)-\bar Z_{i,q}(t)|
\right]
\leq \frac{C_T}{\sqrt N}.
\end{align*}
For $y\in\mathcal Y$, set
$
\lambda_q(t,y)
:=
\mathbf1_{\{y(t-)=q\}}\lambda(t,y),
$
and define
$
m_q(t)
:=
\mathbf E[\lambda_q(t,\bar Y_i)]
=
\int_{\mathcal Y}\lambda_q(t,y)\,\nu(\dd y).
$
Since the limiting class processes have common law $\nu$,
this definition does not depend on $i$.
By \lemref{prop:LLN_class},
we have
\[
\mathbf E\left[
\sup_{t\leq T}
\left|
\frac1N\sum_{i=1}^N Z_{i,q}^{(N)}(t)
-\int_0^t m_q(s)\,\dd s
\right|
\right]
\xrightarrow[N\to\infty]{}0.
\]
We study the corresponding fluctuations
\begin{align}
V_q^{(N)}(t)
:=
\frac{1}{\sqrt{N}}\sum_{i=1}^N \left(
Z_{i,q}^{(N)}(t)
-\int_0^t m_q(s)\,\dd s
\right),
\qquad t\in[0,T],\quad q\in\{1,\ldots,Q\}.
\label{eq:ctls66}
\end{align}
Define
$
\lambda_{i,q}^{(N)}(t)
:=
\lambda_i^{(N)}(t)\mathbf1_{\{Y_i(t-)=q\}}.
$
Using \eqref{eq:hawkes4} together with \eqref{eq:ctls66}
\label{eq:ctls5}, we can write
$\lambda_{i,q}^{(N)}(t)$ as
\begin{align}
\lambda_{i,q}^{(N)}(t)
&=
f\Bigg(
u_0(t,Y_i(t-))
+\sum_{l=1}^Q\int_0^t
w(Y_i(s-),l)h(t-s)m_l(s)\,\dd s
\nonumber\\
&\hspace{25mm}
+\frac1{\sqrt N}\sum_{l=1}^Q
\int_0^t w(Y_i(s-),l)h(t-s)\,\dd V_l^{(N)}(s)
\Bigg)\mathbf1_{\{Y_i(t-)=q\}}
\nonumber\\
&=
f\left(x(t,Y_i)+\frac1{\sqrt N}
\sum_{l=1}^Q X_{i,l}^{(N)}(t)\right)
\mathbf1_{\{Y_i(t-)=q\}},
\label{eq:ctls6}
\end{align}
where
\begin{align}
x(t,y)
:=
u_0(t,y(t-))
+
\sum_{l=1}^Q\int_0^t
w(y(s-),l)h(t-s)m_l(s)\,\dd s
\label{eq:ctls7}
\end{align}
\begin{align}
X_{i,l}^{(N)}(t)
:=
\int_0^t w(Y_i(s-),l)h(t-s)\,\dd V_l^{(N)}(s).
\label{eq:ctls8}
\end{align}
To study the fluctuations of the empirical class-specific
intensity around its limit $m_q(t)$, we write
\begin{align}
\frac1{\sqrt N}\sum_{i=1}^N
\bigl(\lambda_{i,q}^{(N)}(t)-m_q(t)\bigr)
=:\mathcal H_q^{(N)}(t)+\mathcal D_q^{(N)}(t)+\mathcal B_q^{(N)}(t).
\label{eq:ctls11}
\end{align}
where
\begin{align}
\mathcal H_q^{(N)}(t)
&:=
\frac1{\sqrt N}\sum_{i=1}^N
\bigl(\lambda_{i,q}^{(N)}(t)-\lambda_q(t,Y_i)\bigr),
\label{eq:ctls101}\\
\mathcal D_q^{(N)}(t)
&:=
\frac1{\sqrt N}\sum_{i=1}^N\bigl(\lambda_q(t,Y_i)-\lambda_q(t,\bar Y_i)\bigr),
\label{eq:ctls178}\\
\mathcal B_q^{(N)}(t)
&:=
\frac1{\sqrt N}\sum_{i=1}^N
\bigl(\lambda_q(t,\bar Y_i)-m_q(t)\bigr)
.
\label{eq:class_feedback_split}
\end{align}
The term in \eqref{eq:ctls178} captures the effect of the
endogenous class dynamics, while that in
\eqref{eq:class_feedback_split} represents the empirical
fluctuations of the independent limiting particles.
Using $f(x(t,Y_i))=\lambda(t,Y_i)$ from
\eqref{eq:limit_equation}, we expand $f$ to first order
around $x(t,Y_i)$ and obtain
\begin{align}
\mathcal H_q^{(N)}(t)=
\frac1{\sqrt N}\sum_{i=1}^N
\bigl(\lambda_{i,q}^{(N)}(t)-\lambda_q(t,Y_i)\bigr)
&\approx
\frac1N\sum_{i=1}^N
f'(x(t,Y_i))\mathbf1_{\{Y_i(t-)=q\}}
\sum_{l=1}^Q X_{i,l}^{(N)}(t).
\label{eq:ctls14}
\end{align}

The expansion in \eqref{eq:ctls14} accounts for
intensity perturbations along fixed class trajectories.
However, these perturbations also affect the transition
rates and hence the distribution of subsequent class
trajectories. This indirect effect is captured by
$\mathcal D_q^{(N)}$.
At the fluctuation scale, the coupling estimate in
\thmref{thm:large_population} alone does not imply
that this term vanishes.
To identify its first-order contribution, we introduce
a backward value functional that measures the effect
of a class transition on the expected cumulative
class-specific intensity.

\subsection{Volterra equation and resolvent kernel}

\begin{Definition}\label{Definition5}
Fix $T>0$ and $i\in\{1,\ldots,N\}$.
For $s\in[0,T]$ and a fixed realization $\omega\in\Omega$,
write
\[
y_i^{[0,s)}(u)=Y_i(u,\omega),
\qquad
\bar y_i^{[0,s)}(u)=\bar Y_i(u,\omega),
\quad 0\le u<s.
\]
The following construction applies to any prescribed
history obtained by restricting a path in $\mathcal Y$
to $[0,s)$. We present it for $y_i^{[0,s)}$,
with the same construction for $\bar y_i^{[0,s)}$
and the corresponding barred notation.
For $z\in\{1,\ldots,Q\}$, define the reference
continuation process $Y_i^{z,[0,s)}$ on $[0,T]$ by
\[
Y_i^{z,[0,s)}(u)
=
\begin{cases}
y_i^{[0,s)}(u), & 0\le u<s,\\[2mm]
z, & u=s,
\end{cases}
\]
and, for $s<u\le T$,
\begin{align*}
Y_i^{z,[0,s)}(u)
={}&z+
\int_{(s,u]}\int_0^\infty
\sum_{p=1}^{Q}\sum_{r\ne p}
(r-p)\,
\mathbf1_{\{Y_i^{z,[0,s)}(v-)=p\}}
\mathbf1_{\{
\theta\in I_{pr}(\lambda(v,Y_i^{z,[0,s)}))
\}}
\,\widetilde\pi_i(dv,d\theta).
\end{align*}
Here $\lambda$ and $\widetilde\pi_i$ are as in
\eqref{eq:limit_equation} and
\eqref{eq:selfconsistent_class}, respectively.
For $s=0$, the histories are empty, and evaluation at
$z=\bar Y_i(0)$ gives
$
Y_i^{\bar Y_i(0),[0,0)}
=
\bar Y_i^{\bar Y_i(0),[0,0)}
=
\bar Y_i
$
almost surely.
For $t\in[s,T]$ and $q\in\{1,\ldots,Q\}$,
define the backward value functional by
\[
\mathcal U_{q,t}(y_i^{[0,s)},z)
:=
\mathbf E\left[
\int_0^t
\lambda_q(u,Y_i^{z,[0,s)})\,du
\right],
\]
where the expectation is taken over the future Poisson
increments with the prescribed history held fixed.
For $0\le s\le t$ and any distinct classes
$p,p'\in\{1,\ldots,Q\}$, define
\[
\Delta_{pp'}\mathcal U_{q,t}
(y_i^{[0,s)})
:=
\mathcal U_{q,t}(y_i^{[0,s)},p')
-
\mathcal U_{q,t}(y_i^{[0,s)},p).
\]
When $s>0$ and $p=y_i^{[0,s)}(s-)$,
this increment measures the change in the expected
cumulative class-$q$ intensity resulting from
a transition from $p$ to $p'$ at time $s$.
\end{Definition}


To analyze the linear term in the fluctuation
decomposition, we consider the following
multi-class Volterra integral equation of
the second kind, with prescribed forcing
term $F=(F_1,\ldots,F_Q)$:
\begin{equation}
G_q(t)
=
F_q(t)
+
\sum_{l=1}^Q
\int_0^t
\kappa_{q,l}(t,s)G_l(s)\,\dd s,
\qquad q\in\{1,\ldots,Q\}.
\label{eq:volterra_fluctuation}
\end{equation}
Here, for $0\le s\le t\le T$,
the deterministic kernel is given by
\begin{align}
\kappa_{q,l}(t,s)
={}&
\int_s^t
\Big[
a_{q,l}(r,s)h'(r-s)
-h(r-s)\partial_s a_{q,l}(r,s)
\Big]\,\dd r
\nonumber\\
&+
\int_s^t
\Big[
h'(r-s)\mathscr A_{q,l}(t,r,s)
-h(r-s)\partial_s
\mathscr A_{q,l}(t,r,s)
\Big]\,\dd r.
\label{eq:kappa_multiclass}
\end{align}
The coefficients $a_{q,l}$ and
$\mathscr A_{q,l}$ are defined by
\begin{align}
a_{q,l}(t,s)
:={}&
\mathbf E\left[
f'(x(t,\bar Y_1))
\mathbf1_{\{\bar Y_1(t-)=q\}}
w(\bar Y_1(s-),l)
\right],
\label{eq:ctls156}
\end{align}
and
\begin{align}
\mathscr A_{q,l}(t,s,u)
:={}&
\mathbf E\Bigg[
f'(x(s,\bar Y_1))
w(\bar Y_1(u-),l)
\sum_{r\ne\bar Y_1(s-)}
\gamma'_{\bar Y_1(s-),r}
\bigl(\lambda(s,\bar Y_1)\bigr)
\Delta_{\bar Y_1(s-),r}
\mathcal U_{q,t}
(\bar y_1^{[0,s)})
\Bigg],
\label{eq:switching_response_coefficient}
\end{align}
for $0\le u\le s\le t\le T$.
At time zero, we use the convention
$\bar Y_1(0-)=\bar Y_1(0)$.
By \hypref{hypothesis:1},
\ref{hypothesis:weights}, and
\ref{hypothesis:smooth_switching},
together with the bounded switching rates
in \defref{Definition1},
we have
$
|a_{q,l}(r,s)|\le L_fW_0
$
and
$
|a_{q,l}(r,s_2)-a_{q,l}(r,s_1)|
\le 2L_fW_0\Gamma_0|s_2-s_1|.
$
Hence $a_{q,l}(r,\cdot)$ is absolutely
continuous, with
\begin{equation}
|\partial_s a_{q,l}(r,s)|
\le 2L_fW_0\Gamma_0
\label{eq:a_derivative_bound}
\end{equation}
for almost every $0<s<r\le T$.
Similarly, by the definition of
$\mathcal U_{q,t}$ and the boundedness
of $\lambda$ on $[0,T]\times\mathcal Y$,
\[
|\Delta_{pp'}\mathcal U_{q,t}(y^{[0,r)})|
\le 2\|\lambda\|_{[0,T]\times\mathcal Y}(t-r).
\]
Together with the preceding hypotheses,
this implies
\[
|\mathscr A_{q,l}(t,r,s)|\le C_T,
\qquad
|\mathscr A_{q,l}(t,r,s_2)
-\mathscr A_{q,l}(t,r,s_1)|
\le C_T|s_2-s_1|.
\]
where
$
C_T
=
2L_fW_0(Q-1)L_\gamma
\|\lambda\|_{[0,T]\times\mathcal Y}
T(1+2\Gamma_0).
$
Consequently, $\mathscr A_{q,l}(t,r,\cdot)$
is absolutely continuous and admits
a jointly measurable weak derivative.
Thus, for some $B_T<\infty$,
\begin{equation}
|\mathscr A_{q,l}(t,r,s)|
+
|\partial_s\mathscr A_{q,l}(t,r,s)|
\le B_T
\label{eq:A_kernel_bound}
\end{equation}
for almost every $0<s<r\le t\le T$.
Indeed, by \eqref{eq:a_derivative_bound}
and \eqref{eq:A_kernel_bound},
\begin{align}
|\kappa_{q,l}(t,s)|
\le{}&
L_fW_0\int_s^t
\Big(
|h'(r-s)|
+2\Gamma_0|h(r-s)|
\Big)\,\dd r+
B_T\int_s^t
\Big(
|h'(r-s)|+|h(r-s)|
\Big)\,\dd r \nonumber\\
\le{}&M_T,
\label{eq:kappa_bound}
\end{align}
where
\begin{align*}
M_T
:={}&
L_fW_0\left(
\|h'\|_{[0,T],1}
+2\Gamma_0\|h\|_{[0,T],1}
\right)+
B_T\left(
\|h'\|_{[0,T],1}
+\|h\|_{[0,T],1}
\right)
<\infty.
\end{align*}
Define the iterated kernels by
$
(\kappa^{\otimes1})_{q,l}(t,s)
:=\kappa_{q,l}(t,s)
$
and, for $n\ge1$,
\begin{equation}
(\kappa^{\otimes(n+1)})_{q,l}(t,s)
:=
\sum_{k=1}^Q
\int_s^t
\kappa_{q,k}(t,r)
(\kappa^{\otimes n})_{k,l}(r,s)
\,\dd r.
\label{eq:kappa_tensor_n}
\end{equation}
By \eqref{eq:kappa_bound},
$
|(\kappa^{\otimes1})_{q,l}(t,s)|
\le M_T
$
and
$
|(\kappa^{\otimes2})_{q,l}(t,s)|
\le QM_T^2(t-s).
$
More generally, induction in
\eqref{eq:kappa_tensor_n} yields
\begin{equation}
|(\kappa^{\otimes n})_{q,l}(t,s)|
\le
Q^{n-1}M_T^n
\frac{(t-s)^{n-1}}{(n-1)!},
\qquad n\ge1,
\label{eq:kappa_tensor_bound}
\end{equation}
for all $0\le s\le t\le T$.
Indeed, the induction step follows from
\begin{align*}
&\sum_{k=1}^Q\int_s^t
M_TQ^{n-1}M_T^n
\frac{(r-s)^{n-1}}{(n-1)!}
\,\dd r=
Q^nM_T^{n+1}
\frac{(t-s)^n}{n!}.
\end{align*}
The resolvent kernel associated with
$\kappa$ is defined by
\begin{equation}
K_{q,l}(t,s)
:=
\sum_{n=1}^{\infty}
(\kappa^{\otimes n})_{q,l}(t,s),
\qquad 0\le s\le t.
\label{eq:resolvent_kernel}
\end{equation}
By \eqref{eq:kappa_tensor_bound},
the series converges absolutely and
uniformly on every finite time triangle.
Moreover,
\begin{align}
|K_{q,l}(t,s)|
&\le
\sum_{n=1}^{\infty}
Q^{n-1}M_T^n
\frac{(t-s)^{n-1}}{(n-1)!}
=
M_Te^{QM_T(t-s)}
\le M_Te^{QM_TT}.
\label{eq:resolvent_bound}
\end{align}
Termwise integration gives the
resolvent identity
\begin{align*}
K_{q,l}(t,s)
={}&
\kappa_{q,l}(t,s)
+
\sum_{k=1}^Q\int_s^t
\kappa_{q,k}(t,r)
K_{k,l}(r,s)\,\dd r.
\end{align*}
For
$F\in L^1_{\mathrm{loc}}
([0,\infty),\mathbb R^Q)$,
define
\begin{align*}
\Phi(F)_q(t)
:=
F_q(t)
+
\sum_{l=1}^Q
\int_0^t K_{q,l}(t,s)
F_l(s)\,\dd s.
\end{align*}
By ~\lemref{lem:resolvent_multiclass},
$\Phi(F)$ is the unique locally
integrable solution of
\eqref{eq:volterra_fluctuation},
with equality and uniqueness
understood almost everywhere.
For c\`adl\`ag $F$, the formula
defines a c\`adl\`ag solution
satisfying the equation at every time.

\subsection{Main results}


\begin{theorem}\label{thm:fluctuation_limit}
Assume \textup{\hypref{hypothesis:1},
\ref{hypothesis:weights}}, and
\textup{\ref{hypothesis:smooth_switching}}, together
with the bounded transition-rate condition
in \textup{~\defref{Definition1}}.
Let $V^{(N)}=(V_1^{(N)},\ldots,V_Q^{(N)})^\intercal$
be defined by \eqref{eq:ctls66}.
Then, for every $T>0$,
\begin{align*}
V^{(N)}\Longrightarrow\mathcal V
\qquad\text{in }D([0,T],\mathbb R^Q),
\end{align*}
where $\mathcal V=(\mathcal V_1,\ldots,
\mathcal V_Q)^\intercal$ is a centred
continuous Gaussian process given by
\begin{equation}\label{eq:limit_resolvent}
\mathcal V_q(t)
=
F_q(t)+
\sum_{l=1}^Q
\int_0^t K_{q,l}(t,s)F_l(s)\,\dd s,
\qquad t\in[0,T],
\end{equation}
for $q=1,\ldots,Q$, with
$F=\mathcal W+\mathcal G$ and $K$
defined by \eqref{eq:resolvent_kernel}.
Here $\mathcal W_q(t)=\int_0^t\sqrt{m_q(s)}\,\dd W_q(s)$
for independent standard Brownian motions
$W_1,\ldots,W_Q$, and $\mathcal G$ is an
independent centred continuous Gaussian
process with covariance
\eqref{eq:integrated_B_covariance}.
Equivalently, $\mathcal V$ is the
unique continuous solution of
\begin{equation}\label{eq:limit_volterra}
\mathcal V_q(t)
=
F_q(t)+
\sum_{l=1}^Q
\int_0^t
\kappa_{q,l}(t,s)\mathcal V_l(s)\,\dd s,
\qquad t\in[0,T],
\end{equation}
where $\kappa$ is defined by
\eqref{eq:kappa_multiclass}.
\end{theorem}

\begin{proof}
Fix $T>0$. By \eqref{eq:ctls66} and
\eqref{eq:ctls11}, the fluctuation process
admits the Doob--Meyer decomposition
\begin{equation}\label{eq:ctls79}
V_q^{(N)}(t)
=
\overline M_q^{(N)}(t)+L_q^{(N)}(t),
\end{equation}
where
\[
\overline M_q^{(N)}(t)
:=
\frac1{\sqrt N}\sum_{i=1}^N
\left(
Z_{i,q}^{(N)}(t)
-\int_0^t\lambda_{i,q}^{(N)}(s)\,\dd s
\right)
\]
and
\begin{align*}
L_q^{(N)}(t)
:={}&
\frac1{\sqrt N}\sum_{i=1}^N
\left(
\int_0^t\lambda_{i,q}^{(N)}(s)\,\dd s
-\int_0^t m_q(s)\,\dd s
\right)
=
\int_0^t
\left(
\mathcal H_q^{(N)}(s)
+\mathcal D_q^{(N)}(s)
+\mathcal B_q^{(N)}(s)
\right)\,\dd s.
\end{align*}
Set
\[
F_q^{(N)}(t)
:=
\overline M_q^{(N)}(t)
+\int_0^t\mathcal B_q^{(N)}(s)\,\dd s.
\]
Applying integration by parts to \eqref{eq:ctls8}
and using $h(0)=V_l^{(N)}(0)=0$, we obtain
\begin{align}
X_{i,l}^{(N)}(t)
&=
\int_0^t V_l^{(N)}(s)w(Y_i(s-),l)h'(t-s)\,\dd s
-
\sum_{0<s\leq t}
V_l^{(N)}(s-)h(t-s)\Delta w(Y_i(s),l),
\label{eq:ctls10}
\end{align}
where
$\Delta w(Y_i(s),l):=w(Y_i(s),l)-w(Y_i(s-),l)$.
By \eqref{eq:ctls79}, \eqref{eq:ctls11}, \eqref{eq:class_switching_response_operator} and \eqref{eq:kappa_multiclass}, we have
\begin{align*}
V_q^{(N)}(t)
={}&F_q^{(N)}(t)+r_q^{(N)}(t)\nonumber\\
&+
\frac1N\sum_{i=1}^N\sum_{l=1}^Q
\int_0^t
f'(x(s,Y_i))
\mathbf1_{\{Y_i(s-)=q\}}
\int_0^s
V_l^{(N)}(u)
w(Y_i(u-),l)h'(s-u)
\,\dd u\,\dd s\nonumber\\
&-
\frac1N\sum_{i=1}^N\sum_{l=1}^Q
\int_0^t
f'(x(s,Y_i))
\mathbf1_{\{Y_i(s-)=q\}}
\sum_{0<u\le s}
V_l^{(N)}(u-)
h(s-u)\Delta w(Y_i(u),l)
\,\dd s\nonumber\\
&+\mathcal R_q^{(N)}(t)
+\left[
\int_0^t\mathcal D_q^{(N)}(s)\,\dd s
-\mathcal R_q^{(N)}(t)
\right]
\nonumber\\
=&
F_q^{(N)}(t)+\rho_q^{(N)}(t)\nonumber\\
&+\sum_{l=1}^Q
\int_0^t V_l^{(N)}(u)
\int_u^t
\Big[
a_{q,l}(s,u)h'(s-u)
-h(s-u)\partial_u a_{q,l}(s,u)
\Big]\,\dd s\,\dd u
+\mathcal R_q^{(N)}(t)\nonumber\\
=&
F_q^{(N)}(t)+\rho_q^{(N)}(t)
+\sum_{l=1}^Q
\int_0^t
V_l^{(N)}(s)\kappa_{q,l}(t,s)\,\dd s.
\end{align*}
where
\begin{align}
r_q^{(N)}(t)
:={}&
\int_0^t\mathcal H_q^{(N)}(s)\,\dd s
-
\frac1N\sum_{i=1}^N
\int_0^t
f'(x(s,Y_i))
\mathbf1_{\{Y_i(s-)=q\}}
\sum_{l=1}^Q X_{i,l}^{(N)}(s)
\,\dd s.
\label{eq:finite_volterra1}
\end{align}
and
\begin{align*}
\rho_q^{(N)}(t)
:={}&
\int_0^t
\left(
\mathcal H_q^{(N)}(s)
+\mathcal D_q^{(N)}(s)
\right)\,\dd s-
\sum_{l=1}^Q
\int_0^t
\kappa_{q,l}(t,s)V_l^{(N)}(s)\,\dd s\nonumber\\
={}&r_q^{(N)}(t)+\Bigg[
\frac1N\sum_{i=1}^N\int_0^t
f'(x(s,Y_i))
\mathbf1_{\{Y_i(s-)=q\}}
\sum_{l=1}^Q X_{i,l}^{(N)}(s)\,\dd s\nonumber\\
&\quad-
\sum_{l=1}^Q\int_0^t V_l^{(N)}(u)
\int_u^t
\Big[
a_{q,l}(s,u)h'(s-u)
-h(s-u)\partial_u a_{q,l}(s,u)
\Big]\,\dd s\,\dd u
\Bigg]\nonumber\\
&+
\Bigg[
\int_0^t\mathcal D_q^{(N)}(s)\,\dd s
-\mathcal R_q^{(N)}(t)
\Bigg].
\end{align*}
By \lemref{lem:remainder_convergence},
$
\sup_{0\le t\le T}|r_q^{(N)}(t)|
\xrightarrow[N\to\infty]{\mathbf P}0.
$
By \eqref{eq:ctls10},
~
\lemref{lem:C_remainder_convergence}, \lemref{lem:remainder_convergence},
\lemref{lem:J_remainder_convergence},
and \propref{the:class_switching_response},
together with Fubini's theorem, we obtain
\begin{equation}\label{eq:rho_convergence}
\max_{1\le q\le Q}
\sup_{0\le t\le T}
|\rho_q^{(N)}(t)|
\xrightarrow[N\to\infty]{\mathbf P}0.
\end{equation}
By Lemma~\ref{lem:joint_driving_clt}
and the continuous mapping theorem,
\begin{align*}
F^{(N)}\Longrightarrow
F:=\mathcal W+\mathcal G
\qquad\text{in }D([0,T],\mathbb R^Q),
\end{align*}
where $\mathcal W$ and $\mathcal G$
are independent centred continuous
Gaussian processes.
Moreover, by \eqref{eq:rho_convergence}
and \eqref{eq:skorokhod_metric},
\[
d_S^T\bigl(
F^{(N)}+\rho^{(N)},F^{(N)}
\bigr)
\le
\sup_{0\le t\le T}
\|\rho^{(N)}(t)\|_{\mathbb R^Q}
\xrightarrow[N\to\infty]{\mathbf P}0.
\]
Hence, Slutsky's theorem yields
\[
F^{(N)}+\rho^{(N)}
\Longrightarrow F
\qquad\text{in }D([0,T],\mathbb R^Q).
\]
By \lemref{lem:resolvent_multiclass},
\[
V^{(N)}
=
\Phi(F^{(N)}+\rho^{(N)}).
\]
Since $\Phi$ is Skorokhod continuous by
Corollary~\ref{cor:multiclass_skorokhod_continuity},
the continuous mapping theorem gives
\[
V^{(N)}
\Longrightarrow
\Phi(F)=\mathcal V
\qquad\text{in }D([0,T],\mathbb R^Q).
\]
By the resolvent representation,
$\mathcal V$ satisfies
\eqref{eq:limit_resolvent} and is the unique
continuous solution of \eqref{eq:limit_volterra}.\hfill $\square$
\end{proof}

\begin{remark}
When $Q=1$, the latent class path is identically equal to $1$.
Hence $\mathscr A_{1,1}\equiv0$, $\mathcal G\equiv0$, and
\[
\kappa_{1,1}(t,s)
=
w(1,1)\int_s^t
f'\bigl(x(r,\bar Y_1)\bigr)h'(r-s)\,\dd r.
\]
For a constant baseline, absorbing it into $f$ and absorbing
$w(1,1)$ into $h$ yields the scalar Volterra fluctuation
equation of Heesen and Stannat \cite{heesen2021},
under the assumptions of that paper.

If $\gamma'_{ql}\equiv0$ for every $q\ne l$, the class-transition
rates are independent of the event intensity.
Consequently, $\mathscr A_{q,l}\equiv0$, and the second
integral in \eqref{eq:kappa_multiclass} vanishes.
The first integral remains, and the Gaussian term
$\mathcal G$ need not vanish, since the latent class
trajectories may still be random.
\end{remark}

\begin{corollary}\label{cor:weighted_input_clt}
Assume the hypotheses of
~\textup{\thmref{thm:fluctuation_limit}}.
For each fixed $i\ge1$ and $T>0$,
let $X_{i,l}^{(N)}$ be defined by
\eqref{eq:ctls8}. Then
\[
(X_{i,1}^{(N)},\ldots,X_{i,Q}^{(N)})
\Longrightarrow
(\mathcal X_{i,1},\ldots,\mathcal X_{i,Q})
\quad\text{in }C([0,T],\mathbb R^Q),
\]
where
\begin{align}
\mathcal X_{i,l}(t)
={}&
\int_0^t
\mathcal V_l(s)
w(\bar Y_i(s-),l)h'(t-s)\,\dd s
-
\sum_{0<s\le t}
\mathcal V_l(s)h(t-s)
\Delta w(\bar Y_i(s),l),
\label{eq:weighted_input_limit}
\end{align}
and $\bar Y_i$ is a reference class
process independent of $\mathcal V$.
\end{corollary}

\begin{proof}
Fix $i\ge1$ and $T>0$.
By \eqref{eq:class_feedback_split},
\[
F_q^{(N)}(t)
-\frac1{\sqrt N}\sum_{j=1}^N
\left(
\bar Z_{j,q}(t)
-\int_0^t m_q(s)\,\dd s
\right)
=
\overline M_q^{(N)}(t)
-\widehat M_q^{(N)}(t).
\]
Hence, the martingale coupling estimate
in the proof of
\lemref{lem:joint_driving_clt} gives
\[
\sup_{0\le t\le T}
\left|
F_q^{(N)}(t)
-\frac1{\sqrt N}\sum_{j=1}^N
\left(
\bar Z_{j,q}(t)
-\int_0^t m_q(s)\,\dd s
\right)
\right|
\xrightarrow{\mathbf P}0.
\]
For fixed $i$, the contribution of
the $i$-th reference particle is
$o_{\mathbf P}(1)$ uniformly on $[0,T]$.
After removing this contribution, the
remaining sum is independent of
$\bar Y_i$ by independence of the
reference particles. Hence the limiting
fluctuation $F$ is independent of
$\bar Y_i$.
By the Volterra representation,
\[
V^{(N)}=\Phi(F^{(N)}+\rho^{(N)}).
\]
Since \eqref{eq:rho_convergence} implies
$\rho^{(N)}\to0$ uniformly in probability,
Slutsky's theorem yields
\[
(F^{(N)}+\rho^{(N)},\bar Y_i)
\Longrightarrow(F,\bar Y_i).
\]
By \eqref{eq:Delta_final} and
\eqref{eq:R_average}, together with
exchangeability,
\[
\mathbf P\left(
Y_i(s)\ne\bar Y_i(s)
\text{ for some }s\in[0,T]
\right)\longrightarrow0.
\]
Hence, the joint convergence of
$(F^{(N)},\bar Y_i)$,
\eqref{eq:rho_convergence},
and the Skorokhod continuity of $\Phi$
in~\corref{cor:multiclass_skorokhod_continuity}
yield, by Slutsky's theorem and the
continuous mapping theorem,
\begin{equation}\label{eq:weighted_joint_clt}
(V^{(N)},Y_i)
\Longrightarrow(\mathcal V,\bar Y_i).
\end{equation}
By the integration-by-parts identity
\eqref{eq:ctls10},
\begin{align*}
X_{i,l}^{(N)}(t)
={}&
\int_0^t V_l^{(N)}(s)
w(Y_i(s-),l)h'(t-s)\,\dd s-
\sum_{0<s\le t}
V_l^{(N)}(s-)
h(t-s)\Delta w(Y_i(s),l).
\end{align*}
Since $\mathcal V$ is continuous and
$\bar Y_i$ has finitely many jumps
on $[0,T]$ almost surely, the
Skorokhod convergence of the pair
implies uniform convergence of the
two terms in \eqref{eq:ctls10},
using $h\in C^1$ and $h(0)=0$.
Hence, by \eqref{eq:weighted_joint_clt}
and the continuous mapping theorem,
\[
(X_{i,1}^{(N)},\ldots,X_{i,Q}^{(N)})
\Longrightarrow
(\mathcal X_{i,1},\ldots,\mathcal X_{i,Q})
\]
in $C([0,T],\mathbb R^Q)$,
where $\mathcal X_{i,l}$ is given by
\eqref{eq:weighted_input_limit}.\hfill $\square$
\end{proof}


For $T>0$, let $D_-([0,T],\mathbb R)$ denote the space
of functions that are left-continuous on $(0,T]$ and
have right limits on $[0,T)$.
We equip this space with the Skorokhod topology
induced by the same time-change formula as in
\eqref{eq:skorokhod_metric}, applied to functions
in $D_-([0,T],\mathbb R)$.

\begin{corollary}
\label{cor:intensity_fluctuation}
Assume the hypotheses of
\textup{\thmref{thm:fluctuation_limit}}, and use the coupling
specified in \textup{\thmref{thm:large_population}}.
For each fixed $i\geq1$ and $T>0$,
\[
\sqrt{N}\left(
\lambda_i^{(N)}-\lambda(\cdot,\bar Y_i)
\right)
\underset{N\to\infty}{\Longrightarrow}\sigma_i
\qquad\text{in }D_-([0,T],\mathbb R),
\]
where
\[
\sigma_i(t)
=
f'\bigl(x(t,\bar Y_i)\bigr)
\sum_{l=1}^Q\mathcal X_{i,l}(t),
\qquad t\in[0,T].
\]
Here $x$ and $\mathcal X_{i,l}$ are defined in
\eqref{eq:ctls7} and \eqref{eq:weighted_input_limit},
respectively.
The convergence holds jointly with $\bar Y_i$.
Conditionally on $\bar Y_i$, the process $\sigma_i$
is centred Gaussian.
\end{corollary}

\begin{proof}
Fix $i\geq1$ and $T>0$.
Under the stated assumptions, the memory terms
are continuous, while the baseline terms use
the left limits of the class paths.
Thus the intensity processes have paths in
$D_-([0,T],\mathbb R)$.
By \eqref{eq:weighted_joint_clt} and the argument
in the proof of
\corref{cor:weighted_input_clt},
\[
\left(\sum_{l=1}^Q X_{i,l}^{(N)},Y_i\right)
\Longrightarrow
\left(\sum_{l=1}^Q\mathcal X_{i,l},\bar Y_i\right)
\]
in
$C([0,T],\mathbb R)
\times D([0,T],\{1,\ldots,Q\})$.
In particular, the supremum norms of the sums
are tight.
For finite-state class paths, Skorokhod time
changes match both the class labels and their
left limits for all sufficiently large indices.
The memory terms converge uniformly, and
$u_0(\cdot,q)$ is continuous for each $q$.
The continuous mapping theorem therefore gives
\[
\left(
f'(x(\cdot,Y_i))
\sum_{l=1}^Q X_{i,l}^{(N)},Y_i
\right)
\Longrightarrow
(\sigma_i,\bar Y_i)
\]
in
$D_-([0,T],\mathbb R)
\times D([0,T],\{1,\ldots,Q\})$.
By \eqref{eq:ctls6} and Taylor's formula,
\[
\begin{aligned}
&\left\|
\sqrt{N}\left(
\lambda_i^{(N)}-\lambda(\cdot,Y_i)
\right)
-
f'(x(\cdot,Y_i))
\sum_{l=1}^Q X_{i,l}^{(N)}
\right\|_{[0,T]}\leq
\frac{L_f'}{2\sqrt{N}}
\left\|
\sum_{l=1}^Q X_{i,l}^{(N)}
\right\|_{[0,T]}^2
\xrightarrow[N\to\infty]{\mathbf P}0.
\end{aligned}
\]
Moreover, \eqref{eq:R_average},
\eqref{eq:Delta_final}, and exchangeability imply
$
\mathbf P\left(
Y_i(s)=\bar Y_i(s)
\text{ for all }s\in[0,T]
\right)\longrightarrow1.
$
On this event, replacing $Y_i$ by $\bar Y_i$
in the centring and the second coordinate
makes no change.
Slutsky's theorem proves the asserted joint
convergence.
Finally, conditionally on $\bar Y_i$,
\eqref{eq:weighted_input_limit} expresses each
$\mathcal X_{i,l}$ as a deterministic linear
functional of the independent centred Gaussian
process $\mathcal V$.
The same therefore holds for $\sigma_i$.\hfill $\square$
\end{proof}



\section{Numerical experiments and empirical illustration}
\label{sec:numerical-illustration}

\subsection{Numerical assessment of the mean-field and Gaussian approximations}\label{sec:numerical-illustration1}
\subsubsection{Model and numerical reference}

We simulate \eqref{eq:intensity} with empty event history and independent
initial classes drawn uniformly from $\{1,2,3\}$. We take
\[
 f(x)=\frac{3}{1+\exp[-1.5(x-1.5)]},\qquad
 h(t)=4t e^{-2t},\qquad
 (u_0(t,1),u_0(t,2),u_0(t,3))=(1,1.5,2).
\]
The interaction weights and switching rates are
\[
 w=\begin{pmatrix}
 0.30&0.10&0.05\\
 0.10&0.45&0.10\\
 0.05&0.15&0.60
 \end{pmatrix},\qquad
 \gamma_{ql}(x)=0.05+0.10\frac{x}{1+x}\quad(q\ne l),
 \quad\gamma_{qq}(x)=-\sum_{l\ne q}\gamma_{ql}(x).
\]
Rows and columns of $w$ index the receiving and emitting classes immediately
before each event. Switching changes the baseline and future interactions.
Past events retain their original weights. The factor $1/N$ applies
also to self-interactions.

We estimate the mean-field contributions $m_q$ using an independent
auxiliary system of $10^6$ interacting particles. We update the empirical
class fluxes every $10^{-3}$ time units and hold them constant between
updates. Memory evolves analytically and class transitions occur in
continuous time. We write $\widehat m_q$ for the resulting reference
and $\widehat\lambda(t,y)$ for the intensity obtained by substituting
$\widehat m_q$ for $m_q$ in \eqref{eq:ctls7} and applying $f$.
In two numerical checks, the maximum change in $\sum_q\widehat m_q$
on the recording grid was $0.001581$ when we changed the simulation seed
and $8.57\times10^{-6}$ when we halved the update step in an auxiliary
system of $10^5$ particles.

We simulate the finite system on $[0,T]$ with $T=10$ and $N=100,500,1000$,
using continuous-time thinning and exact propagation of the Erlang memory
between events. We record observations every $0.01$ time units and use
the trapezoidal rule on this grid for the error measures below.
Conditional on the numerical reference, the $400$ runs at each size are
independent. We share switching noise across sizes for a single particle.
Illustrative paths come from the first run, selected in advance.

For the individual comparison, we pair each finite particle with a
numerical mean-field particle. The two share their initial class,
candidate switching times and marks. Each accepts a proposed switch
according to its own intensity. We denote the class path of the
numerical mean-field particle by $\widehat{\bar Y}_i$.


For the Gaussian approximation in \eqref{eq:limit_volterra},
we generate $M=4000$ independent reference class histories
conditional on the numerical mean field. We evaluate the
linear response before integration by parts, thereby
avoiding numerical differentiation of the kernel coefficients.

Along a reference path $\bar Y$, write
$x_s=x(s,\bar Y)$ and $\lambda_s=f(x_s)$, with the
mean field replaced by its numerical approximation.
Let $J$ count class transitions and let $g$ denote the
common off-diagonal transition rate. For a deterministic
continuous perturbation $v$ of bounded variation with
$v(0)=0$, define
\[
 B_s=\sum_{l=1}^3\int_0^s
 w(\bar Y(u-),l)h(s-u)\,\mathrm dv_l(u),
\]
\[
 S_t=\int_0^t
 B_s f'(x_s)\frac{g'(\lambda_s)}{g(\lambda_s)}
 \bigl(\mathrm dJ_s-2g(\lambda_s)\,\mathrm ds\bigr).
\]
We estimate the class-specific intensity response by
averaging
\[
 \mathbf{1}_{\{\bar Y(t-)=q\}}f'(x_t)B_t
 +\bigl(\lambda_q(t,\bar Y)-m_q(t)\bigr)S_t
\]
over the reference histories, replacing $m_q(t)$ in
the centred score term by the corresponding sample mean.
The first term captures the direct response, while the
second accounts for changes in the class-path law.
After integration in time, the latter yields the switching
response in \eqref{eq:switching_response_coefficient}
through the predictable covariation of $S$ with the
martingale in \eqref{eq:backward_value_decomposition}.
For each of $800$ Gaussian realisations, we assign an
independent standard Gaussian multiplier to each reference
history, shared across times and classes. We centre the
multipliers and normalise their weighted sum by
$\sqrt{M-1}$ to approximate the class-sampling fluctuation.
Event noise is generated independently on a grid of
step $0.005$, preserving the joint covariance of the
count and Erlang memory increments.

We advance the count fluctuations and the Erlang memory
recursively with a step of $0.01$, holding the receiving
class and drift fixed at the left endpoint of each step.
The switching score increments are weighted by the
average of the input perturbations at the two endpoints.
The score compensator is evaluated by midpoint quadrature
with steps no larger than $0.001$.

\subsubsection{Mean-field approximation of individual and population intensities}

\begin{figure}[!htbp]
 \centering
 \includegraphics[width=\linewidth]{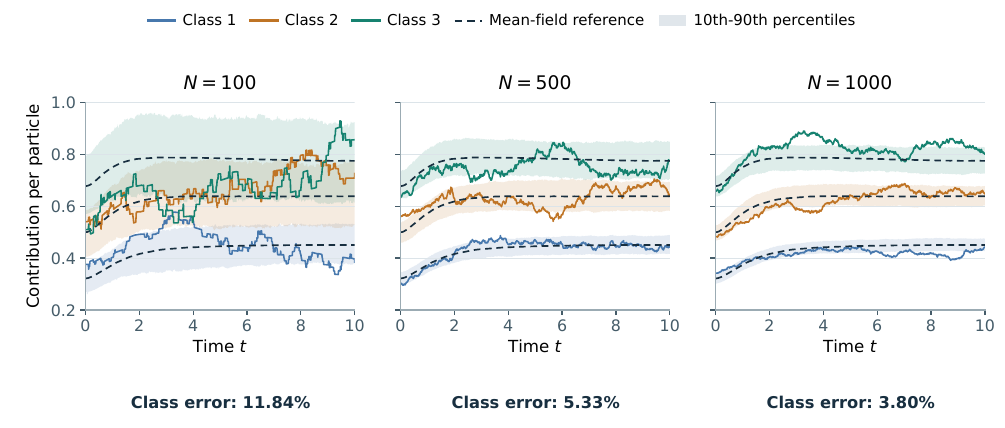}
 \caption{Class contributions in the first run (solid) and their
 numerical mean-field values (dashed). Shading spans the pointwise
 10th to 90th percentiles across 400 runs. The percentages below
 the panels are averages of \eqref{eq:sim-class-error} over these runs.}
 \label{fig:class-contributions}
\end{figure}

The contribution of class $q$ to the population mean intensity is
$A_q^{(N)}(t)=N^{-1}\sum_i\lambda_{i,q}^{(N)}(t)$, with mean-field
limit $m_q(t)$. Its magnitude depends on both the fraction of particles
in the class and their intensities. For these parameters, class~3
contributes the most to the mean field (Figure~\ref{fig:class-contributions}).

To avoid cancellation across classes, we define
the relative error, expressed as a percentage, by
\begin{equation}
 e_N^{\mathrm{class}}=100\,
 \frac{\displaystyle\sum_{q=1}^3\int_0^T
 |A_q^{(N)}(t)-\widehat m_q(t)|\,\mathrm dt}
 {\displaystyle\int_0^T\sum_{q=1}^3\widehat m_q(t)\,\mathrm dt}.
 \label{eq:sim-class-error}
\end{equation}
As $N$ increases from $100$ to $1000$, the mean error falls from
$11.84\%$ to $3.80\%$ and the pointwise percentile bands narrow.

The time-averaged errors for paired particles and for the population mean intensity are
\begin{align*}
 e_N^{\mathrm{pair}}&=\frac1{NT}\sum_{i=1}^N\int_0^T
   |\lambda_i^{(N)}(t)-\widehat\lambda(t,\widehat{\bar Y}_i)|\,\mathrm dt,\\
 e_N^{\mathrm{pop}}&=\frac1T\int_0^T
   \left|\frac1N\sum_{i=1}^N\lambda_i^{(N)}(t)
      -\sum_{q=1}^3\widehat m_q(t)\right|\,\mathrm dt.
\end{align*}
Both errors decrease over the three sizes (Figure~\ref{fig:intensity-errors}).
From $N=100$ to $N=1000$, the average paired error falls from $0.02878$
to $0.00909$ and the population error from $0.05101$ to $0.01582$.
These three sizes alone do not establish an asymptotic rate.
Although the mean-field approximation captures the average population activity, finite-size fluctuations remain. We next examine how accurately the Gaussian correction describes these fluctuations.

\begingroup
\setlength{\intextsep}{7pt}
\begin{figure}[!htbp]
 \centering
 \includegraphics[width=0.69\linewidth]{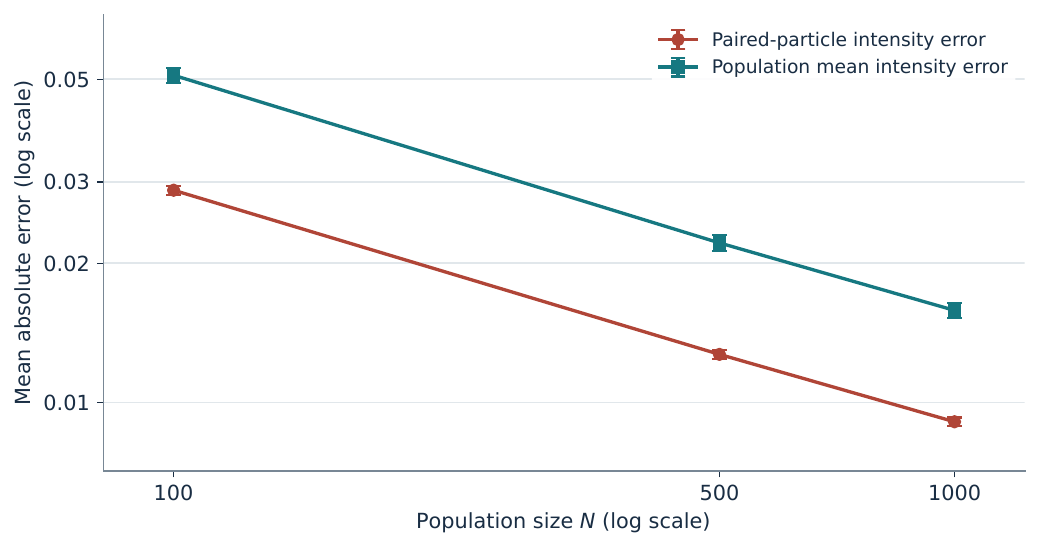}
 \captionsetup{font=small}
 \caption{Paired and population errors on logarithmic axes. Points show
 averages over $400$ runs. Error bars span $\pm 1.96$ Monte Carlo standard
 errors conditional on the numerical reference.}
 \label{fig:intensity-errors}
\end{figure}
\endgroup
\FloatBarrier

\subsubsection{Gaussian approximation of class-specific counts}

We assign each event to the class of its emitter just before the event.
Motivated by \thmref{thm:fluctuation_limit}, we approximate the contribution of class $q$
to the count per particle by
\[
 \frac1N\sum_{i=1}^N Z_{i,q}^{(N)}(t)
 \;\approx\;\int_0^t\widehat m_q(s)\,\mathrm ds
                  +\frac{\mathcal V_q(t)}{\sqrt N},
\]
where $\mathcal V$ solves \eqref{eq:limit_volterra}. We evaluate the first-order term by the trapezoidal rule on the flux grid.

For $A_q^{(N)}$, we use both response terms and the sampling fluctuation
in \eqref{eq:ctls11}. This additional numerical check goes beyond
\corref{cor:intensity_fluctuation}, which treats a fixed particle.

\begin{figure}[H]
 \centering
 \includegraphics[width=0.835\linewidth]{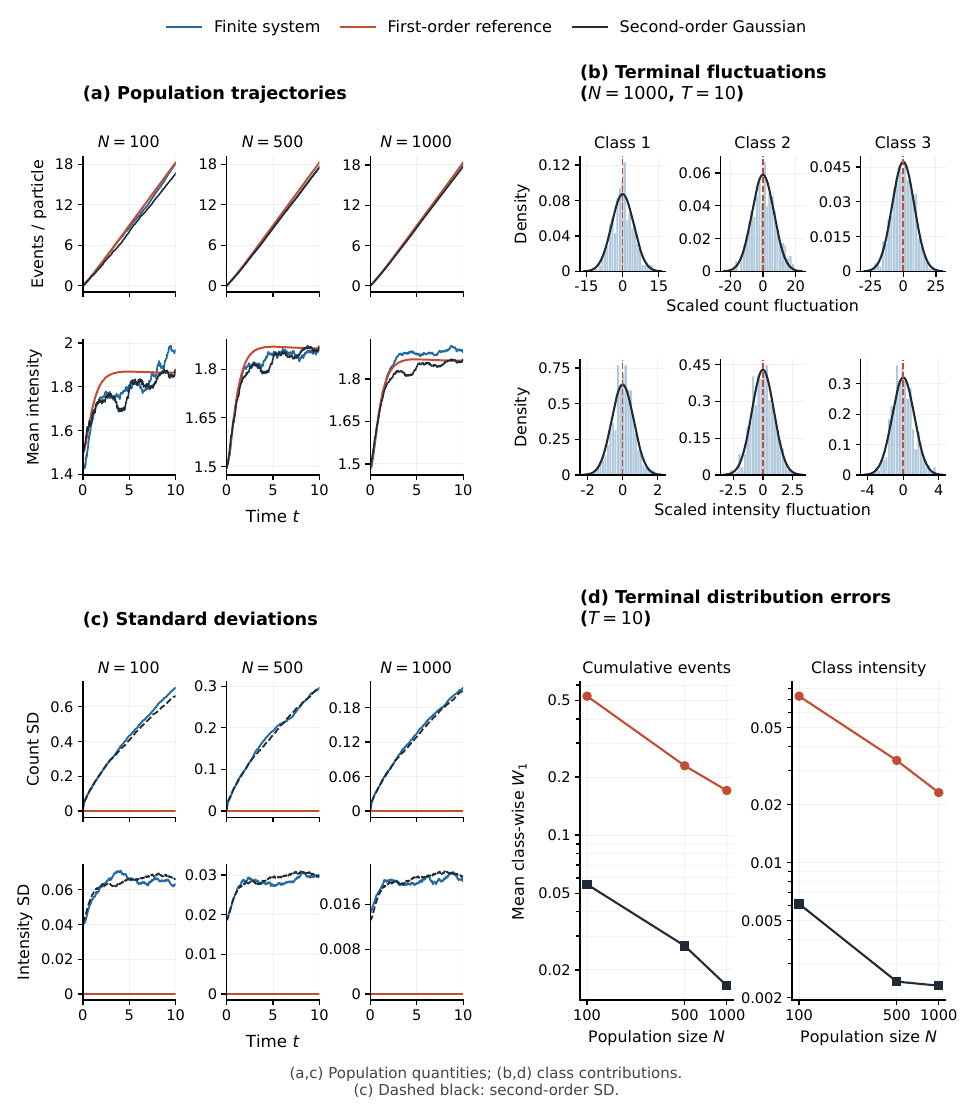}
 \captionsetup{font=small}
 \caption{First- and second-order approximations on $[0,10]$. Panels (a) and
 (c) show paths and standard deviations for counts per particle and
 mean intensity. Panel (b) shows terminal class fluctuations at $N=1000$,
 centred at the numerical mean field and scaled by $\sqrt N$. Histograms
 use $400$ runs and Gaussian variances use $800$ realisations.
 Panel (d) gives the mean terminal Wasserstein-$1$ distance across classes.}
 \label{fig:second-order-comparison}
\end{figure}

The finite and Gaussian paths in Figure~\ref{fig:second-order-comparison}(a)
are independent. We assess accuracy through the terminal distributions
and the evolution of the spread. The Gaussian approximation captures
the shape of all three count histograms in (b) and closely tracks the
empirical standard deviations in (c).
For each class, panel~(d) compares the empirical terminal distribution
with a point mass at the mean-field value and with the simulated Gaussian
distribution. At $N=1000$, the Gaussian correction reduces the mean
Wasserstein-$1$ distance from $0.1703$ to $0.0166$ for counts and from
$0.02307$ to $0.00230$ for intensity contributions.
\FloatBarrier

\subsection{User activity on MathOverflow}\label{sec:mo}
The numerical experiments in Section~\ref{sec:numerical-illustration1}
use simulated class trajectories to assess the approximation
of class-specific counts. In the MathOverflow data, however,
individual activity classes are unobserved. We therefore
examine the predictive value of class switching, intensity
feedback and class-dependent interaction weights through
out-of-sample prediction of event times and author identities.

\subsubsection{Data and model specification}\label{sec:mo-data}

We use the MathOverflow temporal network from the Stanford Network
Analysis Project.\footnote{\url{https://snap.stanford.edu/data/sx-mathoverflow.html}}
For each user $i$, the counting process $Z_i^{(N)}$ aggregates answers,
comments on questions and comments on answers, including self-interactions
and interactions with users outside the cohort. The two latent classes
represent different levels of activity.
Among the $2{,}209$ users active in the last quarter of 2012, we select
the $N=300$ with the largest event counts, breaking ties by increasing
user identifier. The cohort remains fixed throughout 2013, including
$13$ users with no recorded activity.
With zero initial memory and independent initial classes drawn from
a common fitted distribution, the filter is initialised using the
$4{,}672$ events in December 2012. The 2013 observations are divided
chronologically into training (January--June, $21{,}378$ events),
validation (July--September, $8{,}680$ events) and test periods
(October--December, $7{,}922$ events), with the filtering distribution
carried across periods. Since the test period was used in earlier
analyses, the comparisons are exploratory.

We specialise \eqref{eq:intensity} to two classes, ordered by
baseline input. With time measured in days (UTC), we set
\[
 u_0(t,q)=b+\delta\,\mathbf{1}_{\{q=2\}}+d^\top x(t),
 \qquad f(v)=\log(1+e^v),
 \qquad h_\tau(u)=\frac{u}{\tau^2}e^{-u/\tau},
 \quad u\geq0,
\]
where $\delta\geq0$ represents the difference in baseline
input between the two classes and $\tau>0$ determines the
memory timescale. The vector $x(t)$ consists of sine and
cosine terms with periods of one day and one week,
accounting for periodic variations in user activity.
Under the interaction structure in \eqref{eq:intensity},
an event generated by user $j$ contributes to the input
of every user $i$ in the cohort, irrespective of its
recorded addressee. The corresponding weight $w(q,l)$
is determined by the respective classes of users $i$
and $j$ immediately before the event and remains unchanged
under subsequent class transitions.

For $q\ne l$, the transition rate from class $q$ to class
$l$ at individual intensity $v$ is parametrised as
\[
 \gamma_{ql}(v)
 =48\,\sigma\bigl(a_{ql}+c_{ql}\log(1+v/s)\bigr),
 \qquad \sigma(z)=(1+e^{-z})^{-1},
 \qquad s=\frac{21{,}378}{300\cdot181},
\]
where $a_{ql}$ determines the transition rate at zero
intensity, $c_{ql}$ governs its dependence on the individual
event intensity, and $s$ denotes the average daily event
rate per user during the training period.

We compare four model specifications. MS, M1-W and M2-W
estimate all four entries of $W=(w(q,l))_{q,l=1,2}$
separately. MS fixes class membership, M1-W allows
constant switching rates ($c_{12}=c_{21}=0$), and M2-W
permits intensity-dependent switching. M2-S restricts
M2-W to a common interaction weight across all class pairs.

Since class membership is latent, we approximate the
predictive intensity $\widetilde{\lambda}_i$ using
assumed-density filtering. The filter updates class
probabilities and class-conditional mean memory across
transitions, neglecting within-class memory variation
and posterior dependence between users.
\footnote{Tied events are scored using pre-event intensities.
The maximum integration step is $7.5$ minutes.}

\begingroup
\setlength{\intextsep}{7pt}
\captionsetup{skip=5pt}
\subsubsection{Out-of-sample predictive performance}\label{sec:mo-scores}

For an interval $D$ containing $n_D$ contributions, let $(t_k,i_k)$
denote the time and author of event $k$. We evaluate the sequence by
the log score per event
\begin{equation}\label{eq:mo-score}
 S_D=\frac{1}{n_D}
 \left\{\sum_{k:\,t_k\in D}\log\widetilde\lambda_{i_k}(t_k-)
       -H_D\right\},\qquad
 H_D=\sum_{i=1}^{N}\int_D\widetilde\lambda_i(t)\,\mathrm{d}t .
\end{equation}
The sum rewards high intensity for the observed author at the time of
each event. The integral accounts for the total activity assigned to
all users over $D$.

We fit each model by numerically maximising
\[
 S_{\mathrm{train}}
 -\rho\sum_{q,l}(w(q,l)-\bar w)^2,
\]
where $S_{\mathrm{train}}$ denotes the per-event log
score defined in \eqref{eq:mo-score} evaluated over
the training period, $\bar w$ is the mean of the four
interaction weights, and $\rho\geq0$ is the
regularisation parameter.
We choose $\rho$ from $\{0,10^{-4},10^{-3},10^{-2}\}$ by the unpenalised
validation score. This gives $10^{-3}$ for MS and $10^{-4}$ for M1-W
and M2-W. The penalty vanishes for M2-S. We hold parameters fixed
throughout the test quarter and update the filter as events arrive.

\begin{figure}[H]
 \centering
 \includegraphics[width=0.97\linewidth]{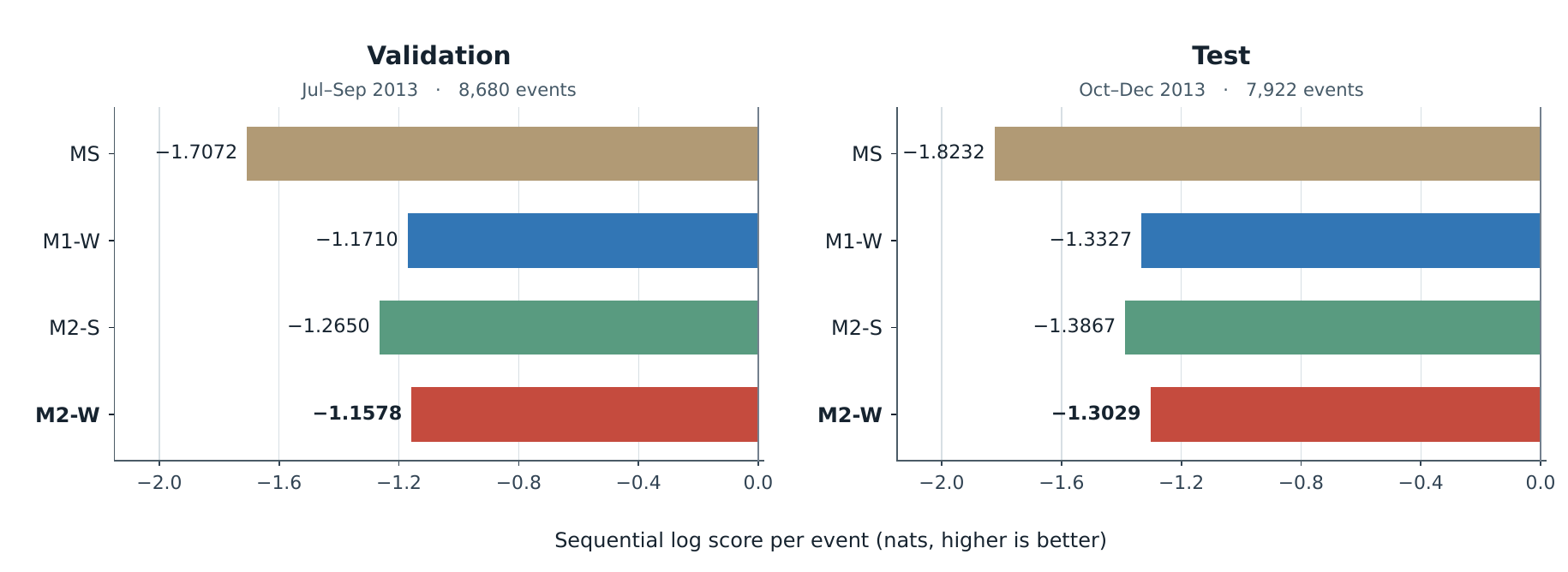}
 \captionsetup{font=small}
 \caption{Validation and test scores per event, excluding the fitting penalty. Higher values are better.}
 \label{fig:mo-scores}
\end{figure}

M2-W achieves the highest log score in both the validation
and test periods (Figure~\ref{fig:mo-scores}). On the test
set, allowing for intensity-dependent switching improves
the score by $0.0298$ nats per event (M2-W versus M1-W),
while allowing interaction weights to vary across class pairs
yields a gain of $0.0837$ (M2-W versus M2-S). The largest
improvement, however, arises from allowing class membership
to change, even at constant transition rates. M1-W improves
upon MS by $0.4905$ nats per event.
To examine the source of this improvement, we decompose
the log intensity in \eqref{eq:mo-score} as
\[
 \log\widetilde\lambda_{i_k}(t_k-)
 =\log\frac{\widetilde\lambda_{i_k}(t_k-)}
 {\widetilde\Lambda(t_k-)}
 +\log\widetilde\Lambda(t_k-),\qquad
 \widetilde\Lambda(t)=\sum_{i=1}^{N}\widetilde\lambda_i(t).
\]
The first term measures the conditional log probability
of the observed author given the event time and the
observed history. The second term, summed over events
and adjusted by $H_D$, gives the log score for event times.
Under the selected penalties, the author and timing
components contribute $0.4887$ and $0.0018$ nats per event,
respectively, to the gain of M1-W over MS. Thus, $99.6\%$
of the improvement is attributable to a more accurate
allocation of event probabilities across users.

\begin{table}[H]
 \centering\small
 \captionsetup{font=small}
 \caption{Test score gains in nats per event and pointwise 95\% block bootstrap intervals.}
 \label{tab:mo-contrast}
 \setlength{\tabcolsep}{5pt}
 \renewcommand{\arraystretch}{1.13}
 \begin{tabular*}{0.99\linewidth}{@{\extracolsep{\fill}}llll@{}}
 \toprule
 Feature & Comparison & Selected penalty & No penalty \\
 \midrule
 Switching & M1-W $-$ MS   & $0.4905\ [0.4377,\,0.5399]$ & $0.4629\ [0.4058,\,0.5157]$ \\
 Intensity feedback & M2-W $-$ M1-W & $0.0298\ [0.0121,\,0.0477]$ & $0.0037\ [-0.0202,\,0.0250]$ \\
 Class-pair weights & M2-W $-$ M2-S & $0.0837\ [0.0695,\,0.0959]$ & $0.0274\ [-0.0159,\,0.0609]$ \\
 \bottomrule
 \end{tabular*}
\end{table}

For Table~\ref{tab:mo-contrast} we resample $14$-day circular blocks
of test days jointly across users and models. Each of $4{,}000$ replicates covers
$92$ days and uses its own event count as denominator. The percentile intervals
condition on the fitted parameters and filter. Refitting without a
penalty leaves a clear gain for switching, but the intervals for
both additional gains include zero.

The predictive gain from intensity-dependent switching
varies over the test period. As shown in
Figure~\ref{fig:mo-difference}, M2-W achieves a higher
daily log score than M1-W on $56$ of the $92$ test days.
The average gains per event in October, November and
December are $0.0066$, $0.0442$ and $0.0390$ nats,
respectively, with November and December accounting
for $92.5\%$ of the cumulative gain.
\begin{figure}[H]
 \centering
 \includegraphics[width=0.83\linewidth]{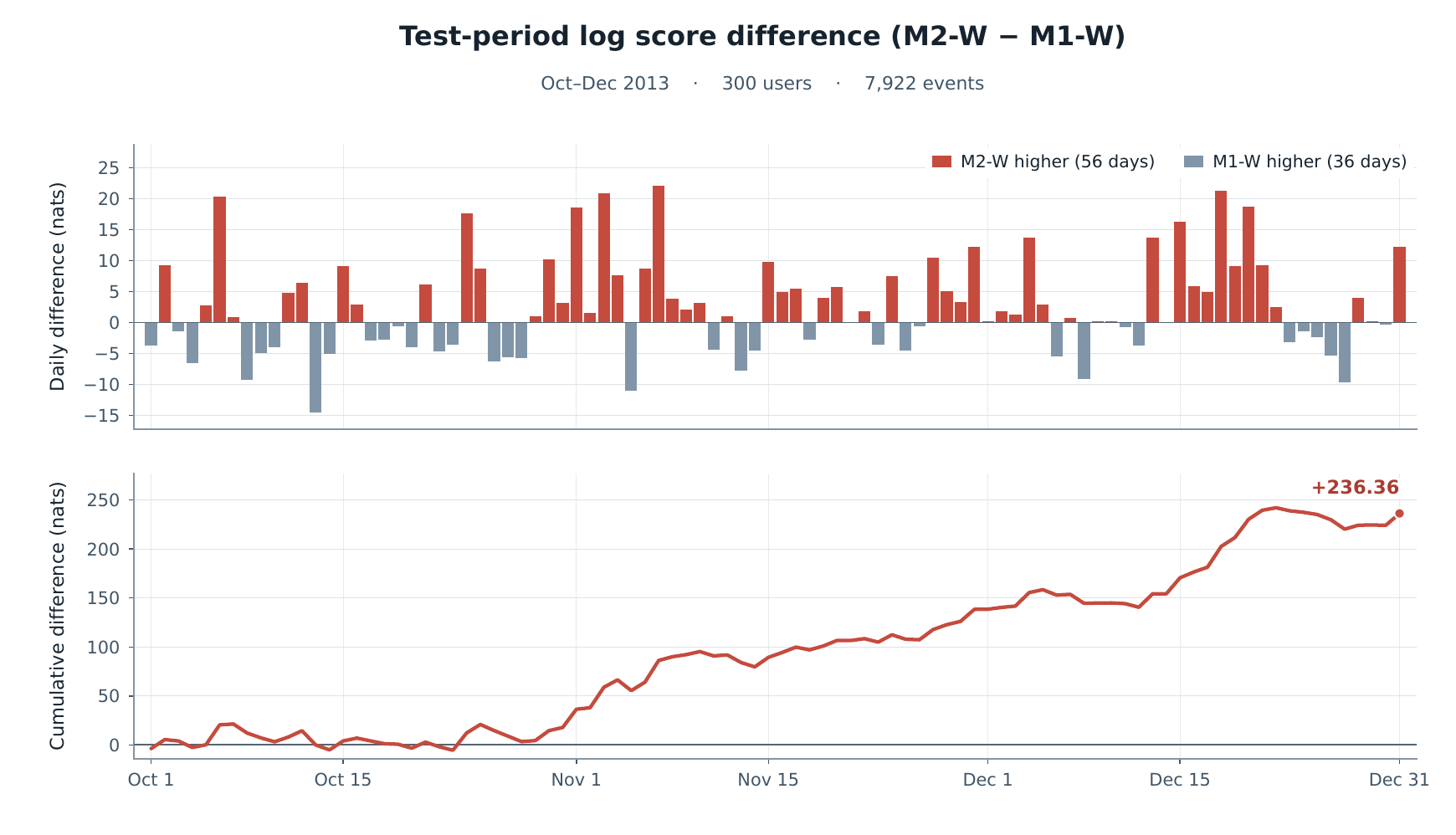}
 \captionsetup{font=small}
 \caption{Daily and cumulative differences. The total gain of $236.36$ nats equals $0.0298$ per event.}
 \label{fig:mo-difference}
\end{figure}

All four models overestimate total activity. Relative to the $7{,}922$
observed events, the excess is $15.88\%$ for MS, $12.33\%$ for M1-W,
$9.25\%$ for M2-S and $15.13\%$ for M2-W. Equation~\eqref{eq:mo-score}
explains why M2-W can outscore M1-W despite its larger count error.
The sum of log intensities at observed events increases by $458.55$
nats, more than offsetting the increase of $222.19$ in $H_D$.

\begin{figure}[H]
 \centering
 \includegraphics[width=0.90\linewidth]{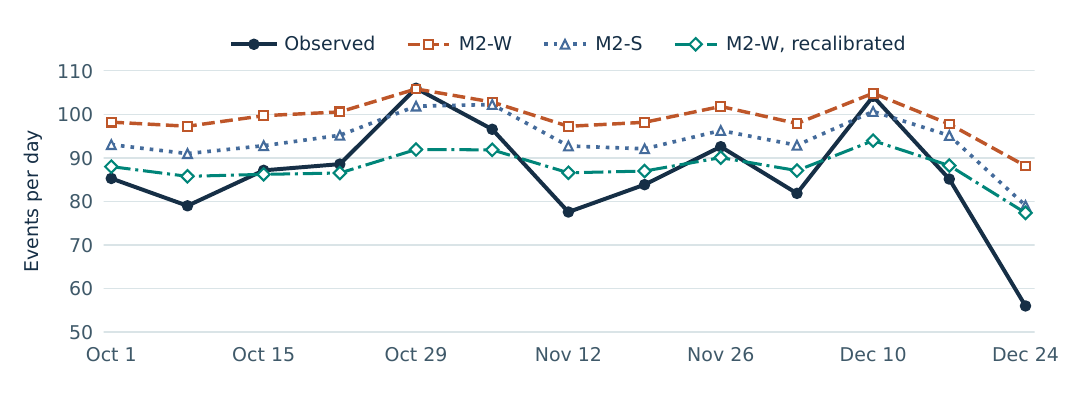}
 \captionsetup{font=small}
 \caption{Daily counts and integrated intensities averaged by week. The last interval covers 24--31 December.}
 \label{fig:mo-counts}
\end{figure}

As a post hoc check, we multiply each day's intensities by
$(1+n_B)/(1+H_B)$ for the preceding $56$ complete days $B$, clipping
the factor to $[0.5,2]$ and leaving the filter unchanged.
All four quarterly totals then fall within $2\%$ of the observed count.
For M2-W the excess falls to $1.76\%$, yet the adjusted rate remains
$77.4$ events per day against $56.0$ observed in the last eight days
(Figure~\ref{fig:mo-counts}).

\subsubsection{Interpreting the latent activity classes}\label{sec:mo-states}

The weekly averages in Figure~\ref{fig:mo-counts} can conceal changes in
individual activity.
Figure~\ref{fig:mo-states} follows the $20$ most active users in the
training period. For each user $i$, the colour on day $d$ shows
$p_i(d)$, the probability assigned by M2-W to the higher-baseline
class at the end of that day, given the history up to then.

\begin{figure}[H]
 \centering
 \includegraphics[width=0.98\linewidth]{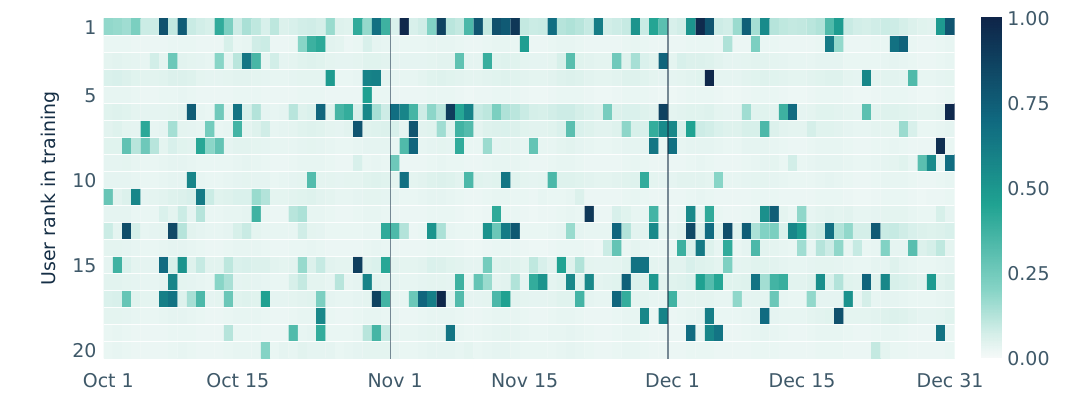}
 \captionsetup{font=small}
 \caption{End-of-day probabilities of class 2 by training rank. Vertical lines mark month boundaries.}
 \label{fig:mo-states}
\end{figure}

The users ranked 13th and 15th contributed $254$ and $246$ events
during training. Their test totals were also similar ($140$ and $125$),
but their monthly counts moved in opposite directions. From October
to December the first user's counts rose from $28$ to $42$ to $70$,
while the second user's fell from $60$ to $44$ to $21$. The filter
tracks this reversal. The first user ended $2$, $6$ and $7$ days
in the three months with $p_i(d)>0.5$, compared with $3$, $2$ and
$0$ days for the second.

The heat map focuses on users with high training counts. Across all
$27{,}600$ user-day endpoints, the median probability was $0.028$ and
only $431$ values exceeded $0.5$. These probabilities summarise the
filter's assessment of activity at day end. They give no direct count
of switches within the day.

What difference do the two classes make to an interaction?
With receiving classes in rows and emitting classes in columns,
the fitted matrix for M2-W is
\[
 \widehat W=
 \begin{pmatrix}
  3.665 & -1.543\\
  5.679 & 10.743
 \end{pmatrix}.
\]
An event emitted in class 2 contributes
$-1.543\,h_{\widehat\tau}(u)/N$ to the input at lag $u$ of a user
who was in class 1 at the event, and $10.743\,h_{\widehat\tau}(u)/N$
to that of a user who was in class 2. These contributions retain their
original weights if either user subsequently changes class.
The fitted memory scale $\widehat\tau=7$ days and the switching
parameters $\widehat a_{21}=\widehat c_{12}=6$ reach their upper
bounds. Together with the sensitivity to regularisation in
Table~\ref{tab:mo-contrast}, these boundary estimates limit the
interpretation of individual weights. The fitted signs do not establish
causal effects between users.

The numerical experiments and empirical analysis provide
complementary perspectives on the proposed model.
In the simulations, the mean-field approximation becomes
more accurate as the population size increases, while the
Gaussian correction captures the finite-population
fluctuations of class-specific counts. In the MathOverflow
data, allowing for class switching yields the most
consistent improvement in out-of-sample predictive
performance. The additional gains from intensity-dependent
switching and class-dependent interaction weights are
sensitive to regularisation.

\endgroup

\section{Proofs}\label{sec:6}

Throughout this section, unless otherwise specified,
$C_T$ denotes a finite nonnegative constant depending
only on $T$ and the fixed model parameters.
Its value may change from line to line.

\subsection{Existence and uniqueness of the model and its limit}
\subsubsection{Proof of \propref{prop:uniqueness}}\label{sec:6.1}


\begin{proof}
For simplicity, omit the superscript
$(N)$ in the notation.
Let
$
\bigl(Z_i(t),Y_i(t)\bigr)_{1\leq i\leq N,\ t\geq0}
$
and
$
\bigl(\underline Z_i(t),\underline Y_i(t)\bigr)_
{1\leq i\leq N,\ t\geq0}
$
be two joint solutions of \eqref{eq:hawkes_thinning} and
\eqref{eq:Y_SDE}, driven by the same Poisson random measures and
having the same initial conditions.
Fix $T>0$. For $M\geq1$, define the stopping time
\[
\tau_M
:=
\inf\left\{
t\geq0:
\sum_{j=1}^N
\bigl(Z_j(t)+\underline Z_j(t)\bigr)\geq M
\right\},
\]
with the convention $\inf\varnothing=+\infty$. Since the intensities depend only on past events,
the definition of $\tau_M$ and the Lipschitz
continuity of $f$ yield, for $t\leq T\wedge\tau_M$,
\[
\lambda_j(t)\vee\underline\lambda_j(t)
\leq
f(0)+L_f\|u_0\|_{[0,T]}
+L_fW_0\|h\|_{[0,T]}M
=:C_{M,T}.
\]
Hence the stopped counting processes are integrable.
For the latent-state processes, define
$
u_i(t)
:=
\mathbf P\left(
Y_i(t\wedge\tau_M)
\neq
\underline Y_i(t\wedge\tau_M)
\right),
$ $U(t)
:=
\sum_{i=1}^N u_i(t).
$
By \eqref{eq:Y_SDE} and \hypref{hypothesis:smooth_switching}, we have
\begin{align}
u_i(t)
&\leq
\mathbf E\Bigg[
\int_0^{t\wedge\tau_M}\int_0^\infty
\Bigg(
\mathbf 1_{\{
Y_i(s-)\neq\underline Y_i(s-)
\}}
\mathbf 1_{\{
\theta\leq(Q-1)\Gamma_0
\}}
\nonumber\\
&\qquad\qquad+
\sum_{q=1}^Q
\mathbf 1_{\{
Y_i(s-)=\underline Y_i(s-)=q
\}}
\sum_{l\neq q}
\mathbf 1_{\left\{
\theta\in
I_{ql}(\lambda_i(s))
\triangle
I_{ql}(\underline\lambda_i(s))
\right\}}
\Bigg)
\,\tilde{\pi}_i(\dd s,\dd\theta)
\Bigg]\nonumber\\
&\leq
(Q-1)\Gamma_0
\int_0^t u_i(s)\,\dd s
+
(Q-1)L_\gamma
\int_0^t
\mathbf E\left[
\mathbf 1_{\{s<\tau_M\}}
|\lambda_i(s)-\underline\lambda_i(s)|
\right]\dd s.
\label{eq:uM}
\end{align}
For $t\in[0,T]$ and $i\in\{1,\ldots,N\}$, define the total variation distance between $Z_i$ and
$\underline Z_i$ on $[0,t\wedge\tau_M]$ by
$
\Delta_i(t)
:=
\int_0^{t\wedge\tau_M}
\left|
\dd Z_i(s)-\dd\underline Z_i(s)
\right|.
$ Under the common Poisson random measure $\pi_i$,
$\Delta_i(t)$ counts the points up to time
$t\wedge\tau_M$
Let $\lambda_i$ and $\underline\lambda_i$ denote the
respective intensities of $Z_i$ and $\underline Z_i$.
Under the common Poisson random measure $\pi_i$,
$\Delta_i(t)$ counts the points up to time $t$ whose
marks lie between these intensities. Hence,
\[
\Delta_i(t)
=
\int_0^{t\wedge\tau_M}
\int_0^\infty
\left|
\mathbf 1_{\{z\leq\lambda_i(s)\}}
-
\mathbf 1_{\{z\leq\underline\lambda_i(s)\}}
\right|
\pi_i(\dd s,\dd z).
\]
Let
$
\delta_i(t)
:=
\mathbf E[\Delta_i(t)],
$ and $
\delta(t)
:=
\sum_{i=1}^N\delta_i(t),$ we obtain with Fubini's Theorem
\begin{equation}\label{eq:deltaM_identity}
\delta_i(t)
=
\int_0^t
\mathbf E\left[
\mathbf 1_{\{s<\tau_M\}}
|\lambda_i(s)-\underline\lambda_i(s)|
\right]\dd s.
\end{equation}
We split the interaction difference into a counting-process
difference and a weight difference.
By \eqref{eq:intensity} and the Lipschitz continuity of $f$,
we obtain

\begin{align}
\delta_i(t)
&\leq
2L_f\|u_0\|_{[0,T]}
\int_0^t
\mathbf P\left(
s<\tau_M,\,
Y_i(s-)\neq\underline Y_i(s-)
\right)\dd s
\nonumber\\
&\quad+
\frac{L_f}{N}\sum_{j=1}^N
\mathbf E\Bigg[
\int_0^t
\mathbf1_{\{s<\tau_M\}}
\int_0^{s-}
\left|w\bigl(Y_i(u-),Y_j(u-)\bigr)\right|
|h(s-u)|
\,\dd\Delta_j(u)\,\dd s
\Bigg]
\nonumber\\
&\quad+
\frac{L_f}{N}\sum_{j=1}^N
\mathbf E\Bigg[
\int_0^t
\mathbf1_{\{s<\tau_M\}}
\int_0^{s-}
\Big|
w\bigl(Y_i(u-),Y_j(u-)\bigr)
-
w\bigl(\underline Y_i(u-),\underline Y_j(u-)\bigr)
\Big|
\nonumber\\
&\qquad\qquad\qquad\qquad
\times |h(s-u)|
\,\dd\underline Z_j(u)\,\dd s
\Bigg].
\label{eq101}
\end{align}
For $u<s$, we have
$
\mathbf1_{\{s<\tau_M\}}
\leq
\mathbf1_{\{u\leq\tau_M\}}.
$
Using this bound in the last term above,
the resulting integrand with respect to
$\dd\underline Z_j(u)$ is predictable.
The compensation formula and the preceding
bound on $\underline\lambda_j$ therefore give
\begin{align*}
\mathbf E\left[
\mathbf 1_{\{u\leq\tau_M\}}
\mathbf 1_{\{Y_i(u-)\neq\underline Y_i(u-)\}}
\,\dd\underline Z_j(u)
\right]
&=
\mathbf E\left[
\mathbf 1_{\{u\leq\tau_M\}}
\mathbf 1_{\{Y_i(u-)\neq\underline Y_i(u-)\}}
\underline\lambda_j(u)
\right]\dd u
\\
&\leq
C_{M,T}\,
\mathbf P\left(
u\leq\tau_M,\,
Y_i(u-)\neq\underline Y_i(u-)
\right)\dd u.
\end{align*}
Summing \eqref{eq101} over $i=1,\ldots,N$, using
$|w|\leq W_0$ from \hypref{hypothesis:weights},
and the compensator estimate on $[0,\tau_M)$, we obtain
\begin{align}
\delta(t)
&\leq
2L_f\|u_0\|_{[0,T]}
\int_0^t U(s)\,\dd s
+
L_fW_0
\int_0^t |h(t-s)|\,\delta(s)\,\dd s
\nonumber\\
&\quad+
2L_fW_0 C_{M,T}\frac1N
\sum_{i=1}^N\sum_{j=1}^N
\int_0^t\int_0^s
\bigl(u_i(u)+u_j(u)\bigr)
|h(s-u)|\,\dd u\,\dd s
\nonumber\\
&\leq
\widetilde C_{M,T}
\int_0^t U(s)\,\dd s
+
L_fW_0
\int_0^t |h(t-s)|\,\delta(s)\,\dd s.\label{eq:deltaM}
\end{align}
where the first inequality uses \lemref{Lemma A.1}
and the second follows from Fubini's theorem
and the local integrability of $h$.
Here $\widetilde C_{M,T}$ is a finite constant.
Summing \eqref{eq:uM} over $i$ and using
\eqref{eq:deltaM_identity}, we obtain
\begin{equation}\label{eq:UM}
U(t)
\leq
(Q-1)\Gamma_0
\int_0^t U(s)\,\dd s
+
(Q-1)L_\gamma\,\delta(t).
\end{equation}
Let
$
F(t):=\delta(t)+U(t).
$
Combining \eqref{eq:deltaM} and \eqref{eq:UM}, and enlarging
$\widetilde{C}_{M,T}$ if necessary, we obtain
\[
F(t)
\leq
\widetilde{C}_{M,T}
\int_0^tF(s)\,\dd s
+
\widetilde{C}_{M,T}
\int_0^t|h(t-s)|F(s)\,\dd s.
\]
 Hence
\[
F(t)
\leq
\widetilde{C}_{M,T}
\bigl(1+\|h\|_{[0,T]}\bigr)
\int_0^tF(s)\,\dd s.
\]
By \lemref{Lemma A.5}, $F=0$. Using rational times and the
c\`adl\`ag paths shows that the stopped solutions are indistinguishable.
Since counting-process paths are finite on compact intervals,
$\tau_M\uparrow\infty$ almost surely. Letting $M\to\infty$ and then
taking integer $T$ proves pathwise uniqueness.
For existence, let $f_K:=f\wedge K$, $K\ge1$. Set
$Z^K_{i,0}(t)=0$ and $Y^K_{i,0}(t)=Y_i(0)$. Recursively define
\[
\lambda^K_{i,n+1}(t)
=f_K\!\left(
u_0(t,Y^K_{i,n}(t-))
+\frac1N\sum_{j=1}^N\int_0^{t-}
w(Y^K_{i,n}(s-),Y^K_{j,n}(s-))h(t-s)\,\dd Z^K_{j,n}(s)
\right),
\]
\[
Z^K_{i,n+1}(t)
=\int_0^t\int_0^\infty
\mathbf1_{\{z\le\lambda^K_{i,n+1}(s)\}}\,\pi_i(\dd s,\dd z),
\]
and
\[
Y^K_{i,n+1}(t)
=Y_i(0)+\int_0^t\int_0^\infty
\sum_{q=1}^Q\sum_{l\ne q}(l-q)
\mathbf1_{\{Y^K_{i,n+1}(s-)=q\}}
\mathbf1_{\{\theta\in I_{ql}(\lambda^K_{i,n+1}(s-))\}}
\,\tilde{\pi}_i(\dd s,\dd\theta).
\]
At each step the intensity is predictable and bounded by $K$; the
class equation is constructed successively at the finitely many atoms
of $\tilde{\pi}_i$ in
$(0,T]\times[0,(Q-1)\Gamma_0]$. Thus the recursion is well defined.
Define
\[
\Delta^K_{i,n}(t)
:=\int_0^t|\dd Z^K_{i,n+1}(s)-\dd Z^K_{i,n}(s)|,
\quad
\delta^K_{i,n}(t):=\mathbf E[\Delta^K_{i,n}(t)],
\quad
\delta^K_n(t):=\sum_i\delta^K_{i,n}(t),
\]
and
\[
\tau^K_{i,n}:=\inf\{s\ge0:Y^K_{i,n+1}(s)\ne Y^K_{i,n}(s)\},
\quad
R^K_{i,n}(t):=\mathbf P(\tau^K_{i,n}\le t),
\quad
R^K_n(t):=\sum_iR^K_{i,n}(t).
\]
Stopping at the first class disagreement and repeating the preceding
count/weight decomposition gives, for $n\ge1$ and $t\le T$,
\begin{align}
R_n^{K}(t)
\leq
(Q-1)L_\gamma\,\delta_n^{K}(t),
\qquad n\geq1.
\label{eq:Rn_delta_K_sum}
\end{align}
The count/weight decomposition and \lemref{Lemma A.1} give
\begin{align}
\delta_{n+1}^{K}(t)
\le\left(2L_f\|u_0\|_{[0,T]}
+4L_fW_0K\|h\|_{[0,T],1}\right)\int_0^tR_n^{K}(s)\,\dd s
+L_fW_0\int_0^t|h(t-s)|\delta_n^{K}(s)\,\dd s.
\label{eq:picard_K}
\end{align}
Combining \eqref{eq:Rn_delta_K_sum} and \eqref{eq:picard_K}, there exists a finite constant $\widehat C_{K,T}$ such that, for $n\ge1$,
\begin{align}
\delta_{n+1}^{K}(t)
\leq
\widehat C_{K,T}
\int_0^t\delta_n^{K}(s)\,\dd s,
\qquad t\in[0,T].
\label{eq:picard_recursion_K}
\end{align}
Since $\delta^K_0(T)\le NKT$ and $\delta^K_1(T)<\infty$, iteration yields
\[
\delta^K_n(T)
\le\delta^K_1(T)
\frac{(\widehat C_{K,T}T)^{n-1}}{(n-1)!},
\qquad n\ge1.
\]
Hence $\sum_{n\ge0}\delta^K_n(T)<\infty$ and
$\sum_{n\ge1}R^K_n(T)<\infty$. By Tonelli's theorem the sum of the
integer-valued count differences $\Delta^K_{i,n}(T)$ is finite almost
surely; by Borel--Cantelli, consecutive class paths disagree on
$[0,T]$ only finitely often. Since $N$ is finite, all count and class
paths therefore stabilize simultaneously on $[0,T]$. Their eventual
values $(Z_i^K,Y_i^K)$ satisfy the truncated versions of
\eqref{eq:hawkes_thinning} and \eqref{eq:Y_SDE} by construction.
Taking a countable intersection over integer $T$ defines these adapted
processes on the whole time axis.
We next remove the truncation. Set
$m^K_{i,n}(t):=\mathbf E[Z^K_{i,n}(t)]$ and
$v^K_n(t):=\sum_i m^K_{i,n}(t)$. Since $f_K\le f$ on the arguments
arising in the iteration, compensation and \lemref{Lemma A.1} give
\[
v^K_{n+1}(t)
\le Nt\bigl(f(0)+L_f\|u_0\|_{[0,T]}\bigr)
 +L_fW_0\int_0^t|h(t-s)|v^K_n(s)\,\dd s.
\]
The convolution estimate in \lemref{Lemma A.3}(iii),
followed by Fatou's lemma, yields a constant
$C_T<\infty$, independent of $K$, such that
\begin{align}
\sup_{K\geq1}
\sup_{t\in[0,T]}
\sum_{i=1}^N
\mathbf E[Z_i^{K}(t)]
\leq C_T.
\label{eq:uniform_moment_K}
\end{align}
Here $N$ is fixed. For
\[
\sigma_M^K:=\inf\left\{t\ge0:\sum_{j=1}^NZ_j^K(t)\ge M\right\},
\]
the untruncated intensity is bounded by $C_{M,T}$ up to and including
$T\wedge\sigma_M^K$, because it uses the pre-jump counts. Thus, if
$K,K'>C_{M,T}$, the stopped uniqueness argument makes the two
truncated systems equal up to their first threshold time. This
agreement includes the threshold-reaching jump: their pre-jump
histories and acceptance intervals coincide, and both use the same
Poisson atom. In particular, their threshold times agree whenever
either is at most $T$, and otherwise the paths agree on $[0,T]$.
Moreover,
\begin{align}
\sup_{K\geq1}
\mathbf P(\sigma_M^{K}\leq T)
&=
\sup_{K\geq1}
\mathbf P\left(
\sum_{j=1}^N Z_j^{K}(T)\geq M
\right)
\leq
\frac1M
\sup_{K\geq1}
\mathbf E\left[
\sum_{j=1}^N Z_j^{K}(T)
\right]
\leq
\frac{C_T}{M}
\longrightarrow0.
\label{eq:remove_truncation}
\end{align}
Choose $M_r=2^r$ and increasing $K_r>C_{M_r,T}$. Borel--Cantelli
implies $\sigma_{M_r}^{K_r}>T$ for all sufficiently large $r$.
The consistency just proved, applied at the smaller threshold $M_r$,
then shows that the paths at levels $K_r$ and $K_{r+1}$ coincide on
$[0,T]$. Their eventual value $(Z_i^{(N)},Y_i)$ solves \eqref{eq:hawkes_thinning} and
\eqref{eq:Y_SDE}, since the truncation is eventually inactive throughout this
interval. It is adapted, c\`adl\`ag and non-explosive, and Fatou's
lemma gives
\[
\sum_{i=1}^N\mathbf E[Z_i^{(N)}(T)]\le C_T.
\]
Constructing on integer time horizons and using pathwise uniqueness
on overlaps gives a single solution on $[0,\infty)$. The required
moment bound follows from the monotonicity of each counting process.\hfill $\square$
\end{proof}


\subsubsection{Proof of \thmref{the:uniqueness}}\label{proof2.8}
\begin{proof}
Fix $T>0$ and the prescribed probability measure $\nu$. We use the
fixed-point argument of Agathe-Nerine \cite{agathenerine2022} on
$\mathcal B:=B_b([0,T]\times\mathcal Y,\mathbb R)$.  For any $t \in [0,T]$ and functions $g, \tilde{g} \in \mathcal{B}$, we define the truncated uniform distance
\begin{equation*}
D_t(g, \tilde{g}) := \sup_{s \in [0,t]} \sup_{y \in \mathcal{Y}} |g(s , y) - \tilde{g}(s, y)|.
\end{equation*}
The space $\mathcal{B}$ equipped with the norm $ \|g\|_{[0,T]\times \mathcal{Y}}:= D_T(g,0)= \sup_{(s,y) \in [0,T] \times \mathcal{Y}} |g(s ,y)|$ is a complete Banach space.
We define the mapping $\Xi$ on $\mathcal{B}$ such that for any $g \in \mathcal{B}$ and $(t, y) \in [0,T] \times \mathcal{Y}$
\begin{equation*}
\Xi(g)(t,y) := f\left( u_0(t,y(t-)) + \int_0^{t} h(t-s) \left( \int w(y(s-),y'(s-))\,g(s ,y')\,\nu(dy') \right)\dd s \right).
\end{equation*}
 By \hypref{hypothesis:1} and \hypref{hypothesis:weights},
 we have
\begin{equation*}
\sup_{t \in [0,T], y \in \mathcal{Y}} |\Xi(g)(t ,y)| \le f(0) + L_f \|u_0\|_{[0,T]} + L_f W_0 \|h\|_{[0,T],1} \|g\|_{[0,T]} < \infty.
\end{equation*}
Let $g, \tilde{g} \in \mathcal{B}$. For any fixed $t \in [0,T]$ and $y \in \mathcal{Y}$, the Lipschitz property of $f$ yields,
\begin{align*}
|\Xi(g)(t ,y) - \Xi(\tilde{g})(t ,y)| &\le L_f \int_0^t |h(t-s)| \left( \int |w(y(s-),y'(s-)) ||g(s, y') - \tilde{g}(s ,y')| \nu(dy') \right) \dd s \\
&\le L_f W_0 \int_0^t |h(t-s)| D_s(g, \tilde{g}) \dd s.
\end{align*}
Using the Cauchy-Schwarz inequality, as $h$ is locally square integrable (\hypref{hypothesis:1}), we obtain
\begin{align*}
\int_0^t |h(t-s)| D_s\left(g, \tilde{g}\right) \dd s&\leq \left(\int_0^t |h(t-s)|^2\dd s\right)^{1/2}\left(\int_0^t D_s(g, \tilde{g})^2\dd s\right)^{1/2}\\
&\leq\|h\|_{[0,T], 2} \left( \int_0^t (D_s(g, \tilde{g}))^2 ds \right)^{1/2},
\end{align*}
then there
exists  a constant $C := L_f W_0 \|h\|_{[0,T], 2}$ such that for all $t \in [0,T]$,
\begin{align}\label{eq:operator_bound}
D_t(\Xi(g), \Xi(\tilde{g}))
 &\le L_f W_0 \|h\|_{[0,T], 2} \left( \int_0^t (D_s(g, \tilde{g}))^2 ds \right)^{1/2}= C \left( \int_0^t (D_s(g, \tilde{g}))^2 ds \right)^{1/2}.
\end{align}
By induction on $k \in \mathbb{N}$, we now show that for all $t \in [0,T]$:
\begin{equation*}
D_t(\Xi^k(g), \Xi^k(\tilde{g})) \le C^k \left( \frac{t^k}{k!} \right)^{1/2} D_t(g, \tilde{g}).
\end{equation*}
The initialization ($k=0$) is immediate. For $k \ge 0$, using \eqref{eq:operator_bound} and the induction hypothesis:
\begin{align*}
D_t(\Xi^{k+1}(g), \Xi^{k+1}(\tilde{g})) &\le C \left( \int_0^t (D_s(\Xi^k(g), \Xi^k(\tilde{g})))^2 ds \right)^{1/2} \\
&\le C \left( \int_0^t C^{2k} \frac{s^k}{k!} (D_s(g, \tilde{g}))^2 ds \right)^{1/2} \\
&\le C^{k+1} \left( \frac{t^{k+1}}{(k+1)!} \right)^{1/2} D_t(g, \tilde{g}),
\end{align*}
which concludes the induction.
Consequently, $\Xi^{k_0}$ is a strict contraction for a sufficiently
large integer $k_0$, and has a unique fixed point $\lambda$.
Since $\Xi^{k_0}(\Xi\lambda)=\Xi(\Xi^{k_0}\lambda)=\Xi\lambda$,
uniqueness of that fixed point gives $\Xi\lambda=\lambda$.
Conversely, every fixed point of $\Xi$ is a fixed point of
$\Xi^{k_0}$, proving uniqueness for \eqref{eq:limit_equation}.
If $f$ is nonnegative, so is $\lambda$. In the linear case,
$u_0,w,h\ge0$ imply that $\Xi$ preserves nonnegativity; iterating
the contraction $\Xi^{k_0}$ from zero therefore gives the same
conclusion.
\hfill $\square$
\end{proof}

\subsubsection{Proof of \thmref{the:selfconsistent_limit}}\label{proof2.9}

\begin{proof}
Fix $i$ and use the distance $D_t$ from the proof of
\thmref{the:uniqueness}.
Let $C_T,C_T^1,\ldots,C_T^4$ denote finite nonnegative constants
depending only on $T$ and the fixed model parameters.
We adopt the convention $y(0-)=y(0)$ for $y\in\mathcal Y$.
For each prescribed probability measure $\nu$, the theorem provides
unique nonnegative bounded solutions of \eqref{eq:limit_equation}
on finite time intervals. By uniqueness, these solutions agree
on overlaps and define a locally bounded solution on $[0,\infty)$.
For $t\leq T$, the equation implies
\[
D_t(\lambda,0)
\leq f(0)+L_f\|u_0\|_{[0,T]}
+L_fW_0\|h\|_{[0,T]}
\int_0^tD_s(\lambda,0)\,\dd s.
\]
By \lemref{Lemma A.5},
\begin{equation}\label{eq:sc_uniform_bound}
D_T(\lambda,0)
\leq
\bigl(f(0)+L_f\|u_0\|_{[0,T]}\bigr)
\exp\bigl(L_fW_0\|h\|_{[0,T]}T\bigr).
\end{equation}
By \eqref{eq:limit_equation}, the functional uses only the
pre-jump class history and yields a predictable process along
adapted c\`adl\`ag class paths.
Since the transition rates are bounded, successive construction
at the finitely many atoms of $\tilde\pi_i$ in
$(0,T]\times[0,(Q-1)\Gamma_0]$ gives a pathwise unique adapted,
non-explosive class process for each prescribed functional.
This construction is a measurable function of the initial
variable and the driving Poisson random measure, and hence
also determines the law of the class process uniquely.
Set
$
\bar{Y}_{i,0}(t):=\bar Y_i(0),
\nu_0:=\mathcal L(\bar{Y}_{i,0}).
$
Given $\bar{Y}_{i,n}$ and $\nu_n:=\mathcal L(\bar{Y}_{i,n})$, let $\lambda_n$
be the solution of \eqref{eq:limit_equation} for the prescribed
measure $\nu_n$. Using the same initial variable and the same
Poisson random measure at every step, construct
\begin{equation}\label{eq:sc_class_iteration}
\bar{Y}_{i,n+1}(t)
=
 \bar{Y}_i(0)
+
\int_0^t\int_0^\infty
\sum_{q=1}^Q\sum_{l\neq q}(l-q)
\mathbf1_{\{\bar{Y}_{i,n+1}(s-)=q\}}
\mathbf1_{\{\theta\in I_{ql}(\lambda_n(s,\bar{Y}_{i,n+1}))\}}
\,\tilde\pi_i(\dd s,\dd\theta).
\end{equation}
The preceding construction makes this recursion well-defined
on the whole time axis. All the functionals $\lambda_n$
satisfy \eqref{eq:sc_uniform_bound}.
For $n\geq1$, set
\[
R_{n}(t):=
\mathbf P\bigl(
\exists s\in[0,t]:\bar{Y}_{i,n}(s)\neq \bar{Y}_{i,n-1}(s)
\bigr).
\]
The pre-jump histories of two successive iterates coincide
up to their first disagreement. Applying the compensation
formula and using the construction of the intervals
$I_{ql}$, we obtain
\begin{equation}\label{eq:sc_first_disagreement}
R_{n+1}(t)
\leq
(Q-1)L_\gamma
\int_0^t D_s(\lambda_n,\lambda_{n-1})\,\dd s,
\qquad n\geq1.
\end{equation}
Since $\nu_n=\mathcal L(\bar{Y}_{i,n})$, the interaction term in
the equation for $\lambda_n$ can be written as
$
\mathbf E\bigl[
w(y(s-),\bar{Y}_{i,n}(s-))\lambda_n(s,\bar{Y}_{i,n})
\bigr],
$
Thus, for $s\leq T$ and every $y\in\mathcal Y$,
\begin{align*}
&\left|
\mathbf E\bigl[
w(y(s-),\bar{Y}_{i,n}(s-))\lambda_n(s,\bar{Y}_{i,n})
\bigr]
-
\mathbf E\bigl[
w(y(s-),\bar{Y}_{i,n-1}(s-))\lambda_{n-1}(s,\bar{Y}_{i,n-1})
\bigr]
\right|\\
&\qquad\leq
W_0D_s(\lambda_n,\lambda_{n-1})+C_TR_n(s),
\qquad s\leq T.
\end{align*}
The Lipschitz continuity of $f$ therefore yields
\begin{equation}\label{eq:sc_functional_comparison}
D_t(\lambda_n,\lambda_{n-1})
\leq
L_fW_0\|h\|_{[0,T]}
\int_0^t D_s(\lambda_n,\lambda_{n-1})\,\dd s
+
C_T^1\int_0^t R_n(s)\,\dd s.
\end{equation}
Gronwall's inequality, since the last integral is nondecreasing
in $t$, gives
\begin{equation}\label{eq:sc_functional_difference}
D_t(\lambda_n,\lambda_{n-1})
\leq C_T^2\int_0^t R_n(s)\,\dd s.
\end{equation}
Combining this with \eqref{eq:sc_first_disagreement} and
absorbing a factor $T$ into the constant gives
\[
R_{n+1}(t)
\leq C_T^3\int_0^t R_n(s)\,\dd s,
\qquad n\geq1,\quad t\leq T.
\]
Since $R_1\leq1$, iteration implies
\[
R_n(T)
\leq\frac{(C_T^3T)^{n-1}}{(n-1)!},
\qquad
\sum_{n\geq1}R_n(T)<\infty.
\]
By \eqref{eq:sc_functional_difference},
\begin{align*}
\sum_{n\geq1}D_T(\lambda_n,\lambda_{n-1})<\infty.
\end{align*}
Thus $\lambda_n$ converges uniformly on
$[0,T]\times\mathcal Y$ to a nonnegative measurable,
non-anticipative functional $\lambda$ satisfying the same bound.
By Borel--Cantelli, the class trajectories eventually agree on
$[0,T]$ almost surely. Intersecting over integer $T$ defines a single
adapted c\`adl\`ag, non-explosive process $\bar Y_i$, and
\begin{equation}\label{eq:sc_path_convergence}
\mathbf P\bigl(
\exists s\in[0,T]:\bar{Y}_{i,n}(s)\neq\bar Y_i(s)
\bigr)
\leq
\sum_{k=n+1}^{\infty}R_k(T)
\longrightarrow0,
\qquad n\to\infty.
\end{equation}
Set $\nu:=\mathcal L(\bar Y_i)$. The preceding uniform convergence
and eventual agreement of histories allow passage to the limit in
the interaction expectations and time integrals by dominated
convergence. Hence $\lambda$ satisfies \eqref{eq:limit_equation} with this $\nu$.
Moreover, $\lambda(s,\bar Y_i)$ is predictable, as the limit of the
predictable processes $\lambda_n(s,\bar Y_i)$.
Compensation bounds the expected total variation on $[0,T]$ of the
difference between the Poisson integral in
\eqref{eq:sc_class_iteration} and that in \eqref{eq:selfconsistent_class} by
\[
C_T^4\int_0^T
\left[
D_s(\lambda_n,\lambda)
+
\mathbf P\bigl(
\exists u\in[0,s]:
\bar Y_{i,n+1}(u)\neq\bar Y_i(u)
\bigr)
\right]\dd s
\longrightarrow0.
\]
Also, \eqref{eq:sc_path_convergence} and the finiteness of the
state space imply
\[
\mathbf E\left[
\sup_{t\leq T}|\bar{Y}_{i,n+1}(t)-\bar Y_i(t)|
\right]\longrightarrow0.
\]
Passing to the limit in \eqref{eq:sc_class_iteration} in
this uniform $L^1$ sense proves
\eqref{eq:selfconsistent_class} simultaneously on $[0,T]$.
Taking integer $T$ proves it on the whole time axis.
Existence and self-consistency follow.
For uniqueness, let $(\lambda,\nu)$ and
$(\underline\lambda,\underline\nu)$ be two self-consistent
pairs. Since the prescribed-functional construction
determines the law of the class process uniquely, we may
realize their corresponding processes
$\bar Y_i$ and $\underline{\bar Y}_i$ using the same initial
variable and the same Poisson random measure without
changing their laws.
Both functionals satisfy \eqref{eq:sc_uniform_bound}.
The same first-disagreement and interaction estimates as
\eqref{eq:sc_first_disagreement} and
\eqref{eq:sc_functional_comparison} give
\begin{align*}
&D_t(\lambda,\underline\lambda)
+
\mathbf P\bigl(
\exists u\in[0,t]:
\bar Y_i(u)\neq\underline{\bar Y}_i(u)
\bigr)\\
&\qquad\leq
C_T^4\int_0^t
\left[
D_s(\lambda,\underline\lambda)
+
\mathbf P\bigl(
\exists u\in[0,s]:
\bar Y_i(u)\neq\underline{\bar Y}_i(u)
\bigr)
\right]\dd s,
\end{align*}
here $C_T^4$ may be enlarged to cover both estimates.
The left-hand side is bounded on $[0,T]$. By \lemref{Lemma A.5}
it is zero, so the functionals and the coupled class paths agree.
Taking integer $T$ yields $\lambda=\underline\lambda$ on the whole
time axis and $\nu=\underline\nu$.
Consequently, $\nu=\underline\nu$.\hfill $\square$
\end{proof}

\subsection{Convergence of the mean-field process}
\subsubsection{Proof of \thmref{thm:large_population}}\label{proof3.2}
\begin{proof}
Recall the definitions of the interacting particle system
$(Y_i,Z_i^{(N)})_{1\leq i\leq N}$ and of the limiting particles
$(\bar Y_i,\bar Z_i)_{i\geq1}$. For each $i$, we construct the finite
particle and its limiting counterpart using the same driving Poisson
random measures $\pi_i$ and $\widetilde{\pi}_i$, and the same initial
condition.

Let $t \in [0, T]$. For each $i \in [[1, N ]]$, let $\Delta_i^{(N)}(t)$ be the total variation distance between the  process $Z_i^{(N)}$ and  $\overline{Z}_i$ on the interval $[0, t]$
\begin{align}\label{eq:tv_distance}
\Delta_i^{(N)}(t) := \int_0^t \left| \dd \left( Z_i^{(N)}(s) - \overline{Z}_i(s) \right) \right|.
\end{align}
We observe that the uniform distance is controlled by the total variation distance, namely
\begin{equation*}
\sup_{t \in [0,T]} \left| Z_i^{(N)}(t) - \overline{Z}_i(t) \right| \le \Delta_i^{(N)}(T).
\end{equation*}
Taking expectation with respect to the underlying probability measure of the coupled system, we obtain,
\begin{align}
\mathbf{E}\left[ \Delta_i^{(N)}(t) \right] &= \mathbf{E}\left[ \int_0^t \int_0^\infty \left| \mathbf{1}_{\{ z \le \lambda_i^{(N)}(s) \}} - \mathbf{1}_{\{ z \le \lambda(s ,\bar Y_i) \}} \right| \pi_i(\dd s, \dd z) \right] \nonumber \\
&= \int_0^t \mathbf{E}\left[ \left| \lambda_i^{(N)}(s) - \lambda(s ,\bar Y_i) \right| \right]\dd s. \label{eq:intensity_diff_integral}
\end{align}
By \eqref{eq:intensity_diff_integral}, using the Lipschitz continuity
of $f$ in \hypref{hypothesis:1}, together with the definitions
of $\lambda_i^{(N)}$ in \eqref{eq:intensity} and $\lambda$ in
\eqref{eq:limit_equation}, we obtain
\begin{align}
\int_0^t \mathbf{E}\left[ \left| \lambda_i^{(N)}(s) - \lambda(s ,\bar Y_i) \right| \right]\dd s
\leq L_f\sum_{k=1}^4A_{i,t,k}^{(N)},
\label{eq:intensity_difference_first}
\end{align}
where
\begin{align}
A_{i,t,1}^{(N)}:=\int_0^t \mathbf{E}\Big [
\left|
u_0\left(s,Y_i(s-)\right)
-
u_0\left(s,\bar Y_i(s-)\right)
\right|\Big ]\dd s,
\label{eq:789}
\end{align}
\begin{align}
A_{i,t,2}^{(N)}
:=
\int_0^t \mathbf{E}\Bigg|
&\frac1N\sum_{j=1}^N
\int_0^{s-}
w\left(
Y_i(u-),Y_j(u-)
\right)
h(s-u)\,
\dd Z_j^{(N)}(u)
\nonumber\\
&-
\frac1N\sum_{j=1}^N
\int_0^{s-}
w\left(
\bar Y_i(u-),\bar Y_j(u-)
\right)
h(s-u)\,
\dd\bar Z_j(u)
\Bigg|\dd s,
\end{align}
\begin{align}
A_{i,t,3}^{(N)}
:=\int_0^t \mathbf{E}
\Bigg|
\frac1N\sum_{j=1}^N
\int_0^{s-}
w\left(
\bar Y_i(u-),\bar Y_j(u-)
\right)
h(s-u)
\left(
\dd\bar Z_j(u)
-
\lambda(u,\bar Y_j)\,\dd u
\right)
\Bigg|\dd s,
\label{eq:A2_new}
\end{align}
\begin{align}
A_{i,t,4}^{(N)}
:=\int_0^t \mathbf{E}
\Bigg|
&\frac1N\sum_{j=1}^N
\int_0^s
w\left(
\bar Y_i(u-),\bar Y_j(u-)
\right)
h(s-u)
\lambda(u,\bar Y_j)\,\dd u
\nonumber\\
&-
\int_0^s
h(s-u)
\int_{\mathcal Y}
w\left(
\bar Y_i(u-),y'(u-)
\right)
\lambda(u,y')\,\nu(\dd y')\,\dd u
\Bigg|\dd s.
\label{eq:A3_new}
\end{align}
Here, $A_{i,t,1}^{(N)}$ is the baseline error,
$A_{i,t,2}^{(N)}$ is the coupling error between the finite and limiting systems,
$A_{i,t,3}^{(N)}$ is the fluctuation error of the limiting counting processes,
and $A_{i,t,4}^{(N)}$ is the empirical mean-field error.
To control the discrepancy between the latent processes, define
\begin{equation}\label{eq:latent_disagreement}
R_i^{(N)}(t)
:=
\mathbf P\bigl(
\exists s\in[0,t]:Y_i(s)\neq\bar Y_i(s)
\bigr).
\end{equation}
Since the state space is finite and $u_0$ is uniformly bounded by
\hypref{hypothesis:1} and \eqref{eq:789}, we have
\begin{align}
\frac{1}{N}\sum_{i=1}^N A_{i,t,1}^{(N)}
&\leq
\frac{2\|u_0\|_{[0,T]}}{N}
\sum_{i=1}^N
\int_0^t
\mathbf{P}\left(
Y_i(s-)\neq\bar Y_i(s-)
\right)\dd s
\leq
2\|u_0\|_{[0,T]}
\int_0^t
\frac{1}{N}\sum_{i=1}^N
R_i^{(N)}(s)\,\dd s.
\label{eq:baseline_error}
\end{align}
 \
 We next estimate $A_{i,t,2}^{(N)}$. By adding and subtracting,
we obtain
$
A_{i,t,2}^{(N)}
\leq
A_{i,t,2,1}^{(N)}
+
A_{i,t,2,2}^{(N)},
$
where
\begin{align}
A_{i,t,2,1}^{(N)}
&:=
\int_0^t
\mathbf{E}\Bigg[
\frac{1}{N}\sum_{j=1}^N
\left|
\int_0^{s-}
w\left(Y_i(u-),Y_j(u-)\right)
h(s-u)\,
\dd\left(Z_j^{(N)}(u)-\bar Z_j(u)\right)
\right|
\Bigg]\dd s,
\label{eq:A21}
\end{align}
and
\begin{align}
A_{i,t,2,2}^{(N)}
&:=
\int_0^t
\mathbf{E}\Bigg[
\frac{1}{N}\sum_{j=1}^N
\Big|
\int_0^{s-}
\Big[
w\left(Y_i(u-),Y_j(u-)\right)
-
w\left(\bar Y_i(u-),\bar Y_j(u-)\right)
\Big]
\nonumber\\
&\hspace{5cm}\times
h(s-u)\,\dd\bar Z_j(u)
\Big|
\Bigg]\dd s.
\label{eq:A22}
\end{align}
By \eqref{eq:A21}, we have,
\begin{align*}
A_{i,t,2,1}^{(N)}
&\leq  \int_0^t \mathbf{E} \left[ \frac{1}{N} \sum_{j=1}^N \int_0^{s-} |w\left(Y_i(u-),Y_j(u-)\right)| |h(s-u)| \dd \Delta_j^{(N)}(u) \right] \dd s.
\end{align*}
By summation and \hypref{hypothesis:weights},
\begin{align*}
\frac{1}{N} \sum_{i=1}^N A_{i,t,2,1}^{(N)} &\le \int_0^t \mathbf{E} \left[ \frac{1}{N} \sum_{j=1}^N \int_0^{s-} \left( \frac{1}{N} \sum_{i=1}^N |w\left(Y_i(u-),Y_j(u-)\right)|\right) |h(s-u)| \dd \Delta_j^{(N)}(u) \right] \dd s\\
&\leq W_0\mathbf{E} \left[ \frac{1}{N} \sum_{j=1}^N \int_0^t\int_0^{s-} |h(s-u)| \dd \Delta_j^{(N)}(u) \dd s\right] .
\end{align*}
By \lemref{Lemma A.1}, we have
\begin{align} \label{eq:A8}
\frac{1}{N} \sum_{i=1}^N A_{i,t,2,1}^{(N)}\leq W_0\int_0^t|h(t-s)| \mathbf{E} \left[\frac{1}{N} \sum_{j=1}^N\Delta_j^{(N)}(s) \right] \dd s.
\end{align}
By the boundedness of $w$ and \eqref{eq:A22}, and using the compensator
$\lambda(u,\bar Y_j)\,\dd u$ of $\bar Z_j$ , we have
\begin{align*}
A_{i,t,2,2}^{(N)}
&\leq
\frac{2W_0}{N}
\sum_{j=1}^N
\int_0^t
\mathbf{E}\Bigg[
\int_0^{s-}
|h(s-u)|
\Big(
\mathbf{1}_{\{Y_i(u-)\neq\bar Y_i(u-)\}}
+
\mathbf{1}_{\{Y_j(u-)\neq\bar Y_j(u-)\}}
\Big)
\,\dd\bar Z_j(u)
\Bigg]\dd s
\nonumber\\
&=
\frac{2W_0}{N}
\sum_{j=1}^N
\int_0^t
\mathbf{E}\Bigg[
\int_0^{s}
|h(s-u)|
\Big(
\mathbf{1}_{\{Y_i(u-)\neq\bar Y_i(u-)\}}
+
\mathbf{1}_{\{Y_j(u-)\neq\bar Y_j(u-)\}}
\Big)
\lambda(u,\bar Y_j)\,\dd u
\Bigg]\dd s.
\end{align*}
By \thmref{the:uniqueness} and Fubini's theorem, the limiting intensity $\lambda$ is
uniformly bounded on $[0,T]\times\mathcal{Y}$, we obtain
\begin{align}
\frac{1}{N} \sum_{i=1}^NA_{i,t,2,2}^{(N)}
&\leq
4W_0\|\lambda\|_{[0,T]\times\mathcal Y}
\int_0^t\int_0^s
|h(s-u)|
\left(
\frac1N\sum_{i=1}^N R_i^{(N)}(u)
\right)
\dd u\,\dd s
\nonumber\\
&\leq
4W_0\|\lambda\|_{[0,T]\times\mathcal Y}
\|h\|_{[0,T],1}
\int_0^t
\frac1N\sum_{i=1}^N R_i^{(N)}(u)\,\dd u.
\label{eq:A22_final}
\end{align}
Since $\lambda(\cdot,\bar Y_j)$ is predictable and bounded
on $[0,T]$, the compensator of $\bar Z_j$ is
$\int_0^\cdot\lambda(u,\bar Y_j)\,\dd u$.
Hence the compensated process $\bar M_j$ defined below
is a square-integrable martingale on $[0,T]$.
We define the compensated counting martingale
\[
\bar M_j(t)
:=
\bar Z_j(t)
-
\int_0^t \lambda(u,\bar Y_j)\,\dd u.
\]
By the Cauchy--Schwarz inequality,
\begin{align}
A_{i,t,3}^{(N)}
&\leq
\int_0^t
\Bigg[
\mathbf{E}
\left(
\frac1N\sum_{j=1}^N
\int_0^{s-}
w\left(\bar Y_i(u-),\bar Y_j(u-)\right)
h(s-u)\,
\dd\bar M_j(u)
\right)^2
\Bigg]^{1/2}
\dd s.
\label{eq:A334_final}
\end{align}
Since the compensated martingales $(\bar M_j)_{j\geq1}$ are pairwise
orthogonal, the cross terms vanish. Hence, by the martingale isometry,
\begin{align}
&\mathbf{E}
\left(
\frac1N\sum_{j=1}^N
\int_0^{s-}
w\left(\bar Y_i(u-),\bar Y_j(u-)\right)
h(s-u)\,
\dd\bar M_j(u)
\right)^2
\nonumber\\
=&
\frac1{N^2}
\sum_{j=1}^N
\mathbf{E}\left[
\int_0^s
w\left(\bar Y_i(u-),\bar Y_j(u-)\right)^2
h(s-u)^2
\lambda(u,\bar Y_j)\,\dd u
\right]
\nonumber\\
\leq&
\frac{W_0^2\|\lambda\|_{[0,T]\times\mathcal Y}}{N}
\int_0^s h(s-u)^2\,\dd u.
\label{eq:A33_final}
\end{align}
Therefore, by \eqref{eq:A334_final} and \eqref{eq:A33_final}, we have
\begin{align}
\frac1N\sum_{i=1}^N A_{i,t,3}^{(N)}
&\leq
\frac{W_0\sqrt{\|\lambda\|_{[0,T]\times\mathcal Y}}}{\sqrt N}
\int_0^t
\left(
\int_0^s h(s-u)^2\,\dd u
\right)^{1/2}
\dd s
\nonumber\\
&\leq
\frac{
tW_0\|h\|_{[0,T],2}
\sqrt{\|\lambda\|_{[0,T]\times\mathcal Y}}
}{\sqrt N}.
\label{eq:A3_bound}
\end{align}
We finally estimate $A_{i,t,4}^{(N)}$. For fixed $i$ and
$u\in[0,T]$, define
$
G_{ij}(u)
:=
w\left(\bar Y_i(u-),\bar Y_j(u-)\right)
\lambda(u,\bar Y_j),
$
and
$
m_i^w(u)
:=
\int_{\mathcal Y}
w\left(\bar Y_i(u-),y'(u-)\right)
\lambda(u,y')\,\nu(\dd y').
$
Since $\bar Y_j$ has law $\nu$, for every $j\neq i$,
\begin{align}
\mathbf{E}\left[
G_{ij}(u)\mid \bar Y_i
\right]
=
m_i^w(u).
\label{eq:A44_first}
\end{align}
Moreover, conditionally on $\bar Y_i$, the random variables
$\left(G_{ij}(u)\right)_{j\neq i}$ are independent.
By \eqref{eq:A3_new} and Fubini's theorem,
\begin{align}
A_{i,t,4}^{(N)}
&\leq
\int_0^t\int_0^s
|h(s-u)|
\mathbf{E}\left|
\frac1N\sum_{j=1}^N
\left(
G_{ij}(u)-m_i^w(u)
\right)
\right|
\,\dd u\,\dd s.
\label{eq:A4_first}
\end{align}
We separate the term $j=i$ and write
\begin{align}
&\mathbf{E}\left|
\frac1N\sum_{j=1}^N
\left(
G_{ij}(u)-m_i^w(u)
\right)
\right|
\leq
\frac1N
\mathbf{E}\left|
G_{ii}(u)-m_i^w(u)
\right|
+
\mathbf{E}\left|
\frac1N\sum_{j\neq i}
\left(
G_{ij}(u)-m_i^w(u)
\right)
\right|.
\label{eq:A4_decomposition}
\end{align}
By the boundedness of $w$ and $\lambda$,
$
|G_{ii}(u)|
\leq
W_0\|\lambda\|_{[0,T]\times\mathcal Y},
|m_i^w(u)|
\leq
W_0\|\lambda\|_{[0,T]\times\mathcal Y}.
$
Hence
\begin{equation}
\frac1N
\mathbf{E}\left|
G_{ii}(u)-m_i^w(u)
\right|
\leq
\frac{
2W_0\|\lambda\|_{[0,T]\times\mathcal Y}
}{N}.
\label{eq:A4_diagonal}
\end{equation}
For $j\ne i$, the random variables $G_{ij}(u)$ are
conditionally independent given $\bar Y_i$, with common
conditional mean $m_i^w(u)$ by \eqref{eq:A44_first}.
Hence, all conditional cross terms vanish.
Using \eqref{eq:A4_decomposition} and
\eqref{eq:A4_diagonal}, together with the conditional
Cauchy--Schwarz inequality and the tower property,
we obtain
\begin{align*}
&\mathbf E\left|
\frac1N\sum_{j=1}^N
\left(G_{ij}(u)-m_i^w(u)\right)
\right|\\
&\quad\leq
\frac{2W_0\|\lambda\|_{[0,T]\times\mathcal Y}}{N}
+
\mathbf E\left|
\frac1N\sum_{j\ne i}
\left(G_{ij}(u)-m_i^w(u)\right)
\right|\\
&\quad\leq
\frac{2W_0\|\lambda\|_{[0,T]\times\mathcal Y}}{N}
+
\frac1N\mathbf E\left[
\left(
\sum_{j\ne i}
\operatorname{Var}
\left(G_{ij}(u)\mid\bar Y_i\right)
\right)^{1/2}
\right]\\
&\quad\leq
W_0\|\lambda\|_{[0,T]\times\mathcal Y}
\frac{2+\sqrt{N-1}}{N}\\
&\quad\leq
W_0\|\lambda\|_{[0,T]\times\mathcal Y}
\left(
\frac1{\sqrt N}+\frac2N
\right),
\end{align*}
where we used
$|G_{ij}(u)|\leq W_0\|\lambda\|_{[0,T]\times\mathcal Y}$
to bound the conditional variances.
We now average $A_{i,t,4}^{(N)}$ over $i=1,\ldots,N$.
Using the estimate above and substituting it into
\eqref{eq:A4_first}, we obtain
\begin{align}
\frac1N\sum_{i=1}^N A_{i,t,4}^{(N)}
&\leq
W_0\|\lambda\|_{[0,T]\times\mathcal Y}
\left(
\frac1{\sqrt N}+\frac2N
\right)
\int_0^t\int_0^s
|h(s-u)|\,\dd u\,\dd s
\nonumber\\
&\leq
tW_0\|\lambda\|_{[0,T]\times\mathcal Y}
\|h\|_{[0,T],1}
\left(
\frac1{\sqrt N}+\frac2N
\right).
\label{eq:A4_bound_individual}
\end{align}
which converges to zero as $N\to\infty$.
We estimate the discrepancy between the latent processes.
For each $i$, define the first disagreement time
\begin{align}
\tau_i^{(N)}
:=
\inf\left\{
t\geq0:
Y_i(t)\neq\bar Y_i(t)
\right\}.
\label{245}
\end{align}
The processes $Y_i$ and $\bar Y_i$ start from the same
initial class and are driven by the same Poisson random
measure $\widetilde{\pi}_i$.
For $0<s\leq\tau_i^{(N)}$, their pre-jump states coincide.
If the common state is $q$, the first disagreement can occur
at time $s$ only if an atom $(s,\theta)$ of
$\widetilde{\pi}_i$ satisfies
$
\theta\in
I_{ql}\bigl(\lambda_i^{(N)}(s)\bigr)
\triangle
I_{ql}\bigl(\lambda(s,\bar Y_i)\bigr)
$
for some $l\neq q$.
By the compensation formula and the construction of
the intervals $I_{ql}$ in \defref{Definition1}, we obtain
\begin{align*}
R_i^{(N)}(t)
&=
\mathbf P\bigl(\tau_i^{(N)}\leq t\bigr)\\
&\leq
\int_0^t
\mathbf E\Bigg[
\mathbf1_{\{s\leq\tau_i^{(N)}\}}
\sum_{q=1}^Q
\mathbf1_{\{Y_i(s-)=q\}}
\sum_{l\neq q}
\left|
\gamma_{ql}\bigl(\lambda_i^{(N)}(s)\bigr)
-
\gamma_{ql}\bigl(\lambda(s,\bar Y_i)\bigr)
\right|
\Bigg]\dd s\\
&\leq
(Q-1)L_\gamma
\int_0^t
\mathbf E\left[
\left|
\lambda_i^{(N)}(s)-\lambda(s,\bar Y_i)
\right|
\right]\dd s,
\end{align*}
where the last inequality follows from
\hypref{hypothesis:smooth_switching}
and the fact that only one class indicator is nonzero.

Recalling \eqref{eq:intensity_diff_integral}, we therefore obtain
\begin{equation}
\frac1N\sum_{i=1}^N R_i^{(N)}(t)
\leq
(Q-1)L_\gamma
\mathbf{E}\left[
\frac1N\sum_{i=1}^N
\Delta_i^{(N)}(t)
\right].
\label{eq:R_average}
\end{equation}
Combining \eqref{eq:intensity_difference_first},
\eqref{eq:baseline_error}, \eqref{eq:A8}, \eqref{eq:A22_final},
\eqref{eq:A3_bound}, \eqref{eq:A4_bound_individual}, and
\eqref{eq:R_average}, and using boundedness of $h$, gives
\begin{align}
\frac1N\sum_{i=1}^N\int_0^t \mathbf{E}\left[ \left| \lambda_i^{(N)}(s) - \lambda(s ,\bar Y_i) \right| \right]\dd s
&=\mathbf{E}\left[
\frac1N\sum_{i=1}^N
\Delta_i^{(N)}(t)
\right]\nonumber\\
&\leq
C_T'
\int_0^t
\mathbf{E}\left[
\frac1N\sum_{i=1}^N
\Delta_i^{(N)}(s)
\right]
\,\dd s
+
\varepsilon_N,
\label{eq:Delta_gronwall}
\end{align}
where
\[
C_T'
:=
2L_f\|u_0\|_{[0,T]}(Q-1)L_\gamma
+
L_fW_0\|h\|_{[0,T]}
+
4L_fW_0
\|\lambda\|_{[0,T]\times\mathcal Y}
\|h\|_{[0,T],1}
(Q-1)L_\gamma,
\]
and
\[
\varepsilon_N
=
\frac{
L_fTW_0\|h\|_{[0,T],2}
\sqrt{\|\lambda\|_{[0,T]\times\mathcal Y}}
}{\sqrt N}
+
L_fTW_0
\|\lambda\|_{[0,T]\times\mathcal Y}
\|h\|_{[0,T],1}
\left(
\frac1{\sqrt N}+\frac2N
\right).
\]
By \eqref{eq:Delta_gronwall} and
Gr\"onwall's inequality in \lemref{Lemma A.5}, for every $t\in[0,T]$,
\begin{align}
\mathbf{E}\left[
\frac1N\sum_{i=1}^N
\Delta_i^{(N)}(t)
\right]
\leq
\varepsilon_N e^{C_T'T}\longrightarrow0,
\label{eq:Delta_final}
\end{align}
By the definition of $\varepsilon_N$, we have
$\varepsilon_N=O(N^{-1/2})$.
Hence, by \eqref{eq:tv_distance} and
\eqref{eq:Delta_final},
\begin{align*}
\frac1N\sum_{i=1}^N
\mathbf E\left[
\sup_{t\in[0,T]}
\left|Z_i^{(N)}(t)-\bar Z_i(t)\right|
\right]
&\leq
\mathbf E\left[
\frac1N\sum_{i=1}^N
\Delta_i^{(N)}(T)
\right]
\leq\frac{C_T}{\sqrt N}.
\end{align*}
Similarly, by \eqref{eq:R_average} and
\eqref{eq:Delta_final},
\begin{align*}
\frac1N\sum_{i=1}^N R_i^{(N)}(T)
&\leq
(Q-1)L_\gamma
\mathbf E\left[
\frac1N\sum_{i=1}^N
\Delta_i^{(N)}(T)
\right]
\leq\frac{C_T}{\sqrt N}.
\end{align*}
The second assertion follows from
\eqref{eq:latent_disagreement}.
\hfill $\square$


\end{proof}

\subsubsection{Proof of Theorem \ref{thm:empirical_convergence}}\label{proof3.4}


\begin{proof}
Let $d_0$ be a metric inducing the Skorokhod topology on
$D([0,T],\mathbb N)$ such that
$d_0(\eta,\zeta)\leq\sup_{t\in[0,T]}|\eta(t)-\zeta(t)|$.
On $D([0,T],\{1,\ldots,Q\})$, set $d_Y:=d_S^T\wedge1$,
where $d_S^T$ is given by \eqref{eq:skorokhod_metric}
for real-valued paths. Equip $\mathcal S$ with the product metric
\[
d_{\mathcal S}\bigl((\eta,y),(\widetilde\eta,\widetilde y)\bigr)
:=\bigl(d_0(\eta,\widetilde\eta)\wedge1\bigr)
+d_Y(y,\widetilde y).
\]

Let $\mathcal T:=\{\varphi:\mathcal S\to\mathbb R:
\|\varphi\|_{BL}\leq1\}$ be the bounded Lipschitz unit ball.
Fix $\varphi\in\mathcal T$ and set $G_i:=\varphi(\bar Z_i,\bar Y_i)$.
The pairs $(\bar Z_i,\bar Y_i)_{i\geq1}$ are i.i.d.\ with law
$\mu_\infty$, so $\mathbf E[G_i]=\int_{\mathcal S}\varphi\,\dd\mu_\infty$.
Adding and subtracting the empirical mean of the $G_i$ gives
\begin{align*}
&\mathbf E\left|\int_{\mathcal S}
  \varphi\,(\dd\mu_N-\dd\mu_\infty)\right|\\
\leq&
\mathbf E\left[
\frac1N\sum_{i=1}^N
\left|
\varphi(Z_i^{(N)},Y_i)
-
\varphi(\bar Z_i,\bar Y_i)
\right|
\right]
+
\mathbf E\left|
\frac1N\sum_{i=1}^N
\varphi(\bar Z_i,\bar Y_i)
-
\int_{\mathcal S}
\varphi(\eta,y)\,
P_{[0,T]}(\dd\eta\mid y)\,\nu(\dd y)
\right|\\
\leq&
\frac1N\sum_{i=1}^N\mathbf E\left|
  \varphi(Z_i^{(N)},Y_i)-\varphi(\bar Z_i,\bar Y_i)\right|
+\mathbf E\left|\frac1N\sum_{i=1}^N
  \bigl(G_i-\mathbf E[G_i]\bigr)\right|.
\end{align*}
To bound the first term, note that $\|\varphi\|_L\leq1$ and
that $d_Y$ vanishes on identical paths and is bounded by one.
Thus
\begin{align*}
&\frac1N\sum_{i=1}^N\mathbf E\left|
  \varphi(Z_i^{(N)},Y_i)-\varphi(\bar Z_i,\bar Y_i)\right|\\
&\quad\leq
\frac1N\sum_{i=1}^N\mathbf E\left[
  \sup_{t\in[0,T]}|Z_i^{(N)}(t)-\bar Z_i(t)|\right]
+\frac1N\sum_{i=1}^N\mathbf P\bigl(
  \exists t\in[0,T]:Y_i(t)\ne\bar Y_i(t)\bigr)
\xrightarrow[N\to\infty]{}0
\end{align*}
by \thmref{thm:large_population}.
For the second term, the $G_i$ are independent and $|G_i|\leq1$.
Hence \lemref{Lemma A.2} gives
\[
\mathbf E\left|\frac1N\sum_{i=1}^N
  \bigl(G_i-\mathbf E[G_i]\bigr)\right|
\leq\frac1N\left(\sum_{i=1}^N\operatorname{Var}(G_i)\right)^{1/2}
\leq\frac1{\sqrt N}.
\]
Combining the two bounds gives
\begin{equation}\label{eq:fixed_phi_convergence}
\mathbf E\left|\int_{\mathcal S}
  \varphi\,(\dd\mu_N-\dd\mu_\infty)\right|
\xrightarrow[N\to\infty]{}0.
\end{equation}

To extend \eqref{eq:fixed_phi_convergence} from a fixed test function
to the supremum over $\mathcal T$, fix $0<\varepsilon<1$.
As $\mathcal S$ is Polish, $\mu_\infty$ is tight.
Choose a compact set $K\subset\mathcal S$ with
$\mu_\infty(K)>1-\varepsilon$.
The functions in $\mathcal T$ are uniformly bounded and
$1$-Lipschitz. By the Arzel\`a--Ascoli theorem, there exist
$\varphi_1,\ldots,\varphi_k\in\mathcal T$ such that, for each
$\varphi\in\mathcal T$, some $\varphi_j$ satisfies
$\sup_{x\in K}|\varphi(x)-\varphi_j(x)|\leq\varepsilon$.
This approximation extends to
$K_\varepsilon:=\{z\in\mathcal S:d_{\mathcal S}(z,K)<\varepsilon\}$.
Indeed, for $z\in K_\varepsilon$, choose $y_z\in K$ with
$d_{\mathcal S}(z,y_z)<\varepsilon$. Then
\[
|\varphi(z)-\varphi_j(z)|
\leq 2d_{\mathcal S}(z,y_z)+|\varphi(y_z)-\varphi_j(y_z)|
\leq3\varepsilon.
\]

To control the mass outside $K_\varepsilon$, let
$g(z):=\max\{0,1-\varepsilon^{-1}d_{\mathcal S}(z,K)\}$.
Since $\mathbf1_K\leq g\leq\mathbf1_{K_\varepsilon}$ and
$\|g\|_{BL}\leq1+\varepsilon^{-1}$, applying
\eqref{eq:fixed_phi_convergence} to $g/(1+\varepsilon^{-1})$ gives
\[
\limsup_{N\to\infty}\mathbf E[\mu_N(K_\varepsilon^c)]
\leq 1-\int_{\mathcal S}g\,\dd\mu_\infty
\leq\mu_\infty(K^c)<\varepsilon.
\]
For each $\varphi\in\mathcal T$, the approximation error
$|\varphi-\varphi_j|$ is bounded by $3\varepsilon$ on $K_\varepsilon$
and by $2$ on its complement. Applying these bounds in \eqref{2.1} gives
\begin{align*}
d_{BL}(\mu_N,\mu_\infty)
&\leq
\max_{1\leq j\leq k}\left|\int_{\mathcal S}
   \varphi_j\,(\dd\mu_N-\dd\mu_\infty)\right|\\
&\quad+6\varepsilon+2\bigl(\mu_N(K_\varepsilon^c)+\mu_\infty(K_\varepsilon^c)\bigr).
\end{align*}
The expectation of the maximum tends to zero by
\eqref{eq:fixed_phi_convergence}, since the maximum is bounded
by the sum of finitely many terms. Taking expectations and using
$\mu_\infty(K_\varepsilon^c)<\varepsilon$ yields
\[
\limsup_{N\to\infty}\mathbf E[d_{BL}(\mu_N,\mu_\infty)]
\leq10\varepsilon.
\]
Letting $\varepsilon\downarrow0$ proves the assertion.
\hfill $\square$
\end{proof}

\subsection{Auxiliary results for the fluctuation limit}

\begin{lemma}\label{intensity}
Let $\lambda_i^{(N)}(s)$ be as in \eqref{eq:intensity}.
Under \textup{\hypref{hypothesis:1}} and
\textup{\ref{hypothesis:weights}}, for every $T>0$ and $0\leq t\leq T$,
\[
\frac1N\sum_{i=1}^N\mathbf E\int_0^t\lambda_i^{(N)}(s)\,\dd s
\leq \bigl(f(0)+L_f\|u_0\|_{[0,T]}\bigr)T
 \exp(L_fW_0\|h\|_{[0,T]}T).
\]
\end{lemma}
\begin{proof}
Fix $N$ and $T$. By the  \textup{\hypref{hypothesis:1}} and \textup{\ref{hypothesis:weights}} , we have
\begin{align*}
\frac{1}{N}\sum_{i=1}^N\mathbf{E}[\lambda_i^{(N)}(t)]  \le& \frac{1}{N}\sum_{i=1}^N \mathbf{E}\Bigg[|f(0)| + L_f |u_0(t, Y_i(t-))| \\
&\qquad+
L_f \left| \frac{1}{N} \sum_{j=1}^N \int_0^{t-} w(Y_i(s-), Y_j(s-)) h(t-s) \dd Z_j^{(N)}(s) \right|\Bigg]\\
\le& |f(0)| +L_f\|u_0\|_{[0,T]}+ L_f W_0 \|h\|_{[0,T]} \int_0^t\left( \frac{1}{N} \sum_{j=1}^N \mathbf{E}[\lambda_j^{(N)}(s)] \right) \dd s.
\end{align*}
By Gronwall's inequality (\lemref{Lemma A.5}), it follows immediately that
\begin{align*}
\frac{1}{N}\sum_{i=1}^N\mathbf{E}[\lambda_i^{(N)}(t)] \le \left(|f(0)|  +L_f\|u_0\|_{[0,T]}\right)\, \exp\Big( L_f
 W_0 \, \|h\|_{[0,T]} \,T \Big).
\end{align*}
In particular, integrating this upper bound over the interval $[0, t]$, we obtain
\begin{align*}
\frac{1}{N}\sum_{i=1}^N\mathbf{E}[\int_0^t\lambda_i^{(N)}(s)\dd s]
=&\frac{1}{N}\sum_{i=1}^N \int_0^t \mathbf{E}[\lambda_i^{(N)}(s)] \dd s \\
\le& \left(|f
(0)| +L_f\|u_0\|_{[0,T]}\right) T \exp \left( L_f W_0 \|h\|_{[0,T]} T\right).
\end{align*}
\hfill $\square$
\end{proof}


\begin{theorem}
\label{thm:feedback_L2_bound}
Assume \textup{\hypref{hypothesis:1}}, \textup{\ref{hypothesis:weights}} and  \textup{\ref{hypothesis:smooth_switching}}
, together with the bounded
transition-rate condition in \textup{\defref{Definition1}}.
Then, for every $T>0$, there exists a constant
$C_T<\infty$, such that
\begin{equation}\label{eq:feedback_L2_condition}
\sup_{N\geq1}\sum_{q=1}^Q
\mathbf E\left[
\int_0^T|\mathcal D_q^{(N)}(s)|^2\,\dd s
\right]
\leq C_T,
\end{equation}
where $\mathcal D_q^{(N)}$ is defined in \eqref{eq:ctls178}.
\end{theorem}

\begin{proof}
Fix $T>0$.
Recall the first disagreement times $\tau_i^{(N)}$
defined in \eqref{245} and set
\[
J_N(t):=
\sum_{i=1}^N\mathbf1_{\{\tau_i^{(N)}\leq t\}}
+\sum_{i=1}^N\sum_{l=1}^Q
\int_0^t
\left|\dd\bigl(Z_{i,l}^{(N)}-\bar Z_{i,l}\bigr)(s)\right|.
\]
The first term counts particles for which a class
disagreement has occurred by time $t$, while the second
measures the total variation of the differences between
the coupled class-specific counting processes.
By non-anticipativity and the boundedness of $\lambda$,
\eqref{eq:ctls178} gives
\[
\sup_{t\in[0,T]}|\mathcal D_q^{(N)}(t)|
\leq
\frac{\|\lambda\|_{[0,T]\times\mathcal Y}}{\sqrt N}
\sum_{i=1}^N\mathbf1_{\{\tau_i^{(N)}\leq T\}}
\leq
\frac{\|\lambda\|_{[0,T]\times\mathcal Y}}{\sqrt N}J_N(T).
\]
It therefore suffices to prove that
$\mathbf E[J_N(T)^2]\leq C_TN$.
To estimate the intensity differences, we compare the
empirical input from the limiting particles with the
mean-field input along the same class trajectory $Y_i$.
Compensating $\bar Z_j$ and grouping the resulting
drift terms by class, we obtain
\begin{align*}
\eta_i^{(N)}(t)
:={}&
\frac1N\sum_{j=1}^N\int_0^{t-}
w(Y_i(s-),\bar Y_j(s-))h(t-s)\,\dd\bar Z_j(s)
\\
&-\sum_{l=1}^Q\int_0^t
w(Y_i(s-),l)h(t-s)m_l(s)\,\dd s\\
={}&
\frac1N\sum_{j=1}^N\int_0^{t-}
w(Y_i(s-),\bar Y_j(s-))h(t-s)\,\dd\bar M_j(s)
\\
&+\sum_{l=1}^Q\int_0^t
w(Y_i(s-),l)h(t-s)
\left[
\frac1N\sum_{j=1}^N\lambda_l(s,\bar Y_j)-m_l(s)
\right]\dd s.
\end{align*}
The independence and identical distribution of the
$\bar Y_j$ imply that
\[
\mathbf E\left|
\frac1N\sum_{j=1}^N\lambda_l(s,\bar Y_j)-m_l(s)
\right|^2
=
\frac1N\operatorname{Var}\bigl(\lambda_l(s,\bar Y_1)\bigr)
\leq
\frac{\|\lambda\|_{[0,T]\times\mathcal Y}^2}{N}.
\]
For fixed $t$, the stochastic integrands are predictable,
and the $\bar M_j$ are orthogonal square-integrable
martingales in the common filtration.
Applying the martingale isometry to the first term
and the Cauchy--Schwarz inequality to the second yields
\begin{align*}
\mathbf E|\eta_i^{(N)}(t)|^2
&\leq
\frac{2W_0^2}{N}
\left(
\|\lambda\|_{[0,T]\times\mathcal Y}
+Q^2T\|\lambda\|_{[0,T]\times\mathcal Y}^2
\right)
\int_0^t|h(t-s)|^2\,\dd s
\leq\frac{C_T}{N}.
\end{align*}
Consequently, for $t\leq T$,
\begin{equation}\label{eq:feedback_empirical_input_bound}
\mathbf E\left[
\left(\sum_{i=1}^N|\eta_i^{(N)}(t)|\right)^2
\right]
\leq
N\sum_{i=1}^N\mathbf E|\eta_i^{(N)}(t)|^2
\leq C_TN.
\end{equation}
Inserting $\lambda(t,Y_i)$ and grouping the counting
processes by class, the Lipschitz continuity of $f$ gives
\begin{align*}
|\lambda_i^{(N)}(t)-\lambda(t,\bar Y_i)|
\leq
\frac{L_fW_0\|h\|_{[0,T]}}{N}J_N(t-)
+L_f|\eta_i^{(N)}(t)|
+2\|\lambda\|_{[0,T]\times\mathcal Y}
\mathbf1_{\{\tau_i^{(N)}<t\}}.
\end{align*}
Summing over $i$ yields
\begin{equation}\label{eq:feedback_intensity_sum_bound}
\sum_{i=1}^N
|\lambda_i^{(N)}(t)-\lambda(t,\bar Y_i)|
\leq
C_TJ_N(t-)+L_f\sum_{i=1}^N|\eta_i^{(N)}(t)|.
\end{equation}

We next estimate the compensator of $J_N$.
For $s\leq\tau_i^{(N)}$, the two pre-jump classes
coincide. A first disagreement occurs when the common
Poisson mark lies in the symmetric difference of the
corresponding transition intervals.
Thus the compensator of the first term in $J_N$
has predictable density
\begin{align*}
a_N(s)
={}&
\sum_{i=1}^N\mathbf1_{\{s\leq\tau_i^{(N)}\}}
\sum_{l\neq Y_i(s-)}
\left|
\gamma_{Y_i(s-),l}\bigl(\lambda_i^{(N)}(s)\bigr)
-\gamma_{Y_i(s-),l}\bigl(\lambda(s,\bar Y_i)\bigr)
\right|
\\
\leq{}&
(Q-1)L_\gamma\sum_{i=1}^N
|\lambda_i^{(N)}(s)-\lambda(s,\bar Y_i)|.
\end{align*}
For the second term, an unshared event contributes one,
while a common event contributes two if the pre-jump
classes differ and zero otherwise.
The corresponding compensator density for particle $i$
is therefore
\[
|\lambda_i^{(N)}(s)-\lambda(s,\bar Y_i)|
+2\min\{\lambda_i^{(N)}(s),\lambda(s,\bar Y_i)\}
\mathbf1_{\{Y_i(s-)\neq\bar Y_i(s-)\}}.
\]
Since $Y_i(s-)\neq\bar Y_i(s-)$ implies
$\tau_i^{(N)}<s$, combining these two densities with
\eqref{eq:feedback_intensity_sum_bound} shows that
the predictable density $r_N$ of the compensator
of $J_N$ satisfies
\begin{align*}
r_N(s)
\leq{}&
\bigl(1+(Q-1)L_\gamma\bigr)
\sum_{i=1}^N|\lambda_i^{(N)}(s)-\lambda(s,\bar Y_i)|
+2\|\lambda\|_{[0,T]\times\mathcal Y}
\sum_{i=1}^N\mathbf1_{\{\tau_i^{(N)}<s\}}
\\
\leq{}&
C_T\left(J_N(s-)+\sum_{i=1}^N|\eta_i^{(N)}(s)|\right).
\end{align*}

The common initial conditions give $J_N(0)=0$.
The independent driving Poisson random measures almost
surely have no simultaneous atoms in time.
Hence $0\leq\Delta J_N(s)\leq2$, and
\[
\Delta(J_N^2)(s)
=2J_N(s-)\Delta J_N(s)+(\Delta J_N(s))^2
\leq\bigl(2J_N(s-)+2\bigr)\Delta J_N(s).
\]
For $m\geq1$, let
$
\tau_m:=\inf\{t\geq0:J_N(t)\geq m\}.
$
Stopping at $\tau_m$ and applying the compensation
formula, Young's inequality and
\eqref{eq:feedback_empirical_input_bound}, we obtain
\begin{align*}
\mathbf E[J_N(t\wedge\tau_m)^2]
\leq{}&
\mathbf E\int_0^t
\mathbf1_{\{s\leq\tau_m\}}
\bigl(2J_N(s-)+2\bigr)r_N(s)\,\dd s
\\
\leq{}&
C_T\int_0^t
\mathbf E[J_N(s\wedge\tau_m)^2]\,\dd s+C_TN.
\end{align*}
Gr\"onwall's inequality gives
$
\mathbf E[J_N(T\wedge\tau_m)^2]\leq C_TN
$
uniformly in $m$.
By non-explosion, $\tau_m\uparrow\infty$ almost surely.
Fatou's lemma and the monotonicity of $J_N$ therefore yield,
for $t\leq T$,
\begin{equation}\label{eq:feedback_disagreement_second_moment}
\mathbf E\left[
\left(\sum_{i=1}^N
\mathbf1_{\{\tau_i^{(N)}\leq t\}}\right)^2
\right]
\leq\mathbf E[J_N(T)^2]
\leq C_TN.
\end{equation}
Returning to the initial estimate for
$\mathcal D_q^{(N)}$, we obtain
\begin{align*}
\sum_{q=1}^Q\mathbf E\left[
\int_0^T|\mathcal D_q^{(N)}(s)|^2\,\dd s
\right]
&\leq
T\sum_{q=1}^Q\mathbf E\left[
\sup_{t\in[0,T]}|\mathcal D_q^{(N)}(t)|^2
\right]\\
&\leq
\frac{QT\|\lambda\|_{[0,T]\times\mathcal Y}^2}{N}
\mathbf E[J_N(T)^2]
\leq C_T.
\end{align*}
The bound is uniform in $N$, proving
\eqref{eq:feedback_L2_condition}.
\hfill $\square$
\end{proof}



\begin{proposition}\label{prop:X_V_bound}
Assume \textup{\hypref{hypothesis:1}},
\textup{\ref{hypothesis:weights}}, \textup{\ref{hypothesis:smooth_switching}} and the bounded transition-rate
condition in \textup{\defref{Definition1}}.
Then, for every $T>0$, there exists a constant $C_T<\infty$,
independent of $N$, such that
\begin{align}
\mathbf E\left[\sup_{ t\leq T}\sum_{q=1}^Q
|V_q^{(N)}(t)|^2
\right]
&\leq C_T,\label{eq:V_uniform_second_moment}\\
\mathbf E\left[\sup_{t\leq T}\frac1N
\sum_{i=1}^N\sum_{q=1}^Q|X_{i,q}^{(N)}(t)|^2\right]
&\leq C_T.\label{eq:X_uniform_second_moment}
\end{align}
\end{proposition}


\begin{proof}
Fix $T>0$. By \eqref{eq:ctls79} and \eqref{eq:ctls11},
\[
V_q^{(N)}(t)
=\overline M_q^{(N)}(t)
+\int_0^t\bigl(\mathcal H_q^{(N)}(s)
+\mathcal D_q^{(N)}(s)+\mathcal B_q^{(N)}(s)\bigr)\,\dd s.
\]
We bound $V^{(N)}$ in terms of the weighted input
fluctuations. By \eqref{eq:ctls6}, \eqref{eq:ctls101} and
the Lipschitz continuity of $f$,
\begin{equation}\label{eq:H_second_moment_bound}
|\mathcal H_q^{(N)}(s)|^2
\leq
\left(\frac{L_f}{N}\sum_{i=1}^N\sum_{l=1}^Q
|X_{i,l}^{(N)}(s)|\right)^2
\leq \frac{L_f^2Q}{N}\sum_{i=1}^N\sum_{l=1}^Q
|X_{i,l}^{(N)}(s)|^2,
\end{equation}
where the second inequality follows from Cauchy--Schwarz.
For the martingale term, Doob's maximal inequality,
the orthogonality of the compensated counting processes and
\lemref{intensity} give
\begin{equation}\label{eq:M_uniform_second_moment}
\mathbf E\bigl[\|\overline M_q^{(N)}\|_{[0,T]}^2\bigr]
\leq 4\mathbf E\bigl[|\overline M_q^{(N)}(T)|^2\bigr]
=\frac4N\sum_{i=1}^N
\mathbf E\int_0^T\lambda_{i,q}^{(N)}(s)\,\dd s
\leq C_T.
\end{equation}
Since the limiting class processes are i.i.d.,
\[
\mathbf E|\mathcal B_q^{(N)}(s)|^2
=\operatorname{Var}\bigl(\lambda_q(s,\bar Y_1)\bigr)
\leq\|\lambda\|_{[0,T]\times\mathcal Y}^2.
\]
Applying Cauchy--Schwarz to the time integrals and using
\eqref{eq:feedback_L2_condition} for $\mathcal D_q^{(N)}$, we obtain
\begin{align}
\sum_{q=1}^Q\mathbf E\left[
\sup_{t\leq T}\left|\int_0^t\mathcal B_q^{(N)}(s)\,\dd s\right|^2
\right]
&\leq T\sum_{q=1}^Q\int_0^T
\mathbf E|\mathcal B_q^{(N)}(s)|^2\,\dd s
\leq C_T,\label{eq:B_integrated_second_moment}\\
\sum_{q=1}^Q\mathbf E\left[
\sup_{t\leq T}\left|\int_0^t\mathcal D_q^{(N)}(s)\,\dd s\right|^2
\right]
&\leq T\sum_{q=1}^Q\int_0^T
\mathbf E|\mathcal D_q^{(N)}(s)|^2\,\dd s
\leq C_T.\label{eq:D_integrated_second_moment}
\end{align}
For $K\geq1$, let
\[
\tau_K:=\inf\left\{t\geq0:
\sum_{q=1}^Q|V_q^{(N)}(t)|^2\geq K\right\}\wedge T.
\]
We take the supremum in the decomposition of $V_q^{(N)}$
up to $t\wedge\tau_K$ and apply Cauchy--Schwarz to the integral
of $\mathcal H_q^{(N)}$. The preceding estimates then give,
for $0\leq t\leq T$,
\begin{equation}\label{eq:V_second_bound_compact}
\mathbf E\left[\sum_{q=1}^Q
\|V_q^{(N)}\|_{[0,t\wedge\tau_K]}^2\right]
\leq C_T+C_T\int_0^t\mathbf E\left[
\sup_{u\leq s\wedge\tau_K}\frac1N
\sum_{i=1}^N\sum_{l=1}^Q|X_{i,l}^{(N)}(u)|^2
\right]\dd s.
\end{equation}
To bound $X_{i,q}^{(N)}$ in terms of $V_q^{(N)}$, we compensate
the jumps of $w(Y_i(\cdot),q)$ in \eqref{eq:ctls10}.
By \eqref{eq:Y_SDE}, this gives the square-integrable martingale
\begin{align}
M_{i,q}(t)
:={}&w(Y_i(t),q)-w(Y_i(0),q)\nonumber\\
&-\int_0^t\sum_{r\neq Y_i(s-)}
\gamma_{Y_i(s-),r}\bigl(\lambda_i^{(N)}(s)\bigr)
\bigl[w(r,q)-w(Y_i(s-),q)\bigr]\,\dd s.
\label{eq:Dynkin_X_bound}
\end{align}
The drift integrand in
\eqref{eq:Dynkin_X_bound} is bounded in absolute value by
$2W_0\Gamma_0$, and the predictable quadratic variation satisfies
\begin{align}
\dd\langle M_{i,q}\rangle_s
&=\sum_{r\neq Y_i(s-)}
\gamma_{Y_i(s-),r}\bigl(\lambda_i^{(N)}(s)\bigr)
\bigl[w(r,q)-w(Y_i(s-),q)\bigr]^2\,\dd s
\nonumber\\
&\leq4W_0^2\Gamma_0\,\dd s.
\label{eq:Y_martingale_bound}
\end{align}
Substituting \eqref{eq:Dynkin_X_bound} into \eqref{eq:ctls10}
gives two time integrals and a stochastic convolution.
By the drift bound and the boundedness of $w$, $h$ and $h'$,
Cauchy--Schwarz applied to the two time integrals yields
\begin{align*}
\sup_{u\leq t\wedge\tau_K}|X_{i,q}^{(N)}(u)|^2
&\leq C_T\int_0^t
\|V_q^{(N)}\|_{[0,s\wedge\tau_K]}^2\,\dd s\\
&\quad+2\sup_{u\leq t}\left|
\int_0^u V_q^{(N)}(s-)\mathbf1_{\{s\leq\tau_K\}}
h(u-s)\,\dd M_{i,q}(s)\right|^2.
\end{align*}
Here the stopped convolution agrees with the original one
for $u\leq t\wedge\tau_K$.
The process $V_q^{(N)}(s-)\mathbf1_{\{s\leq\tau_K\}}$
is predictable and bounded in absolute value by $\sqrt K$.
Together with \eqref{eq:Y_martingale_bound} and the boundedness
of $h'$, this justifies the use of the stochastic Fubini theorem.
Since $h(0)=0$,
\begin{align*}
&\int_0^u V_q^{(N)}(s-)\mathbf1_{\{s\leq\tau_K\}}
h(u-s)\,\dd M_{i,q}(s)\\
=&\int_0^u\left(
\int_0^r V_q^{(N)}(s-)\mathbf1_{\{s\leq\tau_K\}}
h'(r-s)\,\dd M_{i,q}(s)\right)\dd r.
\end{align*}
Cauchy--Schwarz and the martingale isometry now give
\begin{align*}
&\mathbf E\left[\sup_{u\leq t}\left|
\int_0^u V_q^{(N)}(s-)\mathbf1_{\{s\leq\tau_K\}}
h(u-s)\,\dd M_{i,q}(s)\right|^2\right]\\
\leq &t\int_0^t\mathbf E\int_0^r
|V_q^{(N)}(s-)|^2\mathbf1_{\{s\leq\tau_K\}}
|h'(r-s)|^2\,\dd\langle M_{i,q}\rangle_s\,\dd r\\
\leq& C_T\int_0^t
\mathbf E\left[\|V_q^{(N)}\|_{[0,s\wedge\tau_K]}^2\right]\dd s.
\end{align*}
Combining these bounds, averaging over $i$ and summing over $q$,
we obtain
\begin{equation}\label{eq:X_second_bound_compact}
\mathbf E\left[
\sup_{u\leq t\wedge\tau_K}\frac1N
\sum_{i=1}^N\sum_{q=1}^Q|X_{i,q}^{(N)}(u)|^2
\right]
\leq C_T\int_0^t\mathbf E\left[
\sum_{q=1}^Q\|V_q^{(N)}\|_{[0,s\wedge\tau_K]}^2
\right]\dd s.
\end{equation}
For fixed $K$, the bound on the stopped integrand ensures that
the left-hand sides of \eqref{eq:X_second_bound_compact} and
\eqref{eq:V_second_bound_compact} are finite.
Applying Gr\"onwall's inequality to their sum gives
\[
\mathbf E\left[\sum_{q=1}^Q
\|V_q^{(N)}\|_{[0,T\wedge\tau_K]}^2\right]
+\mathbf E\left[
\sup_{t\leq T\wedge\tau_K}\frac1N
\sum_{i=1}^N\sum_{q=1}^Q|X_{i,q}^{(N)}(t)|^2
\right]\leq C_T,
\]
uniformly in $N$ and $K$.
For each fixed $N$, the c\`adl\`ag paths of $V^{(N)}$ are
bounded on $[0,T]$, so $\tau_K=T$ for all sufficiently large
$K$ almost surely. Letting $K\to\infty$ and applying Fatou's lemma
gives \eqref{eq:V_uniform_second_moment} and
\eqref{eq:X_uniform_second_moment}, since the supremum of a sum
is bounded by the sum of the suprema.
\hfill $\square$
\end{proof}


\begin{lemma}\label{lem:C_remainder_convergence}
Fix $T>0$ and $q,l\in\{1,\ldots,Q\}$. Under
 \textup{\hypref{hypothesis:1}},
\textup{\ref{hypothesis:weights}} and  \textup{\ref{hypothesis:smooth_switching}}, we have
\begin{align}\label{eq:C_remainder_convergence}
&\mathbf E\Bigg[
\sup_{t\in[0,T]}
\Bigg|
\int_0^t\int_0^s
V_l^{(N)}(u)
\Bigg[
\frac1N\sum_{i=1}^N
f'(x(s,Y_i))
\mathbf1_{\{Y_i(s-)=q\}}
w(Y_i(u-),l)\nonumber\\
&\qquad\qquad\qquad\qquad\qquad\qquad
-a_{q,l}(s,u)
\Bigg]
h'(s-u)\,\dd u\,\dd s
\Bigg|
\Bigg]
\xrightarrow[N\to\infty]{}0.
\end{align}
\end{lemma}

\begin{proof}
Define the centred empirical coefficient
\begin{align*}
D_{q,l}^{(N)}(s,u)
:=\frac1N\sum_{i=1}^N
f'(x(s,Y_i))\mathbf1_{\{Y_i(s-)=q\}}w(Y_i(u-),l)
-a_{q,l}(s,u).
\end{align*}
Since $x(s,\cdot)$ is non-anticipative and $Y_i$ and $\bar Y_i$
coincide before $\tau_i^{(N)}$, the bounds $|f'|\leq L_f$
and $|w|\leq W_0$ yield, for $0\leq u\leq s\leq T$,
\begin{align*}
&\left|
\frac1N\sum_{i=1}^N
f'(x(s,Y_i))\mathbf1_{\{Y_i(s-)=q\}}w(Y_i(u-),l)
-\frac1N\sum_{i=1}^N
f'(x(s,\bar Y_i))\mathbf1_{\{\bar Y_i(s-)=q\}}
w(\bar Y_i(u-),l)
\right|
\\
&\qquad\leq \frac{2L_fW_0}{N}\sum_{i=1}^N
\mathbf1_{\{\tau_i^{(N)}\leq s\}}.
\end{align*}
On the other hand, the limiting summands are independent,
identically distributed, and have mean $a_{q,l}(s,u)$.
Consequently,
\begin{align*}
&\mathbf E\left|
\frac1N\sum_{i=1}^N
f'(x(s,\bar Y_i))\mathbf1_{\{\bar Y_i(s-)=q\}}
w(\bar Y_i(u-),l)-a_{q,l}(s,u)
\right|^2
\\
=&\frac1N\operatorname{Var}\!\left(
 f'(x(s,\bar Y_1))\mathbf1_{\{\bar Y_1(s-)=q\}}
 w(\bar Y_1(u-),l)\right)
\leq\frac{L_f^2W_0^2}{N}.
\end{align*}
Combining these estimates with
\eqref{eq:feedback_disagreement_second_moment}, we obtain
\begin{align*}
\mathbf E|D_{q,l}^{(N)}(s,u)|^2
&\leq
\frac{8L_f^2W_0^2}{N^2}\mathbf E[(\sum_{i=1}^N
\mathbf1_{\{\tau_i^{(N)}\le s\}})^2]
+\frac{2L_f^2W_0^2}{N}
\leq\frac{C_T}{N},
\qquad 0\leq u\leq s\leq T.
\end{align*}
By the Cauchy--Schwarz inequality,
\begin{align}
&\mathbf E\left[
\left(\int_0^T\int_0^s
|D_{q,l}^{(N)}(s,u)|\,\dd u\,\dd s\right)^2
\right]
\leq\frac{T^2}{2}
\int_0^T\int_0^s
\mathbf E|D_{q,l}^{(N)}(s,u)|^2\,\dd u\,\dd s
\leq\frac{C_T}{N}.
\label{eq:C_empirical_integrated_bound}
\end{align}
By
\eqref{eq:C_empirical_integrated_bound} and
\propref{prop:X_V_bound}, we have
\begin{align*}
&\mathbf E\left[
\sup_{t\in[0,T]}
\left|\int_0^t\int_0^s
V_l^{(N)}(u)
\Bigg[
\frac1N\sum_{i=1}^N
f'(x(s,Y_i))
\mathbf1_{\{Y_i(s-)=q\}}
w(Y_i(u-),l)
-a_{q,l}(s,u)
\Bigg]
h'(s-u)\,\dd u\,\dd s\right|
\right]
\nonumber\\
\leq &\|h'\|_{[0,T]}
\left(\mathbf E\|V_l^{(N)}\|_{[0,T]}^2\right)^{1/2}
\left[
\mathbf E\left(
\int_0^T\int_0^s|D_{q,l}^{(N)}(s,u)|\,\dd u\,\dd s
\right)^2\right]^{1/2}
\leq\frac{C_T}{\sqrt N},
\end{align*}
This proves
\eqref{eq:C_remainder_convergence}.
\end{proof}

\begin{lemma}\label{lem:remainder_convergence}
Fix $T>0$ and $q\in\{1,\ldots,Q\}$. Under  \textup{\hypref{hypothesis:1}},
\textup{\ref{hypothesis:weights}} and  \textup{\ref{hypothesis:smooth_switching}}, together with the bounded
transition-rate condition of \textup{\defref{Definition1}},
the remainder $r_q^{(N)}$ defined in \eqref{eq:finite_volterra1}
satisfies
\begin{equation}\label{eq:Taylor_remainder_convergence}
\mathbf E\left[\sup_{t\in[0,T]}|r_q^{(N)}(t)|\right]
\xrightarrow[N\to\infty]{}0.
\end{equation}
\end{lemma}

\begin{proof}
By \eqref{eq:ctls6}, \eqref{eq:ctls101} and
\eqref{eq:finite_volterra1}, the fundamental theorem of calculus gives
\begin{align*}
r_q^{(N)}(t)
={}&\frac1N\sum_{i=1}^N\int_0^t
\mathbf1_{\{Y_i(s-)=q\}}
\left(\sum_{l=1}^Q X_{i,l}^{(N)}(s)\right)
\\[-1mm]
&\quad\times\int_0^1
\left[
f'\left(x(s,Y_i)+\frac{u}{\sqrt N}
\sum_{l=1}^Q X_{i,l}^{(N)}(s)\right)
-f'(x(s,Y_i))
\right] \,\dd u\,\dd s.
\end{align*}
By the Lipschitz continuity of $f'$,
\begin{align*}
|r_q^{(N)}(t)|
&\leq \frac{L'_{f}}{2\sqrt N}
\int_0^t\frac1N\sum_{i=1}^N
\left|\sum_{l=1}^Q X_{i,l}^{(N)}(s)\right|^2\,\dd s
\leq \frac{L'_{f}Q}{2\sqrt N}
\int_0^t\frac1N\sum_{i=1}^N\sum_{l=1}^Q
|X_{i,l}^{(N)}(s)|^2\,\dd s,
\end{align*}
where the last inequality follows from Cauchy--Schwarz.
Taking the supremum over $t\in[0,T]$, then expectations, and
using \eqref{eq:X_uniform_second_moment}, we obtain
\begin{align*}
\mathbf E\left[\sup_{t\in[0,T]}|r_q^{(N)}(t)|\right]
&\leq\frac{L'_{f}QT}{2\sqrt N}
\mathbf E\left[\sup_{s\in[0,T]}
\frac1N\sum_{i=1}^N\sum_{l=1}^Q
|X_{i,l}^{(N)}(s)|^2\right]
\leq\frac{C_T}{\sqrt N}\xrightarrow[N\to\infty]{}0.
\end{align*}
This proves \eqref{eq:Taylor_remainder_convergence}.
\end{proof}

\begin{lemma}\label{lem:J_remainder_convergence}
Fix $T>0$ and $q,l\in\{1,\ldots,Q\}$. Under
\textup{\hypref{hypothesis:1}},
\textup{\ref{hypothesis:weights}} and
\textup{\ref{hypothesis:smooth_switching}}, we have
\begin{align}\label{eq:J_remainder_convergence}
&\mathbf E\Bigg[
\sup_{t\in[0,T]}|\frac1N\sum_{i=1}^N
\sum_{0<u\leq t}
V_l^{(N)}(u-)\Delta w(Y_i(u),l)
\int_u^t
f'(x(s,Y_i))\mathbf1_{\{Y_i(s-)=q\}}h(s-u)\,\dd s
\nonumber\\
&\quad-
\int_0^t V_l^{(N)}(u)
\int_u^t h(s-u)\partial_u a_{q,l}(s,u)\,\dd s\,\dd u|
\Bigg]\xrightarrow[N\to\infty]{}0.
\end{align}
\end{lemma}


\begin{proof}

For $0\leq a<b\leq T$, the martingale isometry and the uniform
bound on $\frac1N\sum_{i=1}^N\mathbf E[\lambda_i^{(N)}(s)]$
in the proof of \lemref{intensity} give
\[
\mathbf E\left|
\overline M_l^{(N)}(b)-\overline M_l^{(N)}(a)
\right|^2
=\frac1N\sum_{i=1}^N\mathbf E\int_a^b
\lambda_{i,l}^{(N)}(s)\,\dd s
\leq C_T(b-a).
\]
For the drift, we use
$\mathbf E|\mathcal B_l^{(N)}(s)|^2
=\operatorname{Var}(\lambda_l(s,\bar Y_1))\leq C_T$.
Together with \eqref{eq:feedback_L2_condition},
\eqref{eq:X_uniform_second_moment} and
\eqref{eq:H_second_moment_bound}, this gives
\[
\int_0^T\mathbf E\left[
|\mathcal H_l^{(N)}(s)|^2+|\mathcal B_l^{(N)}(s)|^2
+|\mathcal D_l^{(N)}(s)|^2\right]\dd s\leq C_T.
\]
Combining these estimates with Cauchy--Schwarz applied to
the drift integral in \eqref{eq:ctls79}, we obtain
\begin{equation}\label{eq:J_increment_bound}
\mathbf E|V_l^{(N)}(b)-V_l^{(N)}(a)|^2
\leq C_T(b-a),\qquad 0\leq a<b\leq T.
\end{equation}
Let $m\geq1$ be an integer, $\delta=T/m$ and $t_k=k\delta$
for $k=0,\ldots,m$. For $s\in[0,T]$ and $0\leq k<m$, set
\[
A_{i,k}^{(N)}(s)
:=f'(x(s,Y_i))\mathbf1_{\{Y_i(s-)=q\}}
\sum_{t_k<u\leq t_{k+1}\wedge s}
h(s-u)\Delta w(Y_i(u),l),
\]
and define $\bar A_{i,k}(s)$ by replacing $Y_i$ with $\bar Y_i$.
On each block $(t_k,t_{k+1}]$, we replace $V_l^{(N)}(u-)$
by $V_l^{(N)}(t_k)$. Let $N_i$ count the class jumps of $Y_i$.
We bound the factors evaluated at $s$, along with $h$ and
$\Delta w$, before compensating $N_i$ so that the remaining
integrand is predictable. Using the intensity bound $\Gamma_0$
for $N_i$, Cauchy--Schwarz and \eqref{eq:J_increment_bound},
we obtain
\begin{align}
&\sup_{s\leq T}\mathbf E\Bigg|
\frac1N\sum_{i=1}^N f'(x(s,Y_i))\mathbf1_{\{Y_i(s-)=q\}}
\sum_{0<u\leq s}V_l^{(N)}(u-)h(s-u)\Delta w(Y_i(u),l)
\nonumber\\
&\hspace{30mm}
-\sum_{k=0}^{m-1}V_l^{(N)}(t_k)
\frac1N\sum_{i=1}^N A_{i,k}^{(N)}(s)\Bigg|
\nonumber\\
&\quad\leq\frac{C_T}{N}\sum_{i=1}^N\sum_{k=0}^{m-1}
\mathbf E\int_{(t_k,t_{k+1}]}
|V_l^{(N)}(u-)-V_l^{(N)}(t_k)|\,\dd N_i(u)
\nonumber\\
&\quad\leq C_T\sum_{k=0}^{m-1}\int_{t_k}^{t_{k+1}}
\sqrt{u-t_k}\,\dd u
\leq C_Tm^{-1/2}.
\label{eq:J_block_approx_2}
\end{align}
Here we extended the nonnegative integrals to the full blocks.
After compensation, we used $V_l^{(N)}(u-)=V_l^{(N)}(u)$
for Lebesgue-almost every $u$, almost surely.
We next compare the block coefficients. By construction,
$\widehat N_i(t):=\widetilde\pi_i((0,t]\times[0,(Q-1)\Gamma_0])$
bounds the number of jumps of either class process up to $t$.
On $\{\tau_i^{(N)}>T\}$ the coefficients coincide. Thus
\[
|A_{i,k}^{(N)}(s)-\bar A_{i,k}(s)|
\leq C_T\widehat N_i(T)\mathbf1_{\{\tau_i^{(N)}\leq T\}}.
\]
The Poisson fourth-moment bound gives
$\mathbf E[(\sum_{i=1}^N\widehat N_i(T)^2)^2]
\leq N\sum_{i=1}^N\mathbf E[\widehat N_i(T)^4]\leq C_TN^2$.
By two applications of Cauchy--Schwarz and
\eqref{eq:feedback_disagreement_second_moment},
\begin{align*}
&\mathbf E\left|
\frac1N\sum_{i=1}^N
\bigl(A_{i,k}^{(N)}(s)-\bar A_{i,k}(s)\bigr)
\right|^2\leq\frac{C_T}{N^2}\mathbf E\left[
\left(\sum_{i=1}^N\mathbf1_{\{\tau_i^{(N)}\leq T\}}\right)
\left(\sum_{i=1}^N\widehat N_i(T)^2\right)\right]
\leq\frac{C_T}{\sqrt N}.
\end{align*}
For fixed $k,s$, the $\bar A_{i,k}(s)$ are i.i.d.\ and satisfy
$|\bar A_{i,k}(s)|\leq C_T(\widehat N_i(t_{k+1})-\widehat N_i(t_k))$.
The Poisson increment has second moment at most $C_T\delta$, so
\[
\mathbf E\left|
\frac1N\sum_{i=1}^N\bar A_{i,k}(s)-\mathbf E[\bar A_{1,k}(s)]
\right|^2
=\frac1N\operatorname{Var}(\bar A_{1,k}(s))
\leq\frac{C_T\delta}{N}.
\]
The two errors are therefore bounded in $L^2(\mathbf P)$ by
$C_TN^{-1/4}$ and $C_T\sqrt{\delta/N}$, respectively.
Applying Cauchy--Schwarz on each block and using
\eqref{eq:V_uniform_second_moment} gives
\begin{equation}\label{eq:J_block_empirical_error}
\sup_{s\leq T}\mathbf E\left|
\sum_{k=0}^{m-1}V_l^{(N)}(t_k)
\left[\frac1N\sum_{i=1}^N A_{i,k}^{(N)}(s)
-\mathbf E[\bar A_{1,k}(s)]\right]\right|
\leq C_T\left(mN^{-1/4}+\sqrt{\frac mN}\right).
\end{equation}
No independence between $V_l^{(N)}(t_k)$ and the coefficients
is needed.
It remains to identify the block means. Fix $s\in(0,T]$.
Since $\bar Y_1$ has no jumps at deterministic times,
\eqref{eq:ctls156} gives, for $0\leq a<b\leq s$,
\[
a_{q,l}(s,b)-a_{q,l}(s,a)
=\mathbf E\left[
f'(x(s,\bar Y_1))\mathbf1_{\{\bar Y_1(s-)=q\}}
\sum_{a<u\leq b}\Delta w(\bar Y_1(u),l)\right].
\]
By the Lipschitz bound preceding \eqref{eq:a_derivative_bound},
$a_{q,l}(s,\cdot)$ is absolutely continuous. Its derivative
admits a jointly measurable version satisfying
\begin{equation}\label{eq:J_derivative_bound}
|\partial_u a_{q,l}(s,u)|\leq2L_fW_0\Gamma_0
\qquad\text{for almost every }u\in(0,s).
\end{equation}
The expected weighted jump measure thus agrees with
$\partial_u a_{q,l}(s,u)\,\dd u$ on half-open intervals.
Both are finite signed measures, so they agree on all Borel
subsets of $(0,s]$. Integrating $h(s-u)$ over each block gives
\[
\mathbf E[\bar A_{1,k}(s)]
=\int_{(t_k,t_{k+1}]\cap(0,s]}
h(s-u)\partial_u a_{q,l}(s,u)\,\dd u.
\]
By \eqref{eq:J_increment_bound}, \eqref{eq:J_derivative_bound}
and Cauchy--Schwarz,
\begin{align*}
&\sup_{s\leq T}\mathbf E\left|
\sum_{k=0}^{m-1}V_l^{(N)}(t_k)\mathbf E[\bar A_{1,k}(s)]
-\int_0^s V_l^{(N)}(u)h(s-u)\partial_u a_{q,l}(s,u)\,\dd u
\right|\\
&\quad\leq C_T\sum_{k=0}^{m-1}\int_{t_k}^{t_{k+1}}
\sqrt{u-t_k}\,\dd u\leq C_Tm^{-1/2}.
\end{align*}
Interchanging the finite jump sum and the time integral in
\eqref{eq:J_remainder_convergence} and applying Fubini's theorem
to the second term, we express the difference as an integral
over $[0,t]$. Its supremum in absolute value is bounded by the
integral of the absolute error over $[0,T]$.
Taking expectations and using \eqref{eq:J_block_approx_2},
\eqref{eq:J_block_empirical_error} and the preceding estimate
gives the upper bound
\[
C_T\left(m^{-1/2}+mN^{-1/4}+\sqrt{\frac mN}\right).
\]
Taking $m=\lceil N^{1/6}\rceil$ makes this bound tend to zero
as $N\to\infty$.
\hfill $\square$
\end{proof}


\begin{proposition}\label{prop:martingale_clt}
Assume  \textup{\hypref{hypothesis:1}},
\textup{\ref{hypothesis:weights}} and  \textup{\ref{hypothesis:smooth_switching}}, together with the bounded
transition-rate condition of \textup{\defref{Definition1}}.
Let $\overline M^{(N)}=(\overline M_1^{(N)},\ldots,
\overline M_Q^{(N)})$ be the martingale part in
\eqref{eq:ctls79}. Then, for every $T>0$,
\[
\overline M^{(N)}\Longrightarrow\mathcal W
\qquad\text{in }D([0,T],\mathbb R^Q),
\]
where $\mathcal W=(\mathcal W_1,\ldots,\mathcal W_Q)$ is the
continuous centred Gaussian martingale given by
\[
\mathcal W_q(t)=\int_0^t\sqrt{m_q(s)}\,\dd W_q(s),
\qquad q=1,\ldots,Q,
\]
and $W_1,\ldots,W_Q$ are independent standard Brownian motions.
\end{proposition}


\begin{proof}
We apply the multidimensional martingale central limit theorem
\cite[Chapter~7, Theorem~1.4]{ethier1986markov}.
Since the compensators are continuous,
\begin{equation}\label{eq:martingale_jump_convergence}
\mathbf E\left[
\sup_{t\leq T}\|\Delta\overline M^{(N)}(t)\|
\right]
\leq\frac1{\sqrt N}
\xrightarrow[N\to\infty]{}0.
\end{equation}
For $q,r\in\{1,\ldots,Q\}$, the absence of simultaneous
jumps gives
\begin{align*}
[\overline M_q^{(N)},\overline M_r^{(N)}]_t
&=\mathbf1_{\{q=r\}}\frac1N
\sum_{i=1}^N Z_{i,q}^{(N)}(t),\\
\langle\overline M_q^{(N)},\overline M_r^{(N)}\rangle_t
&=\mathbf1_{\{q=r\}}\frac1N\sum_{i=1}^N
\int_0^t\lambda_{i,q}^{(N)}(s)\,\dd s.
\end{align*}
By the definition of $\overline M_q^{(N)}$,
\[
\langle\overline M_q^{(N)}\rangle_t
=\frac1N\sum_{i=1}^N Z_{i,q}^{(N)}(t)
-\frac1{\sqrt N}\overline M_q^{(N)}(t).
\]
By \eqref{56},
\eqref{eq:M_uniform_second_moment} and Cauchy--Schwarz,
we obtain
\begin{align*}
&\mathbf E\left[
\sup_{t\leq T}\left|
\langle\overline M_q^{(N)}\rangle_t
-\int_0^t m_q(s)\,\dd s
\right|\right]\\
&\quad\leq
\mathbf E\left[
\sup_{t\leq T}\left|
\frac1N\sum_{i=1}^N Z_{i,q}^{(N)}(t)
-\int_0^t m_q(s)\,\dd s
\right|\right]
+\frac{C_T}{\sqrt N}
\xrightarrow[N\to\infty]{}0.
\end{align*}
Thus both the quadratic and predictable covariation
matrices converge uniformly on $[0,T]$ in probability to
\[
\left(
\mathbf1_{\{q=r\}}\int_0^t m_q(s)\,\dd s
\right)_{1\leq q,r\leq Q}.
\]
Together with \eqref{eq:martingale_jump_convergence},
this yields
\[
\overline M^{(N)}
\underset{N\to\infty}{\Longrightarrow}
\mathcal W
\qquad\text{in }D([0,T],\mathbb R^Q).
\]
The deterministic diagonal limiting covariation gives
the stated representation of $\mathcal W$ in terms of
independent standard Brownian motions.
\hfill $\square$
\end{proof}


\begin{lemma}\label{lem:integrated_B_clt}
Fix $T>0$. Assume \textup{\hypref{hypothesis:1}} and
\textup{\ref{hypothesis:weights}}, together with the bounded
transition-rate condition of \textup{\defref{Definition1}}.
Let $\mathcal B^{(N)}$ be defined in
\eqref{eq:class_feedback_split} using the independent limiting
class processes $(\bar Y_i)_{i\geq1}$. Then, as $N\to\infty$,
\[
\left(
\int_0^\cdot\mathcal B_1^{(N)}(s)\,\dd s,
\ldots,
\int_0^\cdot\mathcal B_Q^{(N)}(s)\,\dd s
\right)^\intercal
\Longrightarrow\mathcal G
\]
in $C([0,T],\mathbb R^Q)$, where
$\mathcal G=(\mathcal G_1,\ldots,\mathcal G_Q)^\intercal$
is a centred continuous Gaussian process with covariance
\begin{align}
\operatorname{Cov}(\mathcal G_q(t),\mathcal G_l(v))
={}&\int_0^t\int_0^v
\mathbf E\Big[
\bigl(\lambda_q(s,\bar Y_1)-m_q(s)\bigr)
\bigl(\lambda_l(r,\bar Y_1)-m_l(r)\bigr)
\Big] \,\dd r\,\dd s,
\label{eq:integrated_B_covariance}
\end{align}
for $q,l\in\{1,\ldots,Q\}$ and $t,v\in[0,T]$.
\end{lemma}

\begin{proof}
By \eqref{eq:class_feedback_split},
\begin{equation}\label{eq:integrated_B_empirical}
\int_0^t\mathcal B_q^{(N)}(s)\,\dd s
=\frac1{\sqrt N}\sum_{i=1}^N
\int_0^t\bigl(\lambda_q(s,\bar Y_i)-m_q(s)\bigr)\,\dd s.
\end{equation}
For $i\geq1$ and $q\in\{1,\ldots,Q\}$, set
\begin{align*}
\xi_{i,q}(t):=
\int_0^t\bigl(\lambda_q(s,\bar Y_i)-m_q(s)\bigr)\,\dd s,
\qquad t\in[0,T].
\end{align*}
Since $(\bar Y_i)_{i\geq1}$ are independent and identically
distributed and $\lambda_q(s,\bar Y_i)$ depends only on
$\bar Y_i$ and deterministic limiting quantities, the vectors
$\xi_i=(\xi_{i,1},\ldots,\xi_{i,Q})^\intercal$ are i.i.d.
random elements of $C([0,T],\mathbb R^Q)$. Moreover,
$m_q(s)=\mathbf E[\lambda_q(s,\bar Y_1)]$, so that
$\mathbf E[\xi_{i,q}(t)]=0$. Boundedness of $\lambda$ on
$[0,T]\times\mathcal Y$ ensures square integrability.
Fix $k\geq1$ and $t_1,\ldots,t_k\in[0,T]$.
By \eqref{eq:integrated_B_empirical}, the vector of values
at these times is a normalized sum of i.i.d. centred
vectors. The multivariate central limit theorem thus gives
convergence of the finite-dimensional distributions to centred
Gaussian distributions. Their covariance is, by Fubini's theorem,
\begin{align*}
\mathbf E[\xi_{1,q}(t)\xi_{1,l}(v)]
={}&\int_0^t\int_0^v
\mathbf E\Big[
\bigl(\lambda_q(s,\bar Y_1)-m_q(s)\bigr)
\bigl(\lambda_l(r,\bar Y_1)-m_l(r)\bigr)
\Big] \,\dd r\,\dd s,
\end{align*}
which is \eqref{eq:integrated_B_covariance}.
It remains to establish tightness in $C([0,T],\mathbb R^Q)$.
For $0\leq a<b\leq T$, independence and centring imply
\begin{align*}
\mathbf E\left|
\int_a^b\mathcal B_q^{(N)}(s)\,\dd s
\right|^2
=
\mathbf E\left|
\int_a^b\bigl(\lambda_q(s,\bar Y_1)-m_q(s)\bigr)
\,\dd s\right|^2.
\end{align*}
The Cauchy--Schwarz inequality and the boundedness of
$\lambda$ yield
\begin{align*}
\mathbf E\left|
\int_a^b\mathcal B_q^{(N)}(s)\,\dd s
\right|^2
\leq (b-a)\int_a^b
\mathbf E\left|
\lambda_q(s,\bar Y_1)-m_q(s)
\right|^2\,\dd s
\leq
4\|\lambda\|_{[0,T]\times\mathcal Y}^2(b-a)^2.
\end{align*}
Consequently,
\begin{align*}
\mathbf E\left\|
\int_a^b\mathcal B^{(N)}(s)\,\dd s
\right\|^2
\leq
4Q\|\lambda\|_{[0,T]\times\mathcal Y}^2(b-a)^2,
\end{align*}
uniformly in $N$. Since the integrated processes have
continuous paths and vanish at zero, the standard moment
criterion yields tightness in $C([0,T],\mathbb R^Q)$.
Together with the finite-dimensional convergence, this proves
the assertion.\hfill $\square$
\end{proof}




\begin{lemma}\label{lem:backward_value_decomposition}
Fix $T>0$, $t\in(0,T]$, $i\in\{1,\ldots,N\}$
and $q\in\{1,\ldots,Q\}$.
In the setting of \textup{\defref{Definition1}},
assume \textup{\hypref{hypothesis:1}},
\textup{\ref{hypothesis:weights}} and
\textup{\ref{hypothesis:smooth_switching}}.
Consider either of the pairs
\[
(Y,x)=(Y_i,\lambda_i^{(N)})
\quad\text{or}\quad
(Y,x)=(\bar Y_i,\lambda(\cdot,\bar Y_i)),
\]
where $x$ denotes the corresponding event intensity.
Let $y^{[0,s)}$ denote the pre-jump history of $Y$
as in \textup{\defref{Definition5}}, and let
$N_{pr}^Y$ count its transitions from class $p$
to class $r$.
Then
\begin{align}
\label{eq:backward_value_decomposition}
&\int_0^t\lambda_q(u,Y)\,du
-\mathcal U_{q,t}(\varnothing,Y(0))
\nonumber\\
={}&M_{q,t}^Y(t)
+\int_0^t\sum_{r\ne Y(s-)}
\Big[
\gamma_{Y(s-),r}(x(s))
-\gamma_{Y(s-),r}(\lambda(s,Y))
\Big]
\times
\Delta_{Y(s-),r}\mathcal U_{q,t}
(y^{[0,s)})\,ds,
\end{align}
where, for $0\le v\le t$,
\[
\begin{aligned}
M_{q,t}^Y(v)
:={}&
\sum_{p=1}^Q\sum_{r\ne p}
\int_{(0,v]}
\mathbf1_{\{Y(s-)=p\}}
\Delta_{pr}\mathcal U_{q,t}
(y^{[0,s)})
\times
\Big[
dN_{pr}^Y(s)
-\gamma_{pr}(x(s))\,ds
\Big].
\end{aligned}
\]
For each fixed $t$,
$(M_{q,t}^Y(v))_{0\le v\le t}$
is a square-integrable martingale.
\end{lemma}




\begin{proof}

Fix $0\leq a<t$, a prescribed history $y^{[0,a)}$
and a class $p$ at time $a$.
For $v\in(a,t]$, let $y^{[0,v)}$ denote its deterministic
extension obtained by keeping class $p$ on $[a,v)$.
Let $\tau_a$ be the first transition time of the
reference continuation $Y^{p,[0,a)}$ after $a$.

For $a<b\le t$, conditioning on the first
transition time and its destination and using
the strong Markov property of the driving
Poisson random measure at $b\wedge\tau_a$,
we obtain
\begin{align}
\mathcal U_{q,t}(y^{[0,a)},p)
={}&
\mathbf P(\tau_a>b)
\mathcal U_{q,t}(y^{[0,b)},p)
+
\sum_{r\ne p}\int_a^b
\mathcal U_{q,t}(y^{[0,u)},r)
\,\mathbf P\bigl(
\tau_a\in\dd u,\,
Y^{p,[0,a)}(\tau_a)=r
\bigr).
\label{u11}
\end{align}
Before the first transition, the reference continuation
remains in class $p$. Since the transition intervals
are disjoint and $|I_{pk}(x)|=\gamma_{pk}(x)$,
the corresponding Poisson region on $(a,u]$ has
intensity measure
\[
\int_a^u\int_0^\infty
\sum_{k\ne p}
\mathbf1_{\{
\theta\in I_{pk}(\lambda(v,y^{[0,v)}))
\}}
\,\dd\theta\,\dd v
=
\int_a^u\sum_{k\ne p}
\gamma_{pk}\bigl(\lambda(v,y^{[0,v)})\bigr)\,\dd v.
\]
The event $\{\tau_a>u\}$ occurs if and only if
this region contains no Poisson points.
The Poisson void probability formula therefore yields
\begin{equation}\label{u12}
\mathbf P(\tau_a>u)
=
\exp\left(
-\int_a^u\sum_{k\ne p}
\gamma_{pk}\bigl(\lambda(v,y^{[0,v)})\bigr)\,\dd v
\right).
\end{equation}
The joint distribution of the first transition time
and its destination is given by
\begin{equation}\label{u13}
\mathbf P\bigl(
\tau_a\in\dd u,\,
Y^{p,[0,a)}(\tau_a)=r
\bigr)
=
\mathbf P(\tau_a>u)
\gamma_{pr}\bigl(\lambda(u,y^{[0,u)})\bigr)\,\dd u.
\end{equation}
Substituting \eqref{u13} into \eqref{u11}, we obtain
\begin{align}
\mathcal U_{q,t}(y^{[0,a)},p)
={}&
\mathbf P(\tau_a>b)
\mathcal U_{q,t}(y^{[0,b)},p)
\nonumber\\
&+
\sum_{r\ne p}\int_a^b
\mathbf P(\tau_a>u)
\gamma_{pr}\bigl(\lambda(u,y^{[0,u)})\bigr)
\mathcal U_{q,t}(y^{[0,u)},r)\,\dd u.
\label{eq:backward_first_jump}
\end{align}
By \thmref{the:uniqueness},
\[
\left|\mathcal U_{q,t}(y^{[0,v)},z)\right|
\leq t\|\lambda\|_{[0,T]\times\mathcal Y}<\infty.
\]
Together with the boundedness of the transition rates,
this implies that the integral in
\eqref{eq:backward_first_jump} is absolutely continuous
in $b$. Since the survival probability in \eqref{u12}
is strictly positive and absolutely continuous,
the map
$
b\mapsto\mathcal U_{q,t}(y^{[0,b)},p)
$
is absolutely continuous on $[a,t]$.
Differentiating \eqref{eq:backward_first_jump} with
respect to $b$ and using \eqref{u12}, we obtain,
for almost every $b\in(a,t)$,
\begin{equation}\label{eq:backward_derivative}
\frac{\dd}{\dd b}
\mathcal U_{q,t}(y^{[0,b)},p)
=
-\sum_{r\ne p}
\gamma_{pr}\bigl(\lambda(b,y^{[0,b)})\bigr)
\Delta_{pr}\mathcal U_{q,t}(y^{[0,b)}).
\end{equation}
The bounded transition rates ensure that $Y$ has
finitely many jumps on $[0,t]$ almost surely.
On each interval between successive jumps,
\eqref{eq:backward_derivative} applies with $p=Y(s-)$.
At a transition from $p$ to $r$ at time $s$,
absolute continuity along the preceding constant-class
extension gives
\[
\lim_{v\uparrow s}
\mathcal U_{q,t}(y^{[0,v)},p)
=
\mathcal U_{q,t}(y^{[0,s)},p).
\]
Thus the jump of the backward value at $s$ is
$\Delta_{pr}\mathcal U_{q,t}(y^{[0,s)})$.
Integrating \eqref{eq:backward_derivative} between
successive jumps and summing the jump contributions
yields
\begin{align}
&\mathcal U_{q,t}(y^{[0,t)},Y(t))
-\mathcal U_{q,t}(\varnothing,Y(0))
\nonumber\\
={}&
\sum_{\substack{0<s\leq t\\Y(s)\ne Y(s-)}}
\Delta_{Y(s-),Y(s)}
\mathcal U_{q,t}(y^{[0,s)})
-
\int_0^t
\sum_{r\ne Y(s-)}
\gamma_{Y(s-),r}\bigl(\lambda(s,Y)\bigr)
\Delta_{Y(s-),r}
\mathcal U_{q,t}(y^{[0,s)})\,\dd s.
\label{eq:backward_pathwise}
\end{align}
By \defref{Definition5} and non-anticipativity,
\[
\mathcal U_{q,t}(y^{[0,t)},Y(t))
=
\int_0^t\lambda_q(u,Y)\,\dd u.
\]
Substituting this identity into
\eqref{eq:backward_pathwise} and expressing the jump
sum in terms of the counting processes $N_{pr}^Y$,
we obtain
\begin{align}
&\int_0^t\lambda_q(u,Y)\,\dd u
-\mathcal U_{q,t}(\varnothing,Y(0))
\nonumber\\
={}&
\sum_{p=1}^Q\sum_{r\ne p}
\int_{(0,t]}
\mathbf1_{\{Y(s-)=p\}}
\Delta_{pr}\mathcal U_{q,t}(y^{[0,s)})
\Big[
\dd N_{pr}^Y(s)
-\gamma_{pr}\bigl(\lambda(s,Y)\bigr)\,\dd s
\Big].
\label{eq:backward_deterministic_identity}
\end{align}
For $p\ne r$, the predictable intensity of
$N_{pr}^Y$ is
$\mathbf1_{\{Y(s-)=p\}}\gamma_{pr}(x(s))$.
Compensating $N_{pr}^Y$ in
\eqref{eq:backward_deterministic_identity}
and collecting the drift terms gives
\eqref{eq:backward_value_decomposition}.

It remains to verify the martingale property.
By the boundedness of the transition rates,
the reference continuation is constructed
recursively from the finitely many Poisson atoms
in $(0,T]\times[0,(Q-1)\Gamma_0]$.
Each update is measurable in the prescribed
history, the continuation time and the Poisson
atoms. Taking expectation over the future
increments therefore yields a jointly measurable
backward value functional.

For $s>0$, the pre-jump history is determined
by $Y(0)$ and the transition times and destinations
strictly before $s$. This record is adapted
and left-continuous in $s$, and hence predictable.
Consequently, the integrands defining
$M_{q,t}^Y$ are predictable.

Moreover,
\[
\left|
\Delta_{pr}\mathcal U_{q,t}(y^{[0,s)})
\right|
\leq
2t\|\lambda\|_{[0,T]\times\mathcal Y}.
\]
Since distinct transition counting processes
have no simultaneous jumps, the martingale
isometry and the bound on the total transition
rate give, for $0\le v\le t$,
\begin{align*}
\mathbf E\bigl[|M_{q,t}^Y(v)|^2\bigr]
&=
\mathbf E\left[
\int_0^v
\sum_{p=1}^Q\sum_{r\ne p}
\mathbf1_{\{Y(s-)=p\}}
\left|
\Delta_{pr}\mathcal U_{q,t}(y^{[0,s)})
\right|^2
\gamma_{pr}(x(s))\,\dd s
\right]\\
&\leq
4t^2\|\lambda\|_{[0,T]\times\mathcal Y}^2
\Gamma_0v
<\infty.
\end{align*}
Hence, for each fixed $t$,
$(M_{q,t}^Y(v))_{0\le v\le t}$
is a square-integrable
$(\mathcal F_v)$-martingale.
\hfill $\square$
\end{proof}

\begin{proposition}
\label{the:class_switching_response}
Fix $T>0$. Under \textup{\hypref{hypothesis:1},
\ref{hypothesis:weights}}, and
\textup{\ref{hypothesis:smooth_switching}}.
For
$0\le u\le s\le t\le T$,
define
\begin{align}
\mathcal R^{(N)}_q(t):
={}&
\sum_{l=1}^Q
\int_0^t\int_0^s
V_l^{(N)}(u)
\Big[
h'(s-u)\mathscr A_{q,l}(t,s,u)
-h(s-u)\partial_u
\mathscr A_{q,l}(t,s,u)
\Big]
\,\dd u\,\dd s.
\label{eq:class_switching_response_operator}
\end{align}
Then, for every $T>0$,
\begin{equation}
\max_{1\le q\le Q}
\sup_{0\le t\le T}
\left|
\int_0^t \mathcal{D}_q^{(N)}(s)\,\dd s
-
\mathcal R^{(N)}_q(t)
\right|
\xrightarrow[N\to\infty]{\mathbf P}0.
\label{eq:asymptotic_switching_response}
\end{equation}
\end{proposition}



\begin{proof}
Fix $q\in\{1,\ldots,Q\}$.
Applying \lemref{lem:backward_value_decomposition} to
$Y_i$ and $\bar Y_i$, the initial backward values cancel
because $Y_i(0)=\bar Y_i(0)$, and the drift correction
vanishes for $\bar Y_i$.
Thus, by \eqref{eq:ctls178}, for each fixed $t\in[0,T]$,
\begin{align}
&\int_0^t\mathcal D_q^{(N)}(s)\,\dd s
\nonumber\\
={}&\mathcal M_{q,t}^{(N)}
+\frac1{\sqrt N}\sum_{i=1}^N\int_0^t
\sum_{r\ne Y_i(s-)}
\Big[
\gamma_{Y_i(s-),r}(\lambda_i^{(N)}(s))
-\gamma_{Y_i(s-),r}(\lambda(s,Y_i))
\Big]
\nonumber\\
&\qquad\times
\Delta_{Y_i(s-),r}
\mathcal U_{q,t}(y_i^{[0,s)})\,\dd s,
\label{eq:sw_exact_decomposition}
\end{align}
where
\[
\mathcal M_{q,t}^{(N)}
:=
\frac1{\sqrt N}\sum_{i=1}^N
\left(
M_{q,t}^{Y_i}(t)-M_{q,t}^{\bar Y_i}(t)
\right).
\]

For each $i$, the two martingales are driven by the
same compensated Poisson random measure.
For $s\leq\tau_i^{(N)}$, the pre-jump histories coincide,
so the integrands differ only on the symmetric differences
of the corresponding transition intervals.
By the Lipschitz continuity of $\gamma_{pr}$ and the
boundedness of the backward-value increments, the integral
of their squared difference with respect to $\dd\theta$
is bounded by
$
C_T|\lambda_i^{(N)}(s)-\lambda(s,Y_i)|.
$
For $s>\tau_i^{(N)}$, the bounded transition rates give
a uniform bound $C_T$.
The compensated Poisson isometry and orthogonality across
particles therefore yield
\begin{align}
\sup_{t\leq T}\mathbf E|\mathcal M_{q,t}^{(N)}|^2
\leq{}&
C_T\Bigg[
\frac1N\sum_{i=1}^N
\mathbf E\int_0^T
|\lambda_i^{(N)}(s)-\lambda(s,Y_i)|\,\dd s
\nonumber\\
&\qquad+
\frac1N\sum_{i=1}^N
\mathbf P(\tau_i^{(N)}\leq T)
\Bigg]
\leq C_TN^{-1/2},
\label{eq:sw_martingale_isometry}
\end{align}
where the last inequality follows from
\eqref{eq:ctls6}, the Lipschitz continuity of $f$,
\eqref{eq:feedback_disagreement_second_moment} and \eqref{eq:X_uniform_second_moment}
.
We next linearise the drift term in
\eqref{eq:sw_exact_decomposition}.
Since $f'$ and $\gamma'_{pr}$ are bounded and Lipschitz,
a first-order Taylor expansion of $\gamma_{pr}\circ f$
at $x(s,Y_i)$ gives
\begin{align*}
&\gamma_{pr}(\lambda_i^{(N)}(s))
-\gamma_{pr}(\lambda(s,Y_i))
=
\frac1{\sqrt N}
\gamma'_{pr}(\lambda(s,Y_i))
f'(x(s,Y_i))
\sum_{l=1}^Q X_{i,l}^{(N)}(s)
+r_{i,pr}^{(N)}(s),
\end{align*}
with
\[
|r_{i,pr}^{(N)}(s)|
\leq
\frac{C_T}{N}
\left(\sum_{l=1}^Q|X_{i,l}^{(N)}(s)|\right)^2.
\]
Define
\[
\mathscr C_{q,t}(s,y)
:=
f'(x(s,y))
\sum_{r\ne y(s-)}
\gamma'_{y(s-),r}(\lambda(s,y))
\Delta_{y(s-),r}
\mathcal U_{q,t}(y^{[0,s)}).
\]
By \eqref{eq:switching_response_coefficient},
\begin{equation}\label{eq:sw_A_identity}
\mathscr A_{q,l}(t,s,u)
=
\mathbf E\left[
\mathscr C_{q,t}(s,\bar Y_1)
w(\bar Y_1(u-),l)
\right].
\end{equation}
The bound
$
|\Delta_{pr}\mathcal U_{q,t}(y^{[0,s)})|
\leq
2\|\lambda\|_{[0,T]\times\mathcal Y}(t-s)
$
implies that $|\mathscr C_{q,t}(s,y)|\leq C_T$.
As in the proof of \lemref{lem:remainder_convergence},
the integrated Taylor remainder is bounded in $L^1$,
uniformly in $t\leq T$, by
\[
\frac{C_T}{\sqrt N}
\int_0^T
\frac1N\sum_{i=1}^N\sum_{l=1}^Q
\mathbf E|X_{i,l}^{(N)}(s)|^2\,\dd s
\leq\frac{C_T}{\sqrt N},
\]
by \eqref{eq:X_uniform_second_moment}.
Substituting the expansion into
\eqref{eq:sw_exact_decomposition} and using
\eqref{eq:sw_martingale_isometry} and Cauchy--Schwarz,
we obtain
\begin{align}
&\sup_{t\leq T}\mathbf E\Bigg|
\int_0^t\mathcal D_q^{(N)}(s)\,\dd s
-
\sum_{l=1}^Q\int_0^t
\frac1N\sum_{i=1}^N
\mathscr C_{q,t}(s,Y_i)
X_{i,l}^{(N)}(s)\,\dd s
\Bigg|
\leq C_TN^{-1/4}.
\label{eq:sw_linear_approximation}
\end{align}
By the integration-by-parts identity \eqref{eq:ctls10},
the linear term in \eqref{eq:sw_linear_approximation}
admits the decomposition
\begin{align}
&\frac1N\sum_{i=1}^N\int_0^t
\mathscr C_{q,t}(s,Y_i)
\sum_{l=1}^Q X_{i,l}^{(N)}(s)\,\dd s
\nonumber\\
={}&
\sum_{l=1}^Q\int_0^t\int_0^s
V_l^{(N)}(u)h'(s-u)
\left[
\frac1N\sum_{i=1}^N
\mathscr C_{q,t}(s,Y_i)
w(Y_i(u-),l)
\right]\dd u\,\dd s
\nonumber\\
&-
\sum_{l=1}^Q\int_0^t
\frac1N\sum_{i=1}^N
\mathscr C_{q,t}(s,Y_i)
\sum_{0<u\leq s}
V_l^{(N)}(u-)h(s-u)
\Delta w(Y_i(u),l)\,\dd s.
\label{500}
\end{align}
For the first term, we replace $Y_i$ by $\bar Y_i$
in the empirical coefficients and then use the
independence of the limiting class processes.
By the boundedness of $\mathscr C_{q,t}$ and $w$,
\eqref{eq:feedback_disagreement_second_moment}
and \eqref{eq:sw_A_identity},
\begin{align*}
\mathbf E\left|
\frac1N\sum_{i=1}^N
\mathscr C_{q,t}(s,Y_i)w(Y_i(u-),l)
-\mathscr A_{q,l}(t,s,u)
\right|^2
&\leq
\frac{C_T}{N^2}
\mathbf E\left[
\left(
\sum_{i=1}^N
\mathbf1_{\{\tau_i^{(N)}\leq T\}}
\right)^2
\right]
+\frac{C_T}{N}\\
&\leq\frac{C_T}{N}.
\end{align*}
Consequently, Fubini's theorem, Cauchy--Schwarz
and \eqref{eq:V_uniform_second_moment} give
\begin{align}
&\sup_{t\leq T}\mathbf E\Bigg|
\sum_{l=1}^Q\int_0^t\int_0^s
V_l^{(N)}(u)h'(s-u)
\nonumber\\
&\qquad\times
\left[
\frac1N\sum_{i=1}^N
\mathscr C_{q,t}(s,Y_i)w(Y_i(u-),l)
-\mathscr A_{q,l}(t,s,u)
\right]\dd u\,\dd s
\Bigg|
\leq\frac{C_T}{\sqrt N}.
\label{eq:sw_continuous_term}
\end{align}

For the class-jump term in \eqref{500},
we apply the time discretisation argument
in the proof of \lemref{lem:J_remainder_convergence}, replacing
$f'(x(s,Y_i))\mathbf1_{\{Y_i(s-)=q\}}$
by $C_{q,t}(s,Y_i)$.
The latter is uniformly bounded and agrees
with $C_{q,t}(s,\bar Y_i)$ whenever the coupled
histories coincide on $[0,s)$.
As in \lemref{lem:J_remainder_convergence}, we bound this factor before
compensating the class-jump counting process,
so that the remaining integrand is predictable.
For $0\leq a<b\leq s\leq t\leq T$,
\eqref{eq:sw_A_identity} gives
\begin{align*}
&\mathscr A_{q,l}(t,s,b)-\mathscr A_{q,l}(t,s,a)=
\mathbf E\left[
\mathscr C_{q,t}(s,\bar Y_1)
\sum_{a<u\leq b}\Delta w(\bar Y_1(u),l)
\right].
\end{align*}
By the bounded transition rates,
$
|\mathscr A_{q,l}(t,s,b)-\mathscr A_{q,l}(t,s,a)|
\leq C_T(b-a).
$
Thus $\mathscr A_{q,l}(t,s,\cdot)$ is absolutely
continuous. Identifying the corresponding finite
signed measures as in
\lemref{lem:J_remainder_convergence}, we obtain
\begin{align*}
&\mathbf E\left[
\mathscr C_{q,t}(s,\bar Y_1)
\sum_{a<u\leq b}h(s-u)\Delta w(\bar Y_1(u),l)
\right]=
\int_a^b h(s-u)
\partial_u\mathscr A_{q,l}(t,s,u)\,\dd u.
\end{align*}
The estimates \eqref{eq:J_increment_bound},
\eqref{eq:feedback_disagreement_second_moment}
and \eqref{eq:V_uniform_second_moment} therefore
yield, with $m=\lceil N^{1/6}\rceil$,
\begin{align}
&\sup_{0\leq s\leq t\leq T}
\mathbf E\Bigg|
\frac1N\sum_{i=1}^N
\mathscr C_{q,t}(s,Y_i)
\sum_{0<u\leq s}
V_l^{(N)}(u-)h(s-u)\Delta w(Y_i(u),l)
\nonumber\\
&\qquad-
\int_0^s V_l^{(N)}(u)h(s-u)
\partial_u\mathscr A_{q,l}(t,s,u)\,\dd u
\Bigg|
\nonumber\\
&\quad\leq
C_T\left(
m^{-1/2}+mN^{-1/4}+\sqrt{\frac mN}
\right)
\leq C_TN^{-1/12}.
\label{501}
\end{align}
Combining \eqref{eq:sw_linear_approximation},
\eqref{500}, \eqref{eq:sw_continuous_term}
and \eqref{501}, and recalling
\eqref{eq:class_switching_response_operator},
we obtain
\begin{equation}\label{eq:sw_fixed_terminal_L1}
\sup_{0\leq t\leq T}\mathbf E\left|
\int_0^t\mathcal D_q^{(N)}(s)\,\dd s
-\mathcal R_q^{(N)}(t)
\right|
\leq C_TN^{-1/12}.
\end{equation}
To establish uniform convergence in time, we estimate
the increments of $\mathcal R_q^{(N)}$.
By the definition of the backward value functional
and the boundedness of $\lambda$, for $s\leq t\wedge t'$,
\[
\left|
\Delta_{pr}\mathcal U_{q,t}(y^{[0,s)})
-\Delta_{pr}\mathcal U_{q,t'}(y^{[0,s)})
\right|
\leq C_T|t-t'|.
\]
It follows that
\[
|\mathscr C_{q,t}(s,y)-\mathscr C_{q,t'}(s,y)|
\leq C_T|t-t'|.
\]
Applying the preceding bounded-rate argument to
$\mathscr C_{q,t}-\mathscr C_{q,t'}$ gives
\begin{align*}
&|\mathscr A_{q,l}(t,s,u)
-\mathscr A_{q,l}(t',s,u)|+
|\partial_u\mathscr A_{q,l}(t,s,u)
-\partial_u\mathscr A_{q,l}(t',s,u)|
\leq C_T|t-t'|
\end{align*}
for almost every $0<u<s\leq t\wedge t'$.
Using this estimate on the common integration domain
and \eqref{eq:A_kernel_bound} on the remaining
interval, we deduce from
\eqref{eq:class_switching_response_operator} that
\[
|\mathcal R_q^{(N)}(t)-\mathcal R_q^{(N)}(t')|
\leq C_T
\max_{1\leq l\leq Q}
\|V_l^{(N)}\|_{[0,T]}|t-t'|.
\]
Let $K\geq1$ be an integer and set $a_j=jT/K$,
$j=0,\ldots,K$.
For $t\in[a_j,a_{j+1}]$, the preceding estimate
and Cauchy--Schwarz give
\begin{align*}
&\left|
\int_0^t\mathcal D_q^{(N)}(s)\,\dd s
-\mathcal R_q^{(N)}(t)
\right|\\
\leq&
\left|
\int_0^{a_j}\mathcal D_q^{(N)}(s)\,\dd s
-\mathcal R_q^{(N)}(a_j)
\right|+
\sqrt{\frac TK}
\left(
\int_0^T|\mathcal D_q^{(N)}(s)|^2\,\dd s
\right)^{1/2}
+\frac{C_T}{K}
\max_{1\leq l\leq Q}
\|V_l^{(N)}\|_{[0,T]}.
\end{align*}
Taking the supremum over $t\in[0,T]$ and then
expectations, and using
\eqref{eq:sw_fixed_terminal_L1},
\eqref{eq:feedback_L2_condition} and
\eqref{eq:V_uniform_second_moment}, we obtain
\[
\mathbf E\left[
\sup_{0\leq t\leq T}
\left|
\int_0^t\mathcal D_q^{(N)}(s)\,\dd s
-\mathcal R_q^{(N)}(t)
\right|
\right]
\leq
C_T(K+1)N^{-1/12}+C_TK^{-1/2}.
\]
Letting $N\to\infty$ with $K$ fixed and then
$K\to\infty$ gives convergence to zero in $L^1$
of the supremum above.
Since $Q$ is finite, Markov's inequality yields
\eqref{eq:asymptotic_switching_response}.
\hfill $\square$
\end{proof}


\begin{lemma}\label{lem:joint_driving_clt}
Assume \textup{\hypref{hypothesis:1}},
\textup{\ref{hypothesis:weights}}, and
\textup{\ref{hypothesis:smooth_switching}},
together with the bounded transition-rate
condition in \textup{\defref{Definition1}}.
Then, for every $T>0$,
\begin{equation}
\label{eq:feedback_joint_limit}
\left(
\overline M^{(N)},
\left(
\int_0^\cdot \mathcal B_q^{(N)}(s)\,\dd s
\right)_{q=1}^Q
\right)
\Longrightarrow
(\mathcal W,\mathcal G)
\end{equation}
in
$D([0,T],\mathbb R^Q)
\times C([0,T],\mathbb R^Q)$,
where $\mathcal W$ and $\mathcal G$
are the centred Gaussian processes
identified in
\textup{\propref{prop:martingale_clt}}
and \textup{\lemref{lem:integrated_B_clt}},
respectively. Moreover,
$\mathcal W$ and $\mathcal G$
are independent.
\end{lemma}

\begin{proof}
Fix $T>0$ and define
\[
\widehat M_q^{(N)}(t)
:=
\frac1{\sqrt N}\sum_{i=1}^N
\left(
\bar Z_{i,q}(t)
-\int_0^t\lambda_q(s,\bar Y_i)\,\dd s
\right).
\]
Under the common Poisson coupling, Doob's maximal
inequality, the compensated Poisson isometry and
orthogonality across particles give
\begin{align*}
&\mathbf E\left[
\sup_{0\leq t\leq T}
\sum_{q=1}^Q
|\overline M_q^{(N)}(t)-\widehat M_q^{(N)}(t)|^2
\right]\\
&\quad\leq
\frac4N\sum_{i=1}^N\sum_{q=1}^Q
\mathbf E\int_0^T\int_0^\infty
\Big|
\mathbf1_{\{Y_i(s-)=q\}}
\mathbf1_{\{z\leq\lambda_i^{(N)}(s)\}}
-
\mathbf1_{\{\bar Y_i(s-)=q\}}
\mathbf1_{\{z\leq\lambda(s,\bar Y_i)\}}
\Big|^2
\,\dd z\,\dd s.
\end{align*}
Since both products of indicators take values in
$\{0,1\}$, their squared difference equals their
absolute difference. Inserting
$\mathbf1_{\{Y_i(s-)=q\}}
\mathbf1_{\{z\leq\lambda(s,\bar Y_i)\}}$
and applying the triangle inequality, we obtain
\begin{align*}
&\mathbf E\left[
\sup_{0\leq t\leq T}
\sum_{q=1}^Q
|\overline M_q^{(N)}(t)-\widehat M_q^{(N)}(t)|^2
\right]\\
\leq&
\frac{4Q}{N}\sum_{i=1}^N
\mathbf E\int_0^T
|\lambda_i^{(N)}(s)-\lambda(s,\bar Y_i)|\,\dd s+
\frac{4Q\|\lambda\|_{[0,T]\times\mathcal Y}}{N}
\sum_{i=1}^N\int_0^T
\mathbf P(Y_i(s-)\ne\bar Y_i(s-))\,\dd s\\
\leq&
\frac{C_T}{N}\sum_{i=1}^N
\left(
\mathbf E[\Delta_i^{(N)}(T)]
+R_i^{(N)}(T)
\right)
\xrightarrow[N\to\infty]{}0,
\end{align*}
by the compensation formula and
\eqref{eq:R_average} and \eqref{eq:Delta_final}.
The driving Poisson random measures $(\pi_i)_{i\geq1}$
are independent of the limiting class trajectories.
Hence
$
\mathbf E\left[
\widehat M_q^{(N)}(t)
\,\Big|\,
\bar Y_1,\ldots,\bar Y_N
\right]=0.
$
By \eqref{eq:class_feedback_split},
$\int_0^v\mathcal B_l^{(N)}(s)\,\dd s$
is measurable with respect to
$\sigma(\bar Y_1,\ldots,\bar Y_N)$.
The tower property therefore yields
\[
\operatorname{Cov}\left(
\widehat M_q^{(N)}(t),
\int_0^v\mathcal B_l^{(N)}(s)\,\dd s
\right)=0,
\qquad 0\leq t,v\leq T.
\]
For any finite collection of times, the multivariate
central limit theorem applied to the i.i.d.\ contributions
of the limiting particles yields jointly Gaussian limits
with independent blocks, since the cross-covariances vanish.
By the preceding $L^2$ estimate and Slutsky's theorem,
the same finite-dimensional convergence holds with
$\widehat M^{(N)}$ replaced by $\overline M^{(N)}$.
Joint tightness and identification of the marginal limits
follow from \propref{prop:martingale_clt} and
\lemref{lem:integrated_B_clt}, proving
\eqref{eq:feedback_joint_limit} with independent limits
$\mathcal W$ and $\mathcal G$.
\hfill $\square$
\end{proof}

\section{Useful results}\label{sec:7}

\begin{lemma}\label{Lemma A.1}
Let $\phi: [0, \infty) \to \mathbb{R}$ be locally integrable and $\alpha: [0, \infty) \to \mathbb{R}$ be of finite variation on compact intervals, with $\alpha(0) = 0$. Then for all $t \ge 0$, we have
\[
\int_0^t \int_0^{s-} \phi(s-u) \, d\alpha(u)\, ds
= \int_0^t \int_0^s \phi(s-u) \, d\alpha(u)\, ds
= \int_0^t \phi(t-s) \, \alpha(s)\, ds.
\]
\end{lemma}
\begin{lemma}\label{Lemma A.2}
Let $(X_i)_{1 \le i \le N}$ be a family of $N$ independent random variables. Then
$
\mathbf{E}\Bigg[ \Bigg| \frac{1}{N} \sum_{i=1}^N \big(X_i - \mathbf{E}[X_i]\big) \Bigg| \Bigg]
\le \frac{1}{N} \sqrt{ \sum_{i=1}^N \mathrm{Var}(X_i) }.
$
\end{lemma}

\begin{proof}
Set
$
Y := \frac{1}{N} \sum_{i=1}^N X_i.
$
Then
$
\mathbf{E}[Y] = \frac{1}{N} \sum_{i=1}^N \mathbf{E}[X_i], \quad
\mathrm{Var}(Y) = \frac{1}{N^2} \sum_{i=1}^N \mathrm{Var}(X_i)
$
by independence.
Now,
$
\mathbf{E}\Big[ \Big| \frac{1}{N} \sum_{i=1}^N \big(X_i - \mathbf{E}[X_i]\big) \Big| \Big]
= \mathbf{E}[|Y - \mathbf{E}[Y]|]
\le \sqrt{\mathbf{E}\big[(Y - \mathbf{E}[Y])^2\big]}
= \sqrt{\mathrm{Var}(Y)},
$
where we used Jensen's inequality.
Substituting the expression of $\mathrm{Var}(Y)$ gives the desired result. \hfill $\square$
\end{proof}
\begin{lemma}\label{Lemma A.3}
Let $\phi: [0, \infty) \to [0, \infty)$ be a locally integrable function and $g: [0, \infty) \to [0, \infty)$ a locally bounded function.

(i)Let $u$ be a locally bounded nonnegative function such that for all $t \ge 0$,
 \ $
        u(t) \le g(t) + \int_0^t \phi(t-s) u(s) \, ds.
 $
    Then for all $T \ge 0$, there exists a constant $C_T$ (depending on $T$ and $\phi$) such that
    \ $
        \sup_{t \in [0,T]} u(t) \le C_T \, \sup_{t \in [0,T]} g(t).
  $

(ii)Let $(u_n)_{n \ge 0}$ be a sequence of locally bounded nonnegative functions such that for all $t \ge 0$ and $n \ge 0$,
    $
        u_{n+1}(t) \le \int_0^t \phi(t-s) u_n(s) \, ds.
    $
    Then for all $T \ge 0$, there exists a constant $C_T$ (depending on $T$, $\phi$, and $u_0$) such that
    $
        \sup_{t \in [0,T]} \sum_{n \ge 0} u_n(t) \le C_T.
  $

(iii)Let $(u_n)_{n \ge 0}$ be a sequence of locally bounded nonnegative functions such that for all $t \ge 0$ and $n \ge 0$,
    $
        u_{n+1}(t) \le g(t) + \int_0^t \phi(t-s) u_n(s) \, ds.
   $
    Then for all $T \ge 0$, there exists a constant $C_T$ (depending on $T$, $\phi$, $u_0$, and $g$) such that
   $
        \sup_{t \in [0,T]} \sup_{n \ge 0} u_n(t) \le C_T.
    $

\end{lemma}

\begin{lemma}\label{Lemma A.5}
Let $u$ be a locally square-integrable function, with $u \ge 0$, $T > 0$, and $\alpha, \beta$ be two constants with $\beta \ge 0$. Assume that for any $t \in [0,T]$,
$
u(t) \le \alpha + \int_0^t \beta u(s) ds.
$
Then $u$ satisfies the following Gr\"onwall-type inequality:
$
u(t) \le \alpha \exp(\beta t), \quad \forall t \in [0, T].
$
\end{lemma}

\begin{lemma}\label{prop:LLN_class}
Under the assumptions of \textup{\thmref{thm:large_population}},
for any $T>0$ and $q\in\{1,\ldots,Q\}$,
\begin{equation}\label{56}
\mathbf E\left[
\sup_{t\in[0,T]}
\left|
\frac1N\sum_{i=1}^N Z_{i,q}^{(N)}(t)
-\int_0^t m_q(s)\,\dd s
\right|
\right]
\xrightarrow[N\to\infty]{}0.
\end{equation}
\end{lemma}


\begin{proof}
Adding and subtracting the empirical mean of the limiting
class-specific counts and applying the triangle inequality,
we obtain
\begin{align}
&\mathbf E\left[
\sup_{t\in[0,T]}
\left|
\frac1N\sum_{i=1}^N Z_{i,q}^{(N)}(t)
-\int_0^t m_q(s)\,\dd s
\right|
\right]\nonumber\\
\leq&
\frac1N\sum_{i=1}^N\mathbf E\left[
\sup_{t\in[0,T]}
|Z_{i,q}^{(N)}(t)-\bar Z_{i,q}(t)|
\right]
+
\mathbf E\left[
\sup_{t\in[0,T]}
\left|
\frac1N\sum_{i=1}^N\bar Z_{i,q}(t)
-\int_0^t m_q(s)\,\dd s
\right|
\right].
\label{eq:lln_decomposition}
\end{align}
For the first term,
\[
\sup_{t\in[0,T]}
|Z_{i,q}^{(N)}(t)-\bar Z_{i,q}(t)|
\leq
\Delta_i^{(N)}(T)
+\int_0^T
\mathbf1_{\{Y_i(s-)\ne\bar Y_i(s-)\}}
\,\dd\bar Z_i(s).
\]
Using the compensator of $\bar Z_i$ and the monotonicity
of $R_i^{(N)}$, we obtain
\begin{align}
&\frac1N\sum_{i=1}^N\mathbf E\left[
\sup_{t\in[0,T]}
|Z_{i,q}^{(N)}(t)-\bar Z_{i,q}(t)|
\right]\nonumber\\
\leq&
\frac1N\sum_{i=1}^N
\mathbf E[\Delta_i^{(N)}(T)]
+
\frac{T\|\lambda\|_{[0,T]\times\mathcal Y}}{N}
\sum_{i=1}^N R_i^{(N)}(T)
\xrightarrow[N\to\infty]{}0,
\label{eq:bar_Z_class_decomposition}
\end{align}
by \eqref{eq:R_average} and \eqref{eq:Delta_final}.
To estimate the second term in
\eqref{eq:lln_decomposition}, consider the independent
square-integrable martingales
\[
\bar M_{i,q}(t)
:=
\bar Z_{i,q}(t)
-\int_0^t\lambda_q(s,\bar Y_i)\,\dd s.
\]
Then
\begin{align*}
\frac1N\sum_{i=1}^N\bar Z_{i,q}(t)
-\int_0^t m_q(s)\,\dd s
={}&
\frac1N\sum_{i=1}^N\bar M_{i,q}(t)+
\int_0^t\left[
\frac1N\sum_{i=1}^N\lambda_q(s,\bar Y_i)-m_q(s)
\right]\dd s.
\end{align*}
By Cauchy--Schwarz, Doob's maximal inequality
and independence,
\begin{align}
\mathbf E\left[
\sup_{t\in[0,T]}
\left|\frac1N\sum_{i=1}^N\bar M_{i,q}(t)\right|
\right]
&\leq
\frac2N
\left(
\sum_{i=1}^N\mathbf E|\bar M_{i,q}(T)|^2
\right)^{1/2}
\nonumber\\
&=
\frac2{\sqrt N}
\left(\int_0^T m_q(s)\,\dd s\right)^{1/2}
\xrightarrow[N\to\infty]{}0.
\label{eq:bar_M_class_limit}
\end{align}
For the integrated intensity term, the triangle
inequality and Tonelli's theorem give
\begin{align}
&\mathbf E\left[
\sup_{t\in[0,T]}
\left|
\int_0^t\left[
\frac1N\sum_{i=1}^N\lambda_q(s,\bar Y_i)-m_q(s)
\right]\dd s
\right|
\right]\leq
\int_0^T
\mathbf E\left|
\frac1N\sum_{i=1}^N
\bigl(\lambda_q(s,\bar Y_i)-m_q(s)\bigr)
\right|\dd s.
\label{eq:latent_class_bound_1}
\end{align}
For each fixed $s$, the random variables
$\lambda_q(s,\bar Y_i)$ are i.i.d.\ with mean $m_q(s)$.
Hence \lemref{Lemma A.2} yields
\begin{align}
\mathbf E\left|
\frac1N\sum_{i=1}^N
\bigl(\lambda_q(s,\bar Y_i)-m_q(s)\bigr)
\right|
\leq
\frac1{\sqrt N}
\left[
\operatorname{Var}\bigl(\lambda_q(s,\bar Y_1)\bigr)
\right]^{1/2}
\leq
\frac{\|\lambda\|_{[0,T]\times\mathcal Y}}{\sqrt N}.
\label{eq:latent_class_bound_2}
\end{align}
Substituting \eqref{eq:latent_class_bound_2} into
\eqref{eq:latent_class_bound_1} gives
\begin{align}
\mathbf E\left[
\sup_{t\in[0,T]}
\left|
\int_0^t\left[
\frac1N\sum_{i=1}^N\lambda_q(s,\bar Y_i)-m_q(s)
\right]\dd s
\right|
\right]
&\leq
\frac{T\|\lambda\|_{[0,T]\times\mathcal Y}}{\sqrt N}
\xrightarrow[N\to\infty]{}0,
\label{eq:latent_class_limit}
\end{align}
where $\lambda$ is bounded by
\thmref{the:selfconsistent_limit}.
Combining \eqref{eq:bar_Z_class_decomposition},
\eqref{eq:bar_M_class_limit} and
\eqref{eq:latent_class_limit} in
\eqref{eq:lln_decomposition} proves \eqref{56}.
\hfill $\square$
\end{proof}


\begin{lemma}\label{lem:resolvent_multiclass}
Let $\kappa$ be a jointly Borel measurable matrix-valued kernel satisfying
\eqref{eq:kappa_bound} on every finite time triangle, and let $K$
be its resolvent kernel defined by \eqref{eq:resolvent_kernel}.
For every
$F=(F_1,\ldots,F_Q)\in
L^1_{\mathrm{loc}}([0,\infty),\mathbb R^Q)$,
there exists a unique
$G\in L^1_{\mathrm{loc}}([0,\infty),\mathbb R^Q)$ satisfying
\begin{equation}\label{eq:volterra_multi}
G_q(t)
=
F_q(t)+\sum_{l=1}^Q\int_0^t
\kappa_{q,l}(t,s)G_l(s)\,\dd s,
\qquad q\in\{1,\ldots,Q\},
\end{equation}
for almost every $t\geq0$. The solution is given by
\begin{equation}\label{eq:volterra_solution}
G_q(t)
=
\Phi(F)_q(t)
:=
F_q(t)+\sum_{l=1}^Q\int_0^t
K_{q,l}(t,s)F_l(s)\,\dd s.
\end{equation}
Equality and uniqueness are understood up to
Lebesgue-almost-everywhere equality.
\end{lemma}

\begin{proof}
Fix $T>0$. By \eqref{eq:resolvent_bound},
\[
\left|
\sum_{l=1}^Q\int_0^t K_{q,l}(t,s)F_l(s)\,\dd s
\right|
\leq
M_Te^{QM_TT}
\sum_{l=1}^Q\int_0^T|F_l(s)|\,\dd s,
\qquad t\leq T.
\]
Thus $\Phi(F)$ is locally integrable, and the bounds
\eqref{eq:kappa_bound} and \eqref{eq:resolvent_bound}
justify the applications of Fubini's theorem below.

By associativity of matrix convolution and the absolute
convergence of the series in \eqref{eq:resolvent_kernel},
the resolvent satisfies
\begin{align*}
K_{q,l}(t,u)
=&
\kappa_{q,l}(t,u)
+\sum_{k=1}^Q\int_u^t
\kappa_{q,k}(t,s)K_{k,l}(s,u)\,\dd s\\
=&
\kappa_{q,l}(t,u)
+\sum_{k=1}^Q\int_u^t
K_{q,k}(t,s)\kappa_{k,l}(s,u)\,\dd s.
\end{align*}
Substituting \eqref{eq:volterra_solution} and applying
the first resolvent identity, we obtain
\begin{align*}
&\sum_{l=1}^Q\int_0^t
\kappa_{q,l}(t,s)\Phi(F)_l(s)\,\dd s\\
=&
\sum_{k=1}^Q\int_0^t
\left[
\kappa_{q,k}(t,u)
+\sum_{l=1}^Q\int_u^t
\kappa_{q,l}(t,s)K_{l,k}(s,u)\,\dd s
\right]F_k(u)\,\dd u\\
=&
\sum_{k=1}^Q\int_0^t K_{q,k}(t,u)F_k(u)\,\dd u
=\Phi(F)_q(t)-F_q(t).
\end{align*}
Hence $\Phi(F)$ solves \eqref{eq:volterra_multi}.
For uniqueness, let $G$ be any locally integrable
solution of \eqref{eq:volterra_multi}.
Expressing $F$ in terms of $G$ in
\eqref{eq:volterra_solution} and using the second
resolvent identity gives
\begin{align*}
\Phi(F)_q(t)-G_q(t)
={}&
\sum_{l=1}^Q\int_0^t
\Bigg[
K_{q,l}(t,u)-\kappa_{q,l}(t,u)
-\sum_{k=1}^Q\int_u^t
K_{q,k}(t,s)\kappa_{k,l}(s,u)\,\dd s
\Bigg]G_l(u)\,\dd u\\
={}&0
\end{align*}
for almost every $t\in[0,T]$.
Since $T$ is arbitrary, uniqueness follows.
\hfill $\square$
\end{proof}


\begin{lemma}
\label{Lipschitz Continuity of the Resolvent Kernel}
Assume \textup{\hypref{hypothesis:1}},
\textup{\ref{hypothesis:weights}} and
\textup{\ref{hypothesis:smooth_switching}}, together
with the bounded transition-rate condition in
\textup{\defref{Definition1}}.
Let $\kappa$ and $K$ be defined by
\eqref{eq:kappa_multiclass} and
\eqref{eq:resolvent_kernel}, respectively.
Then, for every $T>0$, there exists $C_T<\infty$ such that
\[
\sup_{0\leq s\leq t_1\wedge t_2}
|K_{q,l}(t_1,s)-K_{q,l}(t_2,s)|
\leq C_T|t_1-t_2|
\]
for all $t_1,t_2\in[0,T]$ and $q,l\in\{1,\ldots,Q\}$.
\end{lemma}

\begin{proof}
Fix $T>0$.
Recall from the estimates leading to
\eqref{eq:a_derivative_bound} and \eqref{eq:A_kernel_bound}
that $a_{q,l}(r,\cdot)$ and
$\mathscr A_{q,l}(t,r,\cdot)$ are uniformly bounded
and Lipschitz continuous in their last variable.
To obtain pointwise estimates, we choose the following
representative of the weak derivative for $0<s\le r\le t\le T$,
\[
\partial_s\mathscr A_{q,l}(t,r,s)
:=
\limsup_{n\to\infty}
n\Big[
\mathscr A_{q,l}(t,r,s)
-\mathscr A_{q,l}(t,r,s-1/n)
\Big],
\]
where only indices satisfying $1/n<s$ are considered.
We use the same convention for $\partial_s a_{q,l}(r,s)$
and set both derivatives equal to zero at $s=0$.
These representatives are jointly measurable, agree with
the weak derivatives almost everywhere in $s$, and satisfy
the preceding uniform bounds pointwise.
We use these representatives in \eqref{eq:kappa_multiclass}.
For $0<r\le t_1\le t_2\le T$, \defref{Definition5} gives
\[
\left|
\Delta_{pp'}\mathcal U_{q,t_2}(y^{[0,r)})
-\Delta_{pp'}\mathcal U_{q,t_1}(y^{[0,r)})
\right|
\le
2\|\lambda\|_{[0,T]\times\mathcal Y}(t_2-t_1).
\]
It follows from \eqref{eq:switching_response_coefficient}
and the boundedness of $f'$, $w$ and $\gamma'_{pp'}$ that
\[
|\mathscr A_{q,l}(t_2,r,s)
-\mathscr A_{q,l}(t_1,r,s)|
\le C_T(t_2-t_1).
\]
Moreover, the dependence on $s$ is only through
$w(\bar Y_1(s-),l)$. Thus, for $0<a<b\le r$,
the bounded transition rates imply
\begin{align*}
&\Big|
[\mathscr A_{q,l}(t_2,r,b)
-\mathscr A_{q,l}(t_1,r,b)]
-
[\mathscr A_{q,l}(t_2,r,a)
-\mathscr A_{q,l}(t_1,r,a)]
\Big|\\
&\quad\le
C_T(t_2-t_1)
\mathbf P\bigl(\bar Y_1(a-)\ne\bar Y_1(b-)\bigr)\\
&\quad\le C_T(t_2-t_1)(b-a).
\end{align*}
Taking $b=s$ and $a=s-1/n$, we see that the corresponding
backward difference quotients differ by at most
$C_T(t_2-t_1)$. The same bound holds for their upper
limits. Hence, with the representatives chosen above,
\[
|\partial_s\mathscr A_{q,l}(t_2,r,s)
-\partial_s\mathscr A_{q,l}(t_1,r,s)|
\le C_T(t_2-t_1),
\qquad 0\le s\le r\le t_1.
\]
Splitting the integrals in \eqref{eq:kappa_multiclass}
at $t_1$, the terms involving $a_{q,l}$ cancel on
$[s,t_1]$. The preceding estimates and the boundedness
of $h$ and $h'$ therefore yield
\begin{equation}\label{eq:kappa_time_lipschitz}
|\kappa_{q,l}(t_2,s)-\kappa_{q,l}(t_1,s)|
\le C_T(t_2-t_1),
\qquad 0\le s\le t_1\le t_2\le T.
\end{equation}
By the resolvent identity,
\begin{align*}
&|K_{q,l}(t_2,s)-K_{q,l}(t_1,s)|\\
\le&
|\kappa_{q,l}(t_2,s)-\kappa_{q,l}(t_1,s)|+
\sum_{k=1}^Q\int_s^{t_1}
|\kappa_{q,k}(t_2,u)-\kappa_{q,k}(t_1,u)|
|K_{k,l}(u,s)|\,\dd u\\
&\qquad+
\sum_{k=1}^Q\int_{t_1}^{t_2}
|\kappa_{q,k}(t_2,u)|
|K_{k,l}(u,s)|\,\dd u\\
\le &C_T(t_2-t_1),
\end{align*}
where the last inequality follows from
\eqref{eq:kappa_time_lipschitz},
\eqref{eq:kappa_bound} and \eqref{eq:resolvent_bound}.
Taking the supremum over $0\le s\le t_1$ and using
symmetry in $t_1$ and $t_2$ completes the proof.
\hfill $\square$
\end{proof}




\begin{proposition}
\label{prop:multiclass_integral_operator}
Let
$G(t,s)=(g_{q,l}(t,s))_{1\le q,l\le Q}$
be a jointly Borel measurable matrix-valued
kernel on $\{(t,s):0\le s\le t\}$.
Suppose that for every $T>0$, there exists
$C_T>0$ such that, for all $q,l$,
\begin{align*}
\sup_{0\le s\le t\le T}|g_{q,l}(t,s)|
&\le C_T,\\
|g_{q,l}(t_2,s)-g_{q,l}(t_1,s)|
&\le C_T|t_2-t_1|,
\quad 0\le s\le t_1\le t_2\le T.
\end{align*}
Define the integral operator
$\Psi_G:D(\mathbb R_+,\mathbb R^Q)
\to D(\mathbb R_+,\mathbb R^Q)$ by
\[
\Psi_G(F)_q(t)
:=
\sum_{l=1}^Q
\int_0^t g_{q,l}(t,s)F_l(s)\,\dd s.
\]
Then $\Psi_G(F)$ has continuous paths.
Moreover, for every $T>0$,
$F,H\in D(\mathbb R_+,\mathbb R^Q)$,
and $\gamma\in\Gamma_T$,
\begin{align}
&\left\|
\Psi_G(F)-\Psi_G(H)\circ\gamma
\right\|_{[0,T]}\nonumber\\
\leq{}&
QC_T\|F-H\|_{[0,T],1}
\nonumber\\
&+
QC_T\Big(
\|F\|_{[0,T],1}
+\|H\|_{[0,T],1}
+\|F\|_{[0,T]}
+\|H\|_{[0,T]}
\Big)
\|\mathrm{id}-\gamma\|_{[0,T]}.
\label{eq:operator_skorokhod_bound}
\end{align}
\end{proposition}

\begin{proof}
Fix $T>0$. By the uniform boundedness of $G$
and the Cauchy--Schwarz inequality,
\[
\|\Psi_G(F)-\Psi_G(H)\|_{[0,T]}
\le QC_T\|F-H\|_{[0,T],1}.
\]

For $0\le t_1\le t_2\le T$, splitting the integrals
at $t_1$ and using the Lipschitz continuity of $G$
in its first variable, we obtain
\begin{align*}
&\|\Psi_G(H)(t_2)-\Psi_G(H)(t_1)\|_{\mathbb R^Q}\\
\le&
QC_T(t_2-t_1)
\int_0^{t_1}\|H(s)\|_{\mathbb R^Q}\,\dd s
+
QC_T\int_{t_1}^{t_2}
\|H(s)\|_{\mathbb R^Q}\,\dd s\\
\le&
QC_T(t_2-t_1)
\bigl(\|H\|_{[0,T],1}+\|H\|_{[0,T]}\bigr).
\end{align*}
In particular, $\Psi_G(H)$ is continuous on $[0,T]$.
For any $\gamma\in\Gamma_T$, the triangle inequality
and the preceding estimates yield
\begin{align*}
&\|\Psi_G(F)-\Psi_G(H)\circ\gamma\|_{[0,T]}\\
\le&
\|\Psi_G(F)-\Psi_G(H)\|_{[0,T]}
+
\|\Psi_G(H)-\Psi_G(H)\circ\gamma\|_{[0,T]}\\
\le&
QC_T\|F-H\|_{[0,T],1}+
QC_T\bigl(\|H\|_{[0,T],1}+\|H\|_{[0,T]}\bigr)
\|\mathrm{id}-\gamma\|_{[0,T]},
\end{align*}
which implies \eqref{eq:operator_skorokhod_bound}.
\hfill $\square$
\end{proof}


\begin{corollary}\label{cor:multiclass_skorokhod_continuity}
Under the assumptions of
\textup{\propref{prop:multiclass_integral_operator}}, define the
multi-class Volterra operator
\[
\Phi_G:
D(\mathbb R_+,\mathbb R^Q)
\longrightarrow
D(\mathbb R_+,\mathbb R^Q)
\]
component-wise by
\begin{equation}
\Phi_G(F)_q(t)
:=
F_q(t)
+
\Psi_G(F)_q(t)
=
F_q(t)
+
\sum_{l=1}^Q
\int_0^t
g_{q,l}(t,s)F_l(s)\,\dd s,
\label{eq:Phi_G_definition}
\end{equation}
for $t\geq0$ and $q\in\{1,\ldots,Q\}$.
Then $\Phi_G$ is continuous with respect to the Skorokhod topology
on $D(\mathbb R_+,\mathbb R^Q)$.
\end{corollary}

\begin{proof}
Suppose that $F^{(n)}\to F$ in the Skorokhod $J_1$
topology. Fix $T>0$ such that $F$ is continuous at $T$.
By the characterisation of Skorokhod convergence,
there exist $\gamma_n\in\Gamma_T$ such that
\begin{equation}
\|\mathrm{id}-\gamma_n\|_{[0,T]}
\xrightarrow[n\to\infty]{}0,
\qquad
\|F^{(n)}-F\circ\gamma_n\|_{[0,T]}
\xrightarrow[n\to\infty]{}0.
\label{eq:time_change_convergence}
\end{equation}
In particular, $(F^{(n)})_{n\geq1}$ is uniformly bounded
on $[0,T]$, and $F^{(n)}(t)\to F(t)$ at every continuity
point of $F$.
As $F$ is c\`adl\`ag, it is continuous almost everywhere.
The dominated convergence theorem therefore yields
\begin{equation}
\|F^{(n)}-F\|_{[0,T],1}
\xrightarrow[n\to\infty]{}0.
\label{eq:L1_from_skorokhod}
\end{equation}
Applying \eqref{eq:operator_skorokhod_bound} with
$\gamma=\gamma_n$, we obtain
\begin{align*}
&\|\Psi_G(F^{(n)})-\Psi_G(F)\circ\gamma_n\|_{[0,T]}
\nonumber\\
\le& QC_T\|F^{(n)}-F\|_{[0,T],1}
\nonumber\\
&+QC_T
\Big(
\|F^{(n)}\|_{[0,T],1}+\|F\|_{[0,T],1}
+\|F^{(n)}\|_{[0,T]}+\|F\|_{[0,T]}
\Big)
\|\mathrm{id}-\gamma_n\|_{[0,T]}.
\end{align*}
By \eqref{eq:time_change_convergence},
\eqref{eq:L1_from_skorokhod} and the uniform boundedness
of $(F^{(n)})_{n\geq1}$ on $[0,T]$, the right-hand side
converges to zero.
Consequently, by \eqref{eq:Phi_G_definition} and the
triangle inequality,
\begin{align*}
&\|\Phi_G(F^{(n)})-\Phi_G(F)\circ\gamma_n\|_{[0,T]}\\
\le&
\|F^{(n)}-F\circ\gamma_n\|_{[0,T]}
+
\|\Psi_G(F^{(n)})-\Psi_G(F)\circ\gamma_n\|_{[0,T]}
\xrightarrow[n\to\infty]{}0.
\end{align*}
Together with \eqref{eq:time_change_convergence},
this proves convergence in $D([0,T],\mathbb R^Q)$
equipped with the Skorokhod $J_1$ topology.
 By \propref{prop:multiclass_integral_operator},
$\Phi_G(F)-F$ is continuous.
Thus $F$ and $\Phi_G(F)$ have the same continuity points.
As the preceding argument holds for every such $T>0$,
we conclude that
\[
\Phi_G(F^{(n)})\longrightarrow\Phi_G(F)
\quad\text{in }D(\mathbb R_+,\mathbb R^Q)
\]
as $n\to\infty$.
\hfill $\square$
\end{proof}

\end{document}